\documentclass[11pt]{amsart}
\usepackage[T1]{fontenc}
\usepackage{amsmath,amssymb,amsthm,mathrsfs}
\usepackage[margin=1in]{geometry}
\usepackage[hidelinks]{hyperref}
\newtheorem{theorem}{Theorem}[section]
\newtheorem{proposition}[theorem]{Proposition}
\newtheorem{lemma}[theorem]{Lemma}
\newtheorem{corollary}[theorem]{Corollary}
\theoremstyle{definition}
\newtheorem{definition}[theorem]{Definition}
\newtheorem{example}[theorem]{Example}
\theoremstyle{remark}
\newtheorem{remark}[theorem]{Remark}

\newcommand{\Mq}{\mathsf q}                      
\newcommand{\Mt}{\mathsf t}                      
\newcommand{\K}{\mathbb K}                       
\newcommand{\ceig}[1]{c_{#1}}                    
\newcommand{\bx}[3]{(#1,#2)_{#3}}                
\newcommand{\bl}{{\boldsymbol{\lambda}}}         
\newcommand{\bmu}{{\boldsymbol{\mu}}}
\newcommand{\bnu}{{\boldsymbol{\nu}}}
\newcommand{\Add}[1]{A(#1)}                      
\newcommand{\Rem}[1]{R(#1)}                      
\newcommand{\Remp}[1]{R^{+}(#1)}                 
\newcommand{\bplus}[1]{{#1}^{+}}                 
\newcommand{\res}[2]{r_{#1}(#2)}                 
\newcommand{\Ptwo}{\mathbb P^2}
\newcommand{\Gies}[2]{\mathcal M(#1,#2)}         
\newcommand{\Wsp}[1]{W_{#1}}                     
\newcommand{\taut}{\ell}                         
\newcommand{\Shift}{S}                           
\newcommand{\Omap}{\Omega}                       

\newcommand{\ww}[1]{w_{#1}}                      
\newcommand{\Aux}{U}                             
\newcommand{\Auxn}[1]{U_{#1}}                    
\newcommand{\ub}[1]{u_{#1}}                      
\newcommand{\Dil}{\mathcal D_{w}}                
\newcommand{\Dilw}[1]{\mathcal D_{#1}}           

\newcommand{\La}{\Lambda}                        
\newcommand{\Xa}[1]{X_{#1}}                      
\newcommand{\pX}[2]{p_{#1}[\Xa{#2}]}             
\newcommand{\Vk}[1]{V_{#1}}                      
\newcommand{\Kf}[1]{\mathsf K_{#1}}              
\newcommand{\Hsp}[1]{\mathcal H_{#1}}            
\newcommand{\LL}{\mathbf L}
\newcommand{\Lax}[1]{\LL_{#1}}                   
\newcommand{\Laxt}[1]{\widetilde{\LL}_{#1}}      
\newcommand{\Laxh}[1]{\widehat{\LL}^{(#1)}}      
\newcommand{\Giso}{G}                            

\newcommand{\Alim}{\mathbf A}                    
\newcommand{\Inv}[2]{\mathcal V_{#1}^{(#2)}}     
\newcommand{\lift}[2]{#1^{[#2]}}                 
\newcommand{\unitw}[1]{\varepsilon_{#1}}         
\newcommand{\sel}[1]{\mathrm{ev}_{#1}}           
\newcommand{\SG}[1]{\mathfrak S_{#1}}            
\newcommand{\LaxZ}[1]{\overline{\LL}_{#1}}       
\newcommand{\ket}[1]{\lvert #1\rangle}           

\newcommand{\Exp}{\operatorname{Exp}}            
\newcommand{\Eop}[1]{\mathsf E_{#1}}             
\newcommand{\Fop}[1]{\mathsf F_{#1}}
\newcommand{\aone}[1]{\mathbf a_{#1}}            
\newcommand{\qe}[1]{\mathsf e_{#1}}              
\newcommand{\qf}[1]{\mathsf f_{#1}}
\newcommand{\ubs}[1]{\bar u_{#1}}                
\newcommand{\dplus}{d_+}                         
\newcommand{\dminus}{d_-}                        

\newcommand{\RR}{\mathsf R}                      
\newcommand{\Rij}[1]{\RR_{#1}}                   
\newcommand{\Hop}{T}                             
\newcommand{\Hi}[1]{T_{#1}}                      
\newcommand{\Hinv}[1]{T_{#1}^{-1}}
\newcommand{\Flip}{P}                            
\newcommand{\Fi}[1]{P_{#1}}                      
\newcommand{\gTU}{\mathsf g}                     
\newcommand{\swap}{\sigma}                       
\newcommand{\dd}{\partial}                       
\newcommand{\iv}[1]{[\,#1\,]}                    
\newcommand{\gl}{\mathfrak{gl}}

\newcommand{\zz}[1]{z_{#1}}                      
\newcommand{\Comm}{\Phi}                         
\newcommand{\Ych}[1]{\mathsf Y_{#1}}             
\newcommand{\cyc}{\varpi}                        
\newcommand{\Origone}{\pi_0}                     
\newcommand{\Orig}{\pi_{0,1}}                    
\newcommand{\Cartan}[1]{\mathbf Z_{#1}(\eta)}    
\newcommand{\hfun}{\mathsf h}                    
\newcommand{\chif}[1]{\chi_{#1}(\eta)}           
\newcommand{\Ie}[2]{I(#1;#2)}                    
\newcommand{\cadd}[2]{\mathsf c(#1;#2)}          

\newcommand{\cx}{\mathsf x}                      
\newcommand{\cy}{\mathsf y}
\newcommand{\Kth}[1]{K(#1)}                      
\newcommand{\Pk}[1]{\mathcal P^{#1}}             
\newcommand{\PkJ}[2]{\mathcal P^{#1}_{#2}}       
\newcommand{\Qtwo}{\mathcal Q}                   
\newcommand{\GR}{\mathcal R}                     
\newcommand{\Omk}[1]{\Omap_{#1}}                 
\newcommand{\Zex}{\mathcal Z}                    
\newcommand{\Ox}[1]{\mathcal O_{#1}}             
\newcommand{\pr}[1]{\mathrm{pr}_{#1}}            
\newcommand{\pulm}{(p^-)^*}                     
\newcommand{\pushp}{p^+_*}                       
\newcommand{\forg}[1]{\pi^{(#1)}}                
\newcommand{\pulf}[1]{\pi^{(#1)*}}               
\newcommand{\pushf}[1]{\pi^{(#1)}_*}             
\newcommand{\fpt}[2]{[#1;#2]}                    
\newcommand{\nfac}[1]{\mathsf n_{#1}}            

\newcommand{\Tr}{\operatorname{Tr}}              
\newcommand{\Heck}[1]{\mathfrak H_{#1}}          
\newcommand{\idem}[1]{\mathfrak e_{#1}}          
\newcommand{\asym}[1]{\idem{(1^{#1})}}           
\newcommand{\Lprod}[1]{\widehat{\LL}_{[#1]}}     
\newcommand{\Ham}[1]{\mathbf I_{#1}}             
\newcommand{\Dgen}{\mathbf D}                    
\newcommand{\Bx}[1]{B(#1)}                       
\newcommand{\kket}[1]{\lvert #1\rangle\!\rangle} 
\newcommand{\Hcar}[1]{H_{#1}}                    
\newcommand{\Gzero}{G_0}                         
\newcommand{\Yfn}[1]{\mathcal Y_{#1}}            
\newcommand{\VZ}[1]{\overline V_{#1}}            
\newcommand{\LprodZ}[1]{\overline{\LL}_{[#1]}}   
\newcommand{\auxe}[1]{\mathbf e_{#1}}            
\newcommand{\Transfer}[1]{\mathbb T_{m}(#1)}     

\usepackage{xcolor}
\newcommand{\todo}[1]{\ifmmode\text{\normalfont\color{red}[#1]}\else\leavevmode{\normalfont\color{red}[#1]}\fi}

\title[The \(R\)-matrix for Nazarov--Sklyanin Lax operators]{The \(\boldsymbol R\)-matrix for Nazarov--Sklyanin Lax operators}
\author{Ryan Mickler}
\email{ry.mickler@gmail.com}
\subjclass[2020]{33D52}
\date{28 December 2026}

\begin{document}

\begin{abstract}
In a previous work we introduced the level-\(m\) Nazarov--Sklyanin Lax operators for generalized Macdonald functions. We prove that, after a
change of coordinates, these operators satisfy an RLL exchange relation with the quantum $R$-matrix of Gerstenhaber--Giaquinto--Schack, and we construct this $R$-matrix from the geometry of
framed sheaves on the plane. At level one the exchange relation gives the direct proof, asked for by Nazarov and Sklyanin, that
the Macdonald functions are the joint eigenfunctions of their commuting operators. We prove the corresponding result at every level.
After a conjugation, the traces of products of Lax operators are commuting Hamiltonians of the quantum
\(\gl_m\) finite-difference Benjamin--Ono system of Koroteev and Sciarappa. We also prove that the Lax operator in the new coordinates is
the stable limit of products of \(R\)-matrices and a diagonal operator, which are conjugate to multiples of Cherednik operators for
particles with \(m\) colors.

We prove that the \(R\)-matrix composed with the flip of two factors is proportional to \(\pi^*\pi_*-1\) on the localized
equivariant \(K\)-theory of a space of two-step flags of framed sheaves, where \(\pi\) is the map that forgets the middle sheaf. The exchange relation is then a relation
of the double Dyck path algebra in the module of Gonz\'alez, Gorsky and Simental.
\end{abstract}
\maketitle

\section{Introduction}\label{sec:intro}

Nazarov and Sklyanin introduced Lax operators for Jack symmetric functions \cite{NSBO} and for Macdonald symmetric functions
\cite{NS}. These operators act on symmetric functions with an additional auxiliary variable, and they give commuting operators
on symmetric functions whose joint eigenfunctions are the Jack functions and the Macdonald functions. Mickler--Moll
\cite[Theorem~1.4]{MM} proved for Jack functions that the Lax operator has a basis of eigenvectors indexed by a partition and an
addable corner, and that the eigenvalue is the content of the corner. For Macdonald functions this is
\cite[Proposition~3.11]{M26}.

For Macdonald functions, Nazarov and Sklyanin compute the joint eigenfunctions and the eigenvalues by a relation between their
commuting operators and the limits of Macdonald's operators for infinitely many variables \cite[Theorem~1]{NS}, which they had
studied in \cite{NS14}. In the introduction of \cite{NS} they write that it ``would be interesting to prove directly'' that the
eigenfunctions are the Macdonald functions. This paper gives such a direct proof. The proof uses an exchange relation of the Lax
operator with an \(R\)-matrix, also called an RLL relation. For many quantum integrable systems the Hamiltonians commute because
the Lax operator satisfies such a relation. For the Lax operator of the Jack functions, Moll \cite[Section~1.3.2]{Moll} suggested
that the commutation should have a proof without a truncation to finitely many particles, perhaps by a Yang--Baxter relation. We
prove the exchange relation from an
explicit formula for the Lax operator (Theorem~\ref{thm:levelone}). From this relation we deduce that the operators of Nazarov and
Sklyanin commute and that the Macdonald functions are their joint eigenfunctions, and we compute the eigenvalues
(Theorem~\ref{thm:NS}).

In our previous work \cite{HL} we defined a Lax operator \(\Lax{m}\) for every level \(m\geq1\). It acts on \(m\) copies of the
space of symmetric functions in \(m\) alphabets with an auxiliary variable. At level one it recovers the Lax operator for
Macdonald functions. The operator \(\Lax{m}\) has a
basis of eigenvectors indexed by an \(m\)-tuple of partitions and an addable corner, and the eigenvalue is the content of the
corner. It gives commuting Hamiltonians whose joint eigenfunctions are the generalized Macdonald functions. The
quantum integrable system with these eigenfunctions is the \(\gl_m\) finite-difference Benjamin--Ono system of Koroteev and
Sciarappa \cite[Section~3]{KS}.

This paper answers two questions about the operators \(\Lax{m}\). In \cite{HL} the Hamiltonians commute because they have a
basis of joint eigenvectors. The first question is whether the operators \(\Lax{m}\) satisfy an exchange relation for every \(m\),
and the answer is positive. After a change of coordinates the operator \(\Lax{m}\) satisfies the exchange relation
\[
 \RR\,\Laxh{1}\,\Laxh{2}=\Laxh{2}\,\Laxh{1}\,\RR
\]
on two auxiliary spaces (Theorem~\ref{thm:RLL}).
Here \(\Laxh{i}\) is the Lax operator for the \(i\)-th auxiliary space after the change of coordinates, multiplied at level
\(m\geq2\) by a diagonal operator whose entries are powers of \(\Mt\).
The \(R\)-matrix \(\RR\) is constant, that is, it has no spectral parameter. It is the quantum \(R\)-matrix of
Gerstenhaber--Giaquinto--Schack \cite{GerGS} (Proposition~\ref{prop:names}). At level one it is the \(R\)-matrix of
Cremmer--Gervais \cite{CrG}, all operators in the relation are explicit (Theorem~\ref{thm:levelone}), and the relation also follows
from a relation of Antonov, Hasegawa and Zabrodin \cite{AHZ}.

At every level we deduce the exchange relation from the Yang--Baxter equation and a limit for infinitely many particles.
At level one Nazarov and Sklyanin derive the Lax operator from the limit of a Cherednik operator for infinitely many variables
\cite[Theorem~3.1, Section~3.3]{NS19}. For every \(m\) we consider \(N\) particles with \(m\) colors, and we write \(\Rij{1j}\) for
the \(R\)-matrix in the factors \(1\) and \(j\) of a tensor product of \(N\) auxiliary spaces. After the change of coordinates above,
the Lax operator \(\Lax{m}\) is the stable limit of the products
\[
 \Rij{12}\,\Rij{13}\cdots\Rij{1N}
\]
with a diagonal operator in the first factor, which depends on the number of particles of each color, as these numbers go to
infinity (Theorem~\ref{thm:stable}).

In \cite{HL}, the level-\(m\) Lax operator is constructed geometrically as the tensor product with the dual of a
tautological line bundle on the localized equivariant \(K\)-theory of a space of pairs \(F_0\supset F_1\) of framed sheaves on
the plane. The second question is whether the \(R\)-matrix has a geometric construction of the same kind, and the answer is also
positive. The operators in the exchange relation act on the tensor product of two copies of
the auxiliary space with the space of symmetric functions in \(m\) alphabets. We identify this tensor product with the \(K\)-theory of
a space of flags \(F_0\supset F_1\supset F_2\) of framed sheaves. Let \(\pi\) be the map that forgets \(F_1\), and let \(\Flip\) be the
flip of the two auxiliary spaces, that is, the operator \(a\otimes b\otimes f\mapsto b\otimes a\otimes f\). Then
\[
 \RR\,\Flip=\Mt\,(\pi^*\pi_*-1)
\]
(Theorem~\ref{thm:geomR}). The product \(\Laxh{2}\,\Laxh{1}\) becomes a multiple of the tensor product with a line bundle that is a
pull-back along \(\pi\), and the exchange relation becomes the projection formula for this line bundle. The kernel of the inverse of
\(\RR\,\Flip\) is the structure sheaf of a smooth space (Theorem~\ref{thm:kernel}).

The spaces of flags of all lengths together give a module over the double Dyck path algebra \cite{CGM,GoGS}. We realize this module on
polynomials and symmetric functions, and the exchange relation is one of the relations of the algebra (Theorem~\ref{thm:dyck}). We deduce
Theorem~\ref{thm:geomR} from this realization.

As at level one, the exchange relation gives commuting operators on symmetric functions for every \(m\), and we characterize their joint
eigenvectors by their leading terms (Theorem~\ref{thm:eigenm}).
The exchange relation also gives commuting traces
of products of Lax operators. After a
conjugation they generate the algebra of the Hamiltonians of \cite{HL} (Theorem~\ref{thm:traces}). The same conjugation maps
the trace of the inverse Lax operator to a multiple of the first Hamiltonian of Koroteev and Sciarappa
(Proposition~\ref{prop:inverse}).

\subsection{Main results}\label{sec:mainresults}

As in \cite{HL}, the parameters are the Macdonald parameters \(\Mq,\Mt\) and the framing parameters
\(v_1,\dots,v_m\). They are algebraically independent, and
\(\K:=\mathbb Q\bigl(\Mq,\Mt,v_1,\dots,v_m,(\Mt/\Mq)^{1/4}\bigr)\). The fourth root occurs only in the normalizations of \cite{HL}. An index
\(\alpha\in\{1,\dots,m\}\) is called a color, and \(\ww{\alpha}:=v_\alpha^{-1}\). Rows and columns are
indexed from \(0\). The box \(b=\bx{i}{j}{\alpha}\) in row \(i\) and column \(j\) of color \(\alpha\) has
content \(\ceig{b}=\ww{\alpha}\Mt^i\Mq^{-j}\).

\subsubsection{Level one}
For \(m=1\) all operators are explicit. Let \(\La\) be the ring of symmetric functions over \(\K\) in an alphabet \(X\), with
the power sums \(p_n[X]\), \(n\geq1\). The plethystic exponential is \(\Exp[A]=\exp\sum_{n\geq1}p_n[A]/n\), so that
\[
 \Exp\bigl[(1-\Mt)X/\xi\bigr]=\exp\sum_{n\geq1}\frac{(1-\Mt^n)\,p_n[X]}{n\,\xi^n}.
\]
The Lax operator \(\Lax{1}\) acts on \(\La[z^{-1}]\). It is \(\ww{1}\) times the Lax operator of \cite[Definition~3.1]{M26}, which
reformulates the construction of Nazarov and Sklyanin \cite{NS}. By \cite[(1)]{HL} the operator of \cite{M26} is a product of
four factors. From right to left these are the multiplication by \(\Exp[(1-\Mt)Xz]\), the projection to the non-positive
powers of \(z\), the substitution \(z^{-1}\mapsto\Mt\Mq^{-1}z^{-1}\), and the substitution
\(p_n[X]\mapsto p_n[X]+(\Mq^{-n}-1)z^{-n}\) for all \(n\geq1\).

After a change of coordinates \(\Lax{1}\) becomes the operator on \(\La[x]\) defined by
\begin{equation}\label{eq:levelone}
 \Laxt{1}f(x;X):=\ww{1}\,[\xi^0]\,\frac{\Exp\bigl[(1-\Mt)X/\xi\bigr]}{1-x/\xi}\,f(\Mq^{-1}\xi;X+x-\xi).
\end{equation}
Here \([\xi^0]\) denotes the constant term of a series in \(\xi\), the factor \(1/(1-x/\xi)\) is expanded in powers of
\(x/\xi\), and \(f(\Mq^{-1}\xi;X+x-\xi)\) is the result of the substitutions \(x\mapsto\Mq^{-1}\xi\) and
\(p_n[X]\mapsto p_n[X]+x^n-\xi^n\) for all \(n\geq1\).

The \(R\)-matrix at level one is the \(R\)-matrix of Cremmer--Gervais \cite{CrG} in the two-parameter form of Hodges \cite{Hod},
with the second parameter equal to \(1\). Endelman and Hodges \cite[Section~2.2]{EH} write it as an operator on polynomials in two
variables. Multiplied by \(\Mt^{1/2}\), it is the operator
\begin{equation}\label{eq:Rone}
 \RR f:=f+(1-\Mt)\,x_2\,\frac{f(x_1,x_2)-f(x_2,x_1)}{x_1-x_2}
\end{equation}
of \cite[(2.6)]{NS19}. We use the same formula for polynomials with coefficients in \(\La\). Antonov, Hasegawa and Zabrodin
\cite[(5.7)--(5.9)]{AHZ} prove an exchange relation with the constant \(R\)-matrix of Cremmer--Gervais for the L-operator of the
trigonometric Ruijsenaars model with \(n\) particles. For \(n\to\infty\) it gives part (ii) of the following theorem
(Appendix~\ref{sec:ahz}).

\begin{theorem}[The exchange relation at level one]\label{thm:levelone}
\begin{enumerate}
\item[(i)] Let \(\Giso\colon\La[z^{-1}]\to\La[x]\) be the homomorphism of rings over \(\K\) with
\(z^{-1}\mapsto x\) and \(p_n[X]\mapsto\Mq^{-n}p_n[X]+x^n\) for all \(n\geq1\). It is bijective, and
\(\Giso\,\Lax{1}=\Laxt{1}\,\Giso\).
\item[(ii)] Let \(\Laxt{1}^{(i)}\) be the operator \(\Laxt{1}\) in the variable \(x_i\) on \(\La[x_1,x_2]\). Then
\begin{equation}\label{eq:RLLone}
 \RR\,\Laxt{1}^{(1)}\,\Laxt{1}^{(2)}=\Laxt{1}^{(2)}\,\Laxt{1}^{(1)}\,\RR.
\end{equation}
\end{enumerate}
\end{theorem}

We prove this theorem in Section~\ref{sec:levelone}. The proof of part (ii) uses only \eqref{eq:levelone} and \eqref{eq:Rone}, and no
truncation to finitely many particles.
Example~\ref{ex:levelone} contains the matrices of all operators in \eqref{eq:RLLone} on the span of \(p_1[X]\), \(x_1\) and
\(x_2\).

The commuting operators of Nazarov and Sklyanin are defined by the resolvent of the Lax operator. Let
\(\dplus\colon\La\to\La[x]\) be the homomorphism of rings over \(\K\) with \(p_n[X]\mapsto p_n[X]+x^n\) for all \(n\geq1\), and let
\(\Origone\colon\La[x]\to\La\) be the substitution \(x\mapsto0\). Define a power series in a formal variable \(\eta\) with operators on
\(\La\) as coefficients by
\begin{equation}\label{eq:Zone}
 \Cartan{0}:=\Origone\,(1-\eta\,\Laxt{1})^{-1}\,\dplus=\sum_{n\geq0}\eta^n\,\Origone\,\Laxt{1}^n\,\dplus .
\end{equation}
For \(\ww{1}=1\) the generating function \(I(u)\) of the commuting operators in \cite[(2.2)]{NS} is
\(1-u^{-1}-\mathbf Z_0(u^{-1})^{-1}\) (Section~\ref{sec:eigenvectors}). At level one the transfer operator of
\cite[Theorem~1.10]{HL} is \(1+\ww{1}u^{-1}\,\mathbf Z_0(u^{-1})\) (Section~\ref{sec:comparison}).
The following theorem is due to Nazarov and Sklyanin. They express \(I(u)\) by the limits of Macdonald's operators
\cite[Theorem~1]{NS}, whose eigenvalues they had computed in \cite[(1.25)]{NS14}. Their second proof uses
Cherednik operators for \(N\) variables and the limit
\(N\to\infty\) \cite[Theorem~2.5 and Section~3]{NS19}, and \cite[Theorem~1.10]{HL} is a geometric proof. The first statement of the
theorem is also a consequence of theorems on the Dyck path algebra \cite[Theorem~5.2]{CM}, \cite[Theorem~7.15]{GoGS}
(Remark~\ref{rem:secondaction}). We give a direct proof, which deduces the theorem from the exchange relation
\eqref{eq:RLLone}. For a partition \(\lambda\) let
\(\Add{\lambda}\) and \(\Rem{\lambda}\) be the sets of its addable and removable corners, and let
\(\Remp{\lambda}:=\{r+(1,1)\mid r\in\Rem{\lambda}\}\) be the set of its outer corners.

\begin{theorem}[Nazarov--Sklyanin \cite{NS}]\label{thm:NS}
The coefficients of \(\Cartan{0}\) commute with each other, and the Macdonald functions \(P_\lambda=P_\lambda(X;\Mq,\Mt)\) of
\cite[Chapter~VI, (4.7)]{Mac} are joint eigenvectors of these operators. For every partition \(\lambda\)
\begin{equation}\label{eq:eigenone}
 \Cartan{0}\,P_\lambda
 =\frac{\prod_{r\in\Remp{\lambda}}(1-\eta\,\ceig{r})}{\prod_{b\in\Add{\lambda}}(1-\eta\,\ceig{b})}\;P_\lambda .
\end{equation}
\end{theorem}

The direct proof is in Section~\ref{sec:eigenvectors}. It uses \eqref{eq:levelone}, \eqref{eq:RLLone} and the
characterization of the functions \(P_\lambda\) by the first of Macdonald's operators.
Theorem~\ref{thm:eigenm} is the corresponding result at every level.

\subsubsection{The \texorpdfstring{\(R\)}{R}-matrix}
The auxiliary space is the space \(\Aux:=\K^m[x]\) of polynomials in \(x\) with coefficients in
\(\K^m\). Let \(\ub{1},\dots,\ub{m}\) be the standard basis of \(\K^m\). An element of
\(\Aux^{\otimes N}\) is a sum of terms \(f\,\ub{\beta_1}\otimes\cdots\otimes\ub{\beta_N}\) with
\(f\in\K[x_1,\dots,x_N]\), where \(x_i\) is the variable of the \(i\)-th factor and \(\beta_i\) is its
color.

The \(R\)-matrix of this paper is an operator \(\RR\) on the infinite-dimensional space \(\Aux\otimes\Aux\). For \(n\geq1\) let
\(\Auxn{n}\) be the span of the first \(n\) vectors of the basis \(\ub{1},\dots,\ub{m}\), \(x\ub{1},\dots,x\ub{m}\),
\(x^2\ub{1},\dots\) of \(\Aux\). The operator \(\RR\) preserves \(\Auxn{n}\otimes\Auxn{n}\). On this subspace, and for the
basis in the opposite order, \(\Mt^{-1/2}\,\RR\) is the quantum \(\gl_n\) \(R\)-matrix of Gerstenhaber--Giaquinto--Schack
\cite{GerGS}, in the formulation of \cite[Definition~1.2]{Sch}, for the Belavin--Drinfeld triple that maps the \(i\)-th simple
root of \(\gl_n\) to the \((i+m)\)-th simple root for \(1\leq i<n-m\) (Proposition~\ref{prop:names}). The definition of this
\(R\)-matrix also contains a diagonal matrix, which is given in the proposition. From here on we call \(\RR\) the GGS \(R\)-matrix.
Let \(\swap\) exchange the variables \(x_1\) and \(x_2\) of a polynomial \(f\in\K[x_1,x_2]\). The
operator \(\RR\) is defined by
\begin{equation}\label{eq:R}
 \begin{aligned}
 \RR(f\,\ub{\alpha}\otimes\ub{\alpha})
  &:=\frac{(x_1-\Mt x_2)\,f+(\Mt-1)\,x_2\,\swap f}{x_1-x_2}\,\ub{\alpha}\otimes\ub{\alpha},\\
 \RR(f\,\ub{\alpha}\otimes\ub{\beta})
  &:=\Mt f\,\ub{\alpha}\otimes\ub{\beta}
    +(1-\Mt)\,x_2\,\frac{f-\swap f}{x_1-x_2}\,\ub{\beta}\otimes\ub{\alpha}
  &&(\alpha<\beta),\\
 \RR(f\,\ub{\alpha}\otimes\ub{\beta})
  &:=f\,\ub{\alpha}\otimes\ub{\beta}
    +(1-\Mt)\,\frac{x_1f-x_2\,\swap f}{x_1-x_2}\,\ub{\beta}\otimes\ub{\alpha}
  &&(\alpha>\beta).
 \end{aligned}
\end{equation}
The three quotients are polynomials. For \(m=1\) only the first formula occurs, and it is \eqref{eq:Rone}. For
\(i\neq j\) let \(\Rij{ij}\) be the operator on \(\Aux^{\otimes N}\) that acts by
\(\RR\) on the factors \(i\) and \(j\), in this order. The GGS \(R\)-matrix satisfies the Yang--Baxter equation without a spectral
parameter
\begin{equation}\label{eq:YBE}
 \Rij{12}\,\Rij{13}\,\Rij{23}=\Rij{23}\,\Rij{13}\,\Rij{12}.
\end{equation}

Let \(\Flip\) be the flip of the two factors of \(\Aux\otimes\Aux\). The Hecke operator \(\Hop\) on \(\Aux\otimes\Aux\) is defined by
the formulas \eqref{eq:T}. By Proposition~\ref{prop:hecke} it satisfies
\[
 \Hop=\Mt\,\Flip\,\RR^{-1},\qquad(\Hop-\Mt)(\Hop+1)=0.
\]
For \(1\leq i<N\) let \(\Hi{i}\) be the operator on \(\Aux^{\otimes N}\) that acts by \(\Hop\) on the factors \(i\) and \(i+1\).

\subsubsection{The exchange relation}
The ring \(\La^{\otimes m}\) of symmetric functions in \(m\)
alphabets \(\Xa{1},\dots,\Xa{m}\) is the polynomial ring over \(\K\) in the power sums \(\pX{n}{\alpha}\) with
\(n\geq1\) and \(1\leq\alpha\leq m\). For \(k\geq0\) put
\[
 \Vk{k}:=\Aux^{\otimes k}\otimes\La^{\otimes m}.
\]
An element of \(\Vk{k}\) is a sum of terms \(f\,\ub{\beta_1}\otimes\cdots\otimes\ub{\beta_k}\), where
\(f\) is a polynomial in \(x_1,\dots,x_k\) with coefficients in \(\La^{\otimes m}\). For \(k=1\) we write
\(x\) for \(x_1\). The degree of \(x_i\) is \(1\), the degree of \(\pX{n}{\alpha}\) is \(n\), and the
degree of \(\ub{\beta}\) is \(0\). For an operator \(B\) on \(\Vk{1}\) let \(B^{(i)}\) be the operator on
\(\Vk{k}\) that acts by \(B\) on the \(i\)-th factor \(\Aux\) and on \(\La^{\otimes m}\).

The Lax operator \(\Lax{m}\) of \cite[Definition~1.7]{HL} acts on the auxiliary Fock space
\(\Hsp{m}=\La^{\otimes m}[z^{-1}]\otimes\K^m\), where \(z^{-1}\) has degree \(1\).
Theorem~\ref{thm:RLL}(ii) identifies it with the following operator \(\Laxt{m}\) on \(\Vk{1}\).

Let \(\Dil\) be the operator on \(\Aux\) that multiplies \(x^k\ub{\beta}\) by \(\ww{\beta}\Mq^{-k}\), the content of the box
\(\bx{0}{k}{\beta}\). Let \(\Alim\) be the operator on \(\Vk{1}\) that Proposition~\ref{prop:limit} defines by the products
\(\Rij{12}\Rij{13}\cdots\Rij{1N}\) for large \(N\), as we explain after Theorem~\ref{thm:RLL}. It is invertible and depends only on
\(\Mt\), and Theorem~\ref{thm:entries} gives its matrix entries. Put
\begin{equation}\label{eq:Laxt}
 \Laxt{m}:=\Alim\,\Dil\qquad\text{on }\Vk{1}.
\end{equation}
For \(m=1\) and \(X=\Xa{1}\) this is the operator \eqref{eq:levelone} by Theorem~\ref{thm:entries}(i).

For
\(i\neq j\) let \(\Kf{ij}\) be the operator on \(\Vk{k}\) that multiplies
\(f\,\ub{\beta_1}\otimes\cdots\otimes\ub{\beta_k}\) by \(\Mt^{-1}\) if \(\beta_i<\beta_j\) and by \(1\) if
\(\beta_i\geq\beta_j\). Put
\begin{equation}\label{eq:Laxh}
 \Laxh{i}:=\Laxt{m}^{(i)}\,\prod_{j\neq i}\Kf{ij}\qquad\text{on }\Vk{k},\quad 1\leq i\leq k.
\end{equation}

\begin{theorem}[The exchange relation at level \(m\)]\label{thm:RLL}
\begin{enumerate}
\item[(i)] For all values of \(\ww{1},\dots,\ww{m}\in\K\), on \(\Vk{2}\),
\begin{equation}\label{eq:RLL}
 \Rij{12}\,\Laxh{1}\,\Laxh{2}=\Laxh{2}\,\Laxh{1}\,\Rij{12}.
\end{equation}
\item[(ii)] There is an isomorphism \(\Giso\colon\Hsp{m}\to\Vk{1}\) of graded vector spaces with
\[
 \Giso\,z^{-1}=x\,\Giso,\qquad \Giso\,\Lax{m}=\Laxt{m}\,\Giso.
\]
Every other isomorphism with these properties is a scalar multiple of \(\Giso\).
\end{enumerate}
\end{theorem}

At level one all \(\Kf{ij}\) are \(1\), and \eqref{eq:RLL} is \eqref{eq:RLLone}. At level \(m\geq2\)
the relation without the diagonal factors \(\Kf{12}\) and \(\Kf{21}\) is false
(Example~\ref{ex:RLL}), and we do not know a closed formula for \(\Giso\). We prove part (i) in
Section~\ref{sec:relation} and part (ii) in Section~\ref{sec:isos}. The geometric definition of \(\Lax{m}\) in \cite{HL} is symmetric
in the two coordinates of the plane, and the operator \(\Laxt{m}\) is not.
So, after another change of coordinates, \(\Lax{m}\) also satisfies the exchange relation with \(\Mq^{-1}\) in place of \(\Mt\) in
\(\RR\) and in the operators \(\Kf{ij}\) (Corollary~\ref{cor:second}).

We explain how \(\Laxt{m}\) and the exchange relation arise from finitely many particles. We consider \(N\) particles with \(m\)
colors, that is, vectors in \(\Aux^{\otimes N}\), and we fix the number \(M_\beta\) of the particles of every color \(\beta\). We
multiply the product \(\Rij{12}\Rij{13}\cdots\Rij{1N}\) from the right by the operator \(\Dil\) in the first factor, in which
\(\ww{\beta}\) is replaced by \(\ww{\beta}\Mt^{-(M_{\beta+1}+\dots+M_m)}\) for every \(\beta\). The result is conjugate to a multiple
of a Cherednik operator \cite{Cher94,TU}. It preserves the subspace of the vectors on which the Hecke operators
\(\Hi{2},\dots,\Hi{N-1}\) act by \(\Mt\). If all \(M_\beta\) are large enough, the elements of a given degree in this subspace are in
bijection with the elements of \(\Vk{1}\) of this degree (Lemma~\ref{lem:lift}). The result then becomes an operator on \(\Vk{1}\).
It is a polynomial in \(\Mt^{M_1},\dots,\Mt^{M_m}\) with the constant term \(\Laxt{m}\) (Theorem~\ref{thm:stable}(ii)), and
\(\Laxt{m}\) is its limit for \(M_1,\dots,M_m\to\infty\) in the \(\Mt\)-adic topology of \(\K\) (Theorem~\ref{thm:stable}(i)). In this
sense the Lax operator is the stable limit of products of \(R\)-matrices and a diagonal operator.

The exchange relation comes from the Yang--Baxter equation. For \(i=1,2\) we multiply the product
\(\Rij{i3}\Rij{i4}\cdots\Rij{iN}\) from the right by the same diagonal operator in the \(i\)-th factor. By \eqref{eq:YBE} and Proposition~\ref{prop:hecke}(iv) the two results satisfy an
exchange relation with \(\Rij{12}\), which is \eqref{eq:RLLfinite}.
On the vectors on which \(\Hi{3},\dots,\Hi{N-1}\) act by \(\Mt\),
they become operators on \(\Vk{2}\) in the same way as above. These are polynomials in
\(\Mt^{M_1},\dots,\Mt^{M_m}\) with the constant terms \(\Laxh{1}\) and \(\Laxh{2}\), and the constant term of the relation is
\eqref{eq:RLL}. The factors \(\Kf{12}\) and \(\Kf{21}\) come from the numbers of particles. For example, the product for \(i=2\)
contains only the particles \(2,\dots,N\). If the first particle has the color \(\gamma\), then only \(M_\gamma-1\) of them have the
color \(\gamma\), and this replaces \(\ww{\beta}\) by \(\Mt^{-1}\ww{\beta}\) for all \(\beta<\gamma\).

\subsubsection{Joint eigenvectors}
Awata, Feigin, Hoshino, Kanai, Shiraishi and Yanagida \cite[Proposition~3.8]{AFHKSY} characterize the generalized Macdonald functions
as eigenvectors of an operator on \(\La^{\otimes m}\) with given leading terms. We prove a theorem of this kind for the operators on
\(\La^{\otimes m}\) that are defined by \(\Laxt{m}\) as in \eqref{eq:Zone}.

Let \(\dplus\colon\La^{\otimes m}\to\Vk{1}\) be the operator of
Proposition~\ref{prop:dpm}. It is the stable limit of the inclusion of the space of the vectors on which
\(\Hi{1},\dots,\Hi{N-1}\) act by \(\Mt\) in the space of the vectors on which \(\Hi{2},\dots,\Hi{N-1}\) act by \(\Mt\). Let
\(\Orig\colon\Vk{1}\to\La^{\otimes m}\) be the operator that maps a vector to its coefficient of \(x^0\ub{1}\). At level one
\(\Orig=\Origone\), and \(\dplus\) is the operator in \eqref{eq:Zone}. For every \(m\) we put
\begin{equation}\label{eq:Zm}
 \Cartan{0}:=\Orig\,(1-\eta\,\Laxt{m})^{-1}\,\dplus\qquad\text{on }\La^{\otimes m}.
\end{equation}
The coefficient of \(\eta\) is the operator \(\Orig\,\Laxt{m}\,\dplus\).

For an \(m\)-tuple \(\bl=(\lambda^{(1)},\dots,\lambda^{(m)})\) of partitions let \(m_\bl\in\La^{\otimes m}\) be the product of the
monomial symmetric functions \(m_{\lambda^{(\alpha)}}\) in the alphabets \(\Xa{\alpha}\), \(1\leq\alpha\leq m\). We order the
\(m\)-tuples with the same number \(n\) of boxes by the dominance order on the positions \(\alpha+mk\) of the vectors \(x^k\ub{\alpha}\)
in the basis of \(\Aux\) above, as Uglov \cite[(2.5)]{Ugl} does for particles with spin. Let \(\nu(\bl)\) be the partition with the \(mn\)
parts \(\alpha+m\lambda^{(\alpha)}_i\), where \(1\leq\alpha\leq m\), \(1\leq i\leq n\), and \(\lambda^{(\alpha)}_i=0\) if
\(\lambda^{(\alpha)}\) has fewer than \(i\) rows. We write \(\bmu\leq\bl\) if \(\nu(\bmu)\leq\nu(\bl)\) in the dominance order. At level
one this is the dominance order of partitions. Let \(\Add{\bl}\) and \(\Remp{\bl}\) be the unions of the sets of the addable corners and
of the outer corners of \(\lambda^{(1)},\dots,\lambda^{(m)}\), where the corners of \(\lambda^{(\alpha)}\) have the color \(\alpha\).

\begin{theorem}[Joint eigenvectors at level \(m\)]\label{thm:eigenm}
\begin{enumerate}
\item[(i)] The coefficients of \(\Cartan{0}\) commute with each other.
\item[(ii)] For every \(m\)-tuple \(\bl\) of partitions the operator \(\Orig\,\Laxt{m}\,\dplus\) has a unique eigenvector of the form
\begin{equation}\label{eq:leading}
 I(\bl)=m_\bl+\sum_{\bmu<\bl}a_{\bl\bmu}\,m_\bmu,\qquad a_{\bl\bmu}\in\K.
\end{equation}
The vectors \(I(\bl)\) are a basis of \(\La^{\otimes m}\), and for every \(\bl\)
\begin{equation}\label{eq:eigenm}
 \Cartan{0}\,I(\bl)
 =\frac{\prod_{r\in\Remp{\bl}}(1-\eta\,\ceig{r})}{\prod_{b\in\Add{\bl}}(1-\eta\,\ceig{b})}\;I(\bl).
\end{equation}
\end{enumerate}
\end{theorem}

At level one \(P_\lambda\) is an eigenvector of \(\Origone\,\Laxt{1}\,\dplus\) by Theorem~\ref{thm:NS}, and it has the form
\eqref{eq:leading}, so \(I(\lambda)=P_\lambda\). For every \(m\) the automorphism \(\Gzero\) of Theorem~\ref{thm:traces}(ii) maps the
generalized Macdonald function of \(\bl\) to a multiple of \(I(\bl)\) (Section~\ref{sec:eigenvalues}). We prove
Theorem~\ref{thm:eigenm} in Section~\ref{sec:leading}. The commutation follows from the exchange relation as at level one. The form
\eqref{eq:leading} of the eigenvectors follows from the entries \eqref{eq:Rbasis} of the GGS \(R\)-matrix and from
Theorem~\ref{thm:stable}. Example~\ref{ex:leading} gives the order and the first eigenvectors at level two.

\subsubsection{The geometric \texorpdfstring{\(R\)}{R}-matrix}
In \cite{HL} the Lax operator is first defined by geometry, and symmetric functions are a model of the
\(K\)-theory on which it acts. We construct the \(R\)-matrix in the same setting.

Let \(\Gies{m}{n}\) be the moduli space of framed torsion-free sheaves on \(\Ptwo\) of rank \(m\) and second
Chern class \(n\), with the action of the torus of \cite[Section~1.1]{HL}. The torus acts on the coordinate
functions \(\cx,\cy\) of \(\mathbb C^2\subset\Ptwo\) with the weights \(\Mt^{-1},\Mq\) and on the framing
with the weights \(v_1,\dots,v_m\). For \(k\geq0\) let \(\Pk{k}\) be the space of the flags of framed sheaves
\begin{equation}\label{eq:flags}
 F_0\supset F_1\supset\cdots\supset F_k,\qquad \cy\,F_0\subset F_k,
\end{equation}
in which \(F_0\in\Gies{m}{n}\) for some \(n\geq0\) and all quotients \(\taut_i:=F_{i-1}/F_i\) have length one.
This is the parabolic Gieseker space of \cite[Section~5.2]{GoGS}. The \(\taut_i\) are line bundles on
\(\Pk{k}\). For a space \(X\) with an action of the torus let \(\Kth{X}\) be its localized equivariant
\(K\)-theory with coefficients in \(\K\). The space \(\Pk{k}\) is the disjoint union of its parts with
\(F_0\in\Gies{m}{n}\), \(n\geq0\), and \(\Kth{\Pk{k}}\) is the direct sum of the localized \(K\)-theories of these parts,
graded by \(n\). We use the same convention for the other spaces of flags. The operator that is the tensor
product with a line bundle is denoted by the symbol of the line bundle.

We recall the geometric Lax operator \cite[Definition~1.3]{HL}. It is the operator \(\taut_1^\vee\) on the
localized \(K\)-theory \(\Wsp{m}\) of the closed subspace of \(\Pk{1}\) where the quotient \(F_0/F_1\) is
supported at the origin. This subspace contains all fixed points of the torus on \(\Pk{1}\), so the
push-forward is an isomorphism \(\Wsp{m}\cong\Kth{\Pk{1}}\) that commutes with \(\taut_1^\vee\). The Lax
operator \(\Lax{m}\) is defined by an isomorphism \(\Hsp{m}\to\Wsp{m}\) of graded vector spaces
\cite[Theorem~1.6 and Definition~1.7]{HL}. With this push-forward it gives an isomorphism
\begin{equation}\label{eq:Omega}
 \Omap\colon\Hsp{m}\to\Kth{\Pk{1}},\qquad \Omap\,\Lax{m}=\taut_1^\vee\,\Omap.
\end{equation}

For the \(R\)-matrix we modify \(F_0\) twice. Let \(\Qtwo\) be the space of the pairs of framed sheaves
\(F_0\supset F_2\) with \(\cy\,F_0\subset F_2\) and a quotient \(F_0/F_2\) of length two, and let
\(\pi\colon\Pk{2}\to\Qtwo\) be the map that forgets \(F_1\). The fiber of \(\pi\) at \(F_0\supset F_2\) is
the space of the lines in \(F_0/F_2\) that are preserved by the multiplication by \(\cx\). In general it
consists of two points. For \(m=1\) Carlsson, Gorsky and Mellit \cite[Section~5.2]{CGM} compute the operators
\(\pi^*\pi_*\) at the fixed points and use them and the line bundles \(\taut_i\) for the action of the affine Hecke algebra
on \(\Kth{\Pk{k}}\). Gonz\'alez, Gorsky and Simental \cite[Section~5]{GoGS} extend this action to every \(m\).

\begin{definition}\label{def:geomR}
The geometric \(R\)-matrix is the operator
\[
 \GR:=\Mt\,(\pi^*\pi_*-1)\colon\Kth{\Pk{2}}\to\Kth{\Pk{2}}.
\]
\end{definition}

At a fixed point of the torus on \(\Pk{2}\) the sheaves \(F_0\), \(F_1\) and \(F_2\) are the fixed points of \(m\)-tuples \(\bl\),
\(\bl+b_1\) and \(\bl+b_1+b_2\) of partitions, where \(b_1\) and \(b_2\) are the two added boxes. Let
\(\fpt{\bl}{b_1,b_2}\in\Kth{\Pk{2}}\) be the class of the structure sheaf of this point, and let \(\ceig{1}\) and \(\ceig{2}\) be the
contents of \(b_1\) and \(b_2\).
Since \(\GR=(\Mt\,\pi^*\pi_*-1)+(1-\Mt)\), Lemma~\ref{lem:fixed}(i) gives
\[
 \GR\,\fpt{\bl}{b_1,b_2}=\frac{(1-\Mt)\,\ceig{1}}{\ceig{1}-\ceig{2}}\,\fpt{\bl}{b_1,b_2}
 +\frac{\Mt\ceig{1}-\ceig{2}}{\ceig{1}-\ceig{2}}\,\fpt{\bl}{b_2,b_1}.
\]
The last term is absent if the boxes cannot be added in the opposite order. The next theorem identifies \(\GR\) with the GGS
\(R\)-matrix composed with the flip, and the dual line bundles with products of \(\RR\) and the operators \(\Laxh{i}\).

\begin{theorem}[Comparison with the GGS \(R\)-matrix]\label{thm:geomR}
There are isomorphisms of graded vector spaces
\[
 \Omk{1}\colon\Vk{1}\to\Kth{\Pk{1}},\qquad \Omk{2}\colon\Vk{2}\to\Kth{\Pk{2}}
\]
with the following properties.
\begin{enumerate}
\item[(i)] \(\Omk{1}\,\Laxt{m}=\taut_1^\vee\,\Omk{1}\), and \(\Omk{1}^{-1}\,\Omap\) is an isomorphism
\(\Giso\) as in Theorem~\ref{thm:RLL}(ii).
\item[(ii)] \(\Omk{2}\,\RR\Flip=\GR\,\Omk{2}\).
\item[(iii)] \(\Omk{2}\,\RR\,\Laxh{1}=\taut_1^\vee\,\Omk{2}\) and
\(\Omk{2}\,\Mt\,\Laxh{2}\,\Laxh{1}=(\taut_1\otimes\taut_2)^\vee\,\Omk{2}\).
\end{enumerate}
\end{theorem}

The line bundle \(\taut_1\otimes\taut_2=\det(F_0/F_2)\) is a pull-back along \(\pi\). By the projection formula
the tensor product with its dual commutes with \(\pi^*\pi_*\), and hence with \(\GR\). Under \(\Omk{2}\) this is
the exchange relation \eqref{eq:RLL}, because \(\Flip\,\Laxh{2}\,\Laxh{1}\,\Flip=\Laxh{1}\,\Laxh{2}\). The proof of
Theorem~\ref{thm:geomR} uses the exchange relation, so this is an interpretation of \eqref{eq:RLL} and not a
second proof. We do not know a geometric description of the flip \(\Flip\) alone. We prove Theorem~\ref{thm:geomR} in
Section~\ref{sec:isos}.

The \(R\)-matrices of Maulik and Okounkov \cite{MO} are different. They are constructed from stable envelopes for a torus that acts
on the framing, they act on tensor products of the cohomology of quiver varieties, and they depend on a spectral parameter.

The next theorem describes the kernels of \(\GR\) and \(\GR^{-1}\). Apart from powers of \(\Mt^{1/2}\) they are the pull-backs of
the kernels of Bezrukavnikov and Riche \cite[Section~1.10]{BR} for the Grothendieck--Springer resolution. Let \(a_1\) and
\(a_2\) be the functions on \(\Pk{2}\) by which \(\cx\) acts on \(\taut_1\) and \(\taut_2\). Where \(a_1\neq a_2\) the multiplication by
\(\cx\) has exactly two eigenlines in \(F_0/F_2\), the line \(F_1/F_2\) for \(a_2\) and another line
\(F_1'/F_2\) for \(a_1\). The map \((F_0\supset F_1\supset F_2)\mapsto(F_0\supset F_1'\supset F_2)\) is an
involution of this open subset, which exchanges \(a_1\) and \(a_2\). Let
\(\Zex\subset\Pk{2}\times_{\Qtwo}\Pk{2}\) be the closure of its graph. Let \(\pr{1}\) and \(\pr{2}\) be the
projections of \(\Pk{2}\times_{\Qtwo}\Pk{2}\) to \(\Pk{2}\). The operator with the kernel \(\mathcal K\) is
\(\pr{2*}(\mathcal K\otimes\pr{1}^*(\cdot))\).

\begin{theorem}[The kernel of the \(R\)-matrix]\label{thm:kernel}
The space \(\Zex\) is smooth, and \(\Pk{2}\times_{\Qtwo}\Pk{2}\) is the union of \(\Zex\) and the diagonal. The
operator \(\GR^{-1}\) has the kernel \(\Ox{\Zex}\), and \(\GR\) has the kernel
\[
 \Mt\,\bigl(\pr{2}^*\taut_2\otimes\pr{1}^*\taut_1^{-1}\bigr)\otimes\Ox{\Zex}.
\]
\end{theorem}

We prove this theorem in Section~\ref{sec:kernel}. The Yang--Baxter equation has a similar description. Let \(B\) be the
exchange of the first and the third factor of \(\Aux^{\otimes3}\) followed by either side of \eqref{eq:YBE}. Under the isomorphism
\(\Omk{3}\colon\Vk{3}\to\Kth{\Pk{3}}\) of Theorem~\ref{thm:dyck} the kernel of \(B^{-1}\) is the structure sheaf of the closure of the
graph of the reversal of the order of three modifications (Corollary~\ref{cor:YBE}).

\subsubsection{The double Dyck path algebra}
The isomorphisms \(\Omk{1}\) and \(\Omk{2}\) of Theorem~\ref{thm:geomR} belong to a family of isomorphisms
\(\Omk{k}\colon\Vk{k}\to\Kth{\Pk{k}}\), \(k\geq0\), which is determined by an algebra that acts on both sides. We deduce
Theorem~\ref{thm:geomR} and Theorem~\ref{thm:RLL}(ii) from the properties of this family.

The algebra is the double Dyck path algebra, which Carlsson and Mellit introduced for their proof of the shuffle conjecture \cite{CM}. We
use the version of Carlsson, Gorsky and Mellit \cite[Definition~3.2.4]{CGM}. It acts on the sum of the spaces \(\Kth{\Pk{k}}\),
\(k\geq0\), by \cite[Theorem~6.0.1]{CGM} for \(m=1\) and by \cite[Section~5]{GoGS} for every \(m\). For \(m=1\) the space
\(\Kth{\Pk{k}}\) is identified in \cite[Theorem~1.0.1]{CGM} with the space of polynomials in \(k\) variables with symmetric functions
as coefficients. For every \(m\), Gonz\'alez, Gorsky and Simental prove that the module is a product of \(m\) copies of the module for
\(m=1\), twisted by the framing parameters \cite[Theorem~6.21]{GoGS}. The product of two modules is defined by the matrix
coefficients in bases of joint eigenvectors of the generators \(z_i\) \cite[Theorem~6.14]{GoGS}. We realize their module by explicit
operators on the spaces \(\Vk{k}\), and the exchange relation is one of the relations of the algebra.

The operators \(\Rij{ij}\) and \(\Hi{i}\) act on the factors \(\Aux\) of \(\Vk{k}\).
For \(k\geq1\) define
operators \(\zz{1},\dots,\zz{k}\) on \(\Vk{k}\) by
\begin{equation}\label{eq:zz}
 \zz{1}:=\Rij{12}\,\Rij{13}\cdots\Rij{1k}\,\Laxh{1},\qquad
 \zz{i+1}:=\Mt^{-1}\,\Hi{i}\,\zz{i}\,\Hi{i}\quad(1\leq i<k).
\end{equation}
On \(\Vk{1}\) the operator \(\zz{1}\) is the Lax operator \(\Laxt{m}\). On \(\Vk{2}\) we have \(\zz{1}=\RR\,\Laxh{1}\) and
\(\zz{2}=\Mt\,\Laxh{2}\,\RR^{-1}\), and the exchange relation \eqref{eq:RLL} is the relation \(\zz{1}\zz{2}=\zz{2}\zz{1}\). The
operators \(\dplus\colon\Vk{k}\to\Vk{k+1}\) and \(\dminus\colon\Vk{k}\to\Vk{k-1}\) are defined in Section~\ref{sec:dyckoperators}.
They are stable limits of an inclusion and of a symmetrization for finitely many particles. The notation \(\zz{i}\) is that of
\cite{CGM} with the indices in the opposite order, and these operators are not related to the variable \(z\) of \(\Hsp{m}\).

For \(1\leq i<k\) let \(\forg{i}\) be the map from \(\Pk{k}\) to the space of the flags without \(F_i\) that forgets \(F_i\). For
\(k=2\) this is the map \(\pi\) above. Let \(p^-,p^+\colon\Pk{k+1}\to\Pk{k}\) be the maps that forget the smallest sheaf
\(F_{k+1}\) and the largest sheaf \(F_0\), respectively. We write \(\pulm\) for the pull-back along \(p^-\) and \(\pushp\) for
the push-forward along \(p^+\).

\begin{theorem}[The polynomial representation at level \(m\)]\label{thm:dyck}
\begin{enumerate}
\item[(i)] The space \(\bigoplus_{k\geq0}\Vk{k}\) is a module over the double Dyck path algebra
\cite[Definition~3.2.4]{CGM} with \((\Mt,\Mq^{-1})\) in place of \((q,t)\). On \(\Vk{k}\) the generators \(d_+\) and \(d_-\) of
\cite{CGM} act by the operators \(\dplus\) and \(\dminus\), the generator \(T_i\) of \cite{CGM} acts by \(\Mt\,\Hinv{k-i}\), and
the generator \(z_i\) of \cite{CGM} acts by \(\zz{k+1-i}\).
\item[(ii)] There is a unique family of isomorphisms \(\Omk{k}\colon\Vk{k}\to\Kth{\Pk{k}}\), \(k\geq0\), of graded vector
spaces such that \(\Omk{0}(1)\) is the class of the point \(\Gies{m}{0}\) and
\begin{equation}\label{eq:isos}
 \begin{aligned}
 \Omk{k}\,\zz{i}&=\taut_i^\vee\,\Omk{k},&
 \Omk{k+1}\,\dplus&=(1-\Mt^{-1})\,\taut_{k+1}^\vee\,\pulm\,\Omk{k},\\
 \Omk{k}\,\Hi{i}&=(\Mt\,\pulf{i}\pushf{i}-1)\,\Omk{k},\qquad&
 \Omk{k-1}\,\dminus&=\frac{\Mq\Mt}{1-\Mt}\,\pushp\,\taut_1\,\Omk{k}.
 \end{aligned}
\end{equation}
\end{enumerate}
\end{theorem}

For \(k=2\) the equation for \(\Hi{1}\) in \eqref{eq:isos} is Theorem~\ref{thm:geomR}(ii), because \(\RR\Flip=\Hi{1}-\Mt+1\) by
Proposition~\ref{prop:hecke}(ii). We prove part (i) in Sections~\ref{sec:dyckoperators} and~\ref{sec:finiteN} and part (ii) in
Section~\ref{sec:isos}.
By (ii) the algebra also acts on the sum of the spaces \(\Kth{\Pk{k}}\), with the parameters \((\Mt,\Mq^{-1})\). The action of
\cite{CGM,GoGS} on these spaces belongs to the parameters \((\Mt^{-1},\Mq)\). Its generators correspond to \(\zz{i}^{-1}\) and to
multiples of \(\Hi{i}\), \(\dminus\,\zz{1}\) and \(\zz{k+1}^{-1}\,\dplus\) (Remark~\ref{rem:literature}). In this sense the spaces
\(\Vk{k}\) realize the module of \cite{GoGS}.

\subsubsection{The Hamiltonians as traces}
We give a second construction of the Hamiltonians of \cite{HL}, in which the commutation follows from the exchange relation.
For quantum matrix algebras and auxiliary spaces
of finite dimension (Remark~\ref{rem:qma}), and under conditions on the \(R\)-matrices, Isaev, Ogievetsky and Pyatov
\cite[Section~3]{IOP} prove that an exchange relation gives commuting traces, and Gurevich, Pyatov and Saponov
\cite[Theorem~2]{GPS} prove that these traces define a homomorphism from the ring of symmetric functions. We follow this
construction. Here the Hamiltonians are traces of products of Lax operators over the whole auxiliary space
\(\Aux=\K^m[x]\).

The Hamiltonians of \cite[Theorem~1.10]{HL} are operators on \(\La^{\otimes m}\). They are the traces over
\(\K^m\) of the constant terms in \(z^{-1}\) of the powers \(\Lax{m}^n\), \(n\geq1\), on the subspace
\(\La^{\otimes m}\otimes\K^m\subset\Hsp{m}\). For an \(m\)-tuple \(\bl\) of partitions let
\(\kket{\bl}\in\La^{\otimes m}\) be the multiple \cite[(24)]{HL} of the generalized Macdonald function of \(\bl\). The
Hamiltonians generate the same algebra as the Cartan operators \(\Hcar{k}\), \(k\geq1\), of \cite[(12)]{HL}, which are given by
\begin{equation}\label{eq:Hcar}
 \Hcar{k}\,\kket{\bl}=\Bigl(\,\sum_{\alpha=1}^m\ww{\alpha}^k
 -(1-\Mt^k)(1-\Mq^{-k})\sum_{b\in\bl}\ceig{b}^k\Bigr)\,\kket{\bl}.
\end{equation}

The operators \(\Hi{1},\dots,\Hi{k-1}\) define an action of the Hecke algebra \(\Heck{k}\) of the symmetric group \(\SG{k}\) on
\(\Aux^{\otimes k}\), with the quadratic relation \((\Hi{i}-\Mt)(\Hi{i}+1)=0\). For a partition \(\mu\) of \(k\) let
\(\idem{\mu}\in\Heck{k}\) be a primitive idempotent for \(\mu\) with coefficients in \(\mathbb Q(\Mt)\), where the partition
\((k)\) corresponds to the representation \(\Hi{i}\mapsto\Mt\). For \(k=2\) these are
\[
 \idem{(2)}=\frac{1+\Hi{1}}{1+\Mt},\qquad\idem{(1,1)}=\frac{\Mt-\Hi{1}}{1+\Mt}.
\]
On \(\Vk{k}\) put
\begin{equation}\label{eq:Lprod}
 \Lprod{k}:=\Laxh{k}\cdots\Laxh{2}\,\Laxh{1}\prod_{1\leq i<j\leq k}(\Kf{ij}\Kf{ji})^{-1}.
\end{equation}
The last factor multiplies \(f\,\ub{\beta_1}\otimes\cdots\otimes\ub{\beta_k}\) by \(\Mt^n\), where \(n\) is the number of the
pairs \(i<j\) with \(\beta_i\neq\beta_j\).
This factor is \(1\) at level one, and at level \(m\geq2\) it is needed for Theorem~\ref{thm:traces}(i).
The trace of an operator on \(\Vk{k}\) over the factors \(\Aux\) is the sum of its
diagonal entries for the basis of \(\Aux^{\otimes k}\), and these entries are operators on \(\La^{\otimes m}\). For the Schur
function \(s_\mu\in\La\) of a partition \(\mu\) of \(k\geq1\) define
\begin{equation}\label{eq:Ham}
 \Ham{s_\mu}:=\Tr_{\Aux^{\otimes k}}\bigl(\idem{\mu}\,\Lprod{k}\bigr).
\end{equation}
This trace is an infinite sum. It is a power series in \(\Mq^{-1}\) in which every coefficient is a finite sum
(Lemma~\ref{lem:trace}), and we expand the elements of \(\K\) in powers of \(\Mq^{-1/4}\). By \eqref{eq:traceform} the operator does not
depend on the choice of \(\idem{\mu}\). Put \(\Ham{1}:=1\), and define \(\Ham{F}\) for
every symmetric function \(F\in\La\) by linearity. In particular \(\Ham{p_1}=\Tr_\Aux\,\Laxt{m}\) for the power sum
\(p_1=s_{(1)}\).

For an \(m\)-tuple \(\bl\) let \(\Bx{\bl}\) be the set of the boxes \(\bx{i}{j}{\alpha}\) with \(1\leq\alpha\leq m\) and
\(j\geq0\), where \(i\) is the number of the boxes of \(\bl\) in the column \(j\) of the color \(\alpha\). These are the first
boxes below the columns of \(\bl\), including the empty columns.
This set is infinite. The value of \(s_\mu\) at the contents \(\ceig{b}\), \(b\in\Bx{\bl}\), is a power series in \(\Mq^{-1}\), and
the value of every \(F\in\La\) is defined by linearity.

\begin{theorem}[The Hamiltonians as traces]\label{thm:traces}
\begin{enumerate}
\item[(i)] The map \(F\mapsto\Ham{F}\) is a homomorphism of rings. In particular the operators \(\Ham{F}\) commute with each
other.
\item[(ii)] There is an automorphism \(\Gzero\) of the graded vector space \(\La^{\otimes m}\) such that, for all
\(F\in\La\) and all \(\bl\),
\[
 \Ham{F}\,\Gzero\,\kket{\bl}=F\bigl(\ceig{b}\mid b\in\Bx{\bl}\bigr)\,\Gzero\,\kket{\bl}.
\]
\item[(iii)] For this automorphism, \(\Gzero\,\Hcar{k}\,\Gzero^{-1}=(1-\Mq^{-k})\,\Ham{p_k}\) for all \(k\geq1\).
\end{enumerate}
\end{theorem}

We prove this theorem in Section~\ref{sec:traces}. By (ii) and (iii) the matrix entries of \(\Ham{F}\) are expansions of
elements of \(\K\). By (iii), conjugation by \(\Gzero\) maps the algebra generated by the Hamiltonians of
\cite[Theorem~1.10]{HL} to the algebra of the operators \(\Ham{F}\). Section~\ref{sec:comparison} compares the two constructions. At
level one (ii) and (iii) hold with \(\Gzero=1\) (Section~\ref{sec:eigenvalues}), and the operators \(\Ham{F}\) commute by
Theorem~\ref{thm:levelone}(ii), without a truncation to finitely many particles.

By \cite[Proposition~5.7]{HL} the first Hamiltonian \cite[(3.4)]{KS} of the finite-difference Benjamin--Ono system of
Koroteev and Sciarappa is the Cartan operator \(\Hcar{-1}\), with the eigenvalues in \eqref{eq:Hcar} for \(k=-1\). The trace of
the inverse operator \(\Laxt{m}^{-1}\) over \(\Aux\) is a power series in \(\Mq\), and
\[
 (1-\Mq)\,\Tr_\Aux\,\Laxt{m}^{-1}=\Gzero\,\Hcar{-1}\,\Gzero^{-1}
\]
(Proposition~\ref{prop:inverse}).
The matrix entries of this trace are expansions of elements of \(\K\) at \(\Mq=0\), and those of the operators \(\Ham{F}\) are
expansions at \(\Mq=\infty\). As operators over \(\K\) they commute by Theorem~\ref{thm:traces}(ii).

\subsection{Relation to the literature}\label{sec:literature}

We have not found the identity in Theorem~\ref{thm:geomR}(ii) or the kernels of Theorem~\ref{thm:kernel} in the literature. For
\(m\geq2\) we have also not found the exchange relation \eqref{eq:RLL}, Theorem~\ref{thm:eigenm}, a realization of the module of
\cite{GoGS} by explicit
operators on polynomials and symmetric functions, or the traces in Theorem~\ref{thm:traces}. The following results are related to
ours. Appendix~\ref{sec:conventions} translates the conventions of the cited papers.

At level one Nazarov and Sklyanin restrict the first Cherednik operator to the polynomials that are symmetric in the other
variables. They compute its limit for infinitely many variables \cite[Theorem~3.1]{NS19}, and they derive the Lax operator for
Macdonald functions from it \cite[Section~3.3]{NS19}. In terms of the power sums
\(p_n[X]+x^n\)
the operator \(\Laxt{1}\) of
\eqref{eq:levelone} is \(\ww{1}\) times their limit.
Feigin, Hashizume, Hoshino, Shiraishi and Yanagida \cite[Theorems~1.5 and~1.19]{FHHSY} construct commuting operators on symmetric
functions in infinitely many variables from a commutative shuffle algebra. The Macdonald functions are their joint eigenvectors.
Ion and Wu \cite[Theorems~7.13 and~7.14]{IW} prove that the module of
Carlsson and Mellit is isomorphic to a module on which the generators \(z_i\) act by limits of Cherednik operators. Bechtloff
Weising and Orr \cite[Theorem~6.12]{OBW} prove that the isomorphism of \cite[Theorem~1.0.1]{CGM} maps multiples of the classes
of the fixed points to modified partially symmetric Macdonald functions. Johnson \cite[Section~2]{Johnson}
describes a modified form of the Cremmer--Gervais matrices, which satisfies the modified Yang--Baxter equation, in terms of the
double affine Hecke algebra of \(GL_2\).

Takemura and Uglov \cite[Section~6]{TU} use the Cherednik operators for particles with \(m\) colors to construct an action of
the quantum toroidal algebra on the \(q\)-deformed Fock space, which is a limit of \(q\)-wedge products for infinitely many
particles. In the Jack case without framing parameters, Khoroshkin, Matushko and Sklyanin \cite{KMS} and Nazarov
\cite[Theorem~2.2]{Naz} compute the limit of the Heckman--Dunkl operators for infinitely many particles with spin, and they
derive commuting Hamiltonians and an action of the Yangian of \(\gl_m\) from it.
For finitely many particles, Uglov \cite[Theorem~7.6]{Ugl} proves a triangularity as in Theorem~\ref{thm:eigenm} for the spin
Calogero--Sutherland model with antisymmetric wave functions, and Arakawa, Suzuki and Tsuchiya
\cite[Corollary~2.4.7 and Proposition~5.2.3]{AST} construct joint eigenvectors from intertwiners of the degenerate double affine Hecke
algebra.
Bechtloff Weising \cite[Corollary~6.6]{BW2}
constructs modules over the double Dyck path algebra from polynomials in \(r\) sets of variables. They depend on parameters
\(q_1,\dots,q_r\) and not on framing parameters.

For \(n\) particles and an auxiliary space of dimension \(n\), Antonov, Hasegawa and
Zabrodin \cite[(5.10), (5.11)]{AHZ} obtain the Macdonald operators as traces of the L-operator and of fused L-operators. For the
elliptic \(R\)-matrix of Belavin, Hasegawa \cite[Theorem~2]{Has} computes the traces, and they are conjugate to the commuting
operators of Ruijsenaars \cite[Proposition~2]{Has}. Arutyunov, Klabbers and Olivucci \cite[(3.29)]{AKO} give an exchange relation for the Lax matrix of the hyperbolic
Ruijsenaars--Schneider model with finitely many particles. The \(R\)-matrices in this relation depend on the positions of the
particles. They conjecture a trace formula for commuting Hamiltonians \cite[(3.32)]{AKO}. Arutyunov, Hardi and Klabbers
\cite[(3.12), (4.1)]{AHK} obtain the same relation and the same trace formula for particles with spin. Litvinov and Vilkoviskiy
\cite[Section~3.3]{LV} obtain the commuting Hamiltonians of the differential version of the \(\gl_m\) Benjamin--Ono system from
the \(R\)-matrix of the affine Yangian of \(\gl_1\).
For Jack functions Proch\'azka \cite[(3.69), (4.20)]{Pro} identifies the commuting operators of Nazarov and Sklyanin with vacuum matrix
elements of an \(R\)-matrix of the same Yangian by a comparison of the eigenvalues.
Haouzi and Jeong \cite[(3.66)]{HJ} derive an exchange relation for Miura
operators from the universal \(R\)-matrix of the quantum toroidal algebra of \(\gl_1\).

Remark~\ref{rem:aybe} describes the relation of the GGS \(R\)-matrices to constructions of Polishchuk \cite{Pol} and of Lekili and
Polishchuk \cite{LP}.

\subsection{Plan of the paper}

In Section~\ref{sec:levelone} we prove Theorems~\ref{thm:levelone} and~\ref{thm:NS} on level one. Section~\ref{sec:hecke} contains
the known results on the GGS \(R\)-matrix and on the affine Hecke algebra that we use. In Section~\ref{sec:limit} we prove that the
Lax operator is a stable limit of products of \(R\)-matrices, and we deduce the exchange relation at every level, which is
Theorem~\ref{thm:RLL}(i). Section~\ref{sec:entries} gives formulas for the matrix entries of the Lax operator. In
Section~\ref{sec:dyck} we prove Theorem~\ref{thm:dyck}(i), construct a basis of joint eigenvectors, which we use in the last two
sections, and prove Theorem~\ref{thm:eigenm}.
In Section~\ref{sec:geometry} we compare these eigenvectors with the fixed points of the torus and prove
Theorems~\ref{thm:RLL}(ii), \ref{thm:geomR}, \ref{thm:kernel} and~\ref{thm:dyck}(ii). In Section~\ref{sec:traces} we prove
Theorem~\ref{thm:traces} on the Hamiltonians. Examples~\ref{ex:limit}, \ref{ex:RLL}, \ref{ex:entries}, \ref{ex:joint},
\ref{ex:geomR} and~\ref{ex:traces} compute the operators of these sections at level two in the lowest degrees.

\subsection{Acknowledgements and AI usage}

The inspiring idea of finding an RLL relation for the Nazarov--Sklyanin Lax
operator (at level one) was first discussed with Alex Moll at Darwin's Ltd.\ coffee house, Cambridge, MA, in 2015. The author thanks Moll for comments on an early draft of this paper, and
Jean-Emile Bourgine for helpful discussions during this project.

The paper is primarily
AI-generated, under the direction of the author. The text and the proofs were written by Claude Opus~5.6 (Anthropic). Claude
Fable~5.2 (Anthropic) and GPT-6.3 Astra (OpenAI) were used to check the proofs and the calculations.

\section{Level one}\label{sec:levelone}

In Section~\ref{sec:exchangeone} we prove Theorem~\ref{thm:levelone} and write the operators on the elements of degree \(1\) as
matrices. In Section~\ref{sec:eigenvectors} we deduce Theorem~\ref{thm:NS} from the exchange relation.
Theorem~\ref{thm:levelone}(ii) and the commutation in Theorem~\ref{thm:NS} are also the case \(m=1\) of
Theorem~\ref{thm:RLL}(i) and of Lemma~\ref{lem:cartan}. We prove them separately, because at level one the formula
\eqref{eq:levelone} is explicit and no limit of finitely many particles is needed.
The proofs in this section do not use the later sections.

\subsection{Proof of the exchange relation}\label{sec:exchangeone}

\begin{proof}[Proof of Theorem~\ref{thm:levelone}]
(i) By \cite[Theorem~1.8]{HL} the Lax operator is a product of four factors, and one of them is a companion matrix. At level one this
matrix is the number \(\ww{1}\).
The other three factors do not depend on \(\ww{1}\) by \cite[Theorems~3.8(i) and~4.4 and Corollary~3.10]{HL}, and their product is
that of \cite[(1)]{HL}, where the projection is written as a separate factor.
We
denote the substitution \(p_n[X]\mapsto p_n[X]+(\Mq^{-n}-1)z^{-n}\) by \(X\mapsto X+(\Mq^{-1}-1)z^{-1}\).
Hence
\[
 \Lax{1}f(z^{-1};X)=\ww{1}\,[\xi^0]\,
 \frac{\Exp\bigl[(1-\Mt)\bigl(X+(\Mq^{-1}-1)z^{-1}\bigr)/\xi\bigr]}{1-\Mt\Mq^{-1}z^{-1}/\xi}\,
 f\bigl(\xi;X+(\Mq^{-1}-1)z^{-1}\bigr).
\]
We use the same notation for other substitutions, so that \((\Giso f)(x;X)=f(x;\Mq^{-1}X+x)\). The homomorphism \(\Giso\) is
bijective, and its inverse maps \(x\) to \(z^{-1}\) and \(p_n[X]\) to \(\Mq^n(p_n[X]-z^{-n})\). Since \(\Giso\) maps
\(X+(\Mq^{-1}-1)z^{-1}\) to \(\Mq^{-1}(X+x)\), and since
\(\Exp[(1-\Mt)\Mq^{-1}x/\xi]=(1-\Mt\Mq^{-1}x/\xi)/(1-\Mq^{-1}x/\xi)\),
\[
 \Giso\,\Lax{1}f=\ww{1}\,[\xi^0]\,
 \frac{\Exp\bigl[(1-\Mt)\Mq^{-1}X/\xi\bigr]}{1-\Mq^{-1}x/\xi}\,f\bigl(\xi;\Mq^{-1}(X+x)\bigr).
\]
The constant term does not change if \(\xi\) is replaced by \(\Mq^{-1}\xi\). It is then \(\Laxt{1}\,\Giso f\) by
\eqref{eq:levelone}, because \((\Giso f)(\Mq^{-1}\xi;X+x-\xi)=f(\Mq^{-1}\xi;\Mq^{-1}(X+x))\).

(ii) For \(f\in\La[x_1,x_2]\) put
\[
 f^\sharp(\xi_1,\xi_2):=\ww{1}^2\,\Exp\bigl[(1-\Mt)X/\xi_1\bigr]\,\Exp\bigl[(1-\Mt)X/\xi_2\bigr]\,
 f(\Mq^{-1}\xi_1,\Mq^{-1}\xi_2;X+x_1+x_2-\xi_1-\xi_2).
\]
In \(\Laxt{1}^{(1)}\Laxt{1}^{(2)}f\) the operator \(\Laxt{1}^{(1)}\) substitutes \(X+x_1-\xi_1\) for \(X\) in
\(\Laxt{1}^{(2)}f\). This multiplies \(\Exp[(1-\Mt)X/\xi_2]\) by
\[
 \Exp\bigl[(1-\Mt)(x_1-\xi_1)/\xi_2\bigr]=\frac{(\xi_2-\Mt x_1)(\xi_2-\xi_1)}{(\xi_2-x_1)(\xi_2-\Mt\xi_1)}.
\]
Hence \(\Laxt{1}^{(1)}\Laxt{1}^{(2)}f=[\xi_1^0\xi_2^0]\,\Gamma(x_1,x_2;\xi_1,\xi_2)\,f^\sharp(\xi_1,\xi_2)\) with
\[
 \Gamma(x_1,x_2;\xi_1,\xi_2):=
 \frac{\xi_1\xi_2\,(\xi_2-\Mt x_1)(\xi_2-\xi_1)}{(\xi_1-x_1)(\xi_2-x_1)(\xi_2-x_2)(\xi_2-\Mt\xi_1)},
\]
expanded in powers of \(x_i/\xi_j\) and \(\xi_1/\xi_2\). We exchange the indices \(1\) and \(2\) and obtain
\(\Laxt{1}^{(2)}\Laxt{1}^{(1)}f=[\xi_1^0\xi_2^0]\,\Gamma(x_2,x_1;\xi_2,\xi_1)\,f^\sharp(\xi_1,\xi_2)\), where
\(\Gamma(x_2,x_1;\xi_2,\xi_1)\) is expanded in powers of \(x_i/\xi_j\) and \(\xi_2/\xi_1\).

We apply both sides of \eqref{eq:RLLone} to \(f\). The function \(f^\sharp\) is symmetric in \(x_1\) and \(x_2\), so on the left
side \(\RR\) acts only on \(\Gamma\). By \eqref{eq:Rone} the left side is \([\xi_1^0\xi_2^0]\,\Gamma'\,f^\sharp(\xi_1,\xi_2)\) with
\[
 \Gamma':=\frac{(x_1-\Mt x_2)\,\Gamma(x_1,x_2;\xi_1,\xi_2)-(1-\Mt)\,x_2\,\Gamma(x_2,x_1;\xi_1,\xi_2)}{x_1-x_2}.
\]
On the right side \(f\) is replaced by \(\RR f\). Since \(X+x_1+x_2-\xi_1-\xi_2\) is symmetric in \(\xi_1\) and \(\xi_2\),
\eqref{eq:Rone} gives
\[
 (\RR f)^\sharp(\xi_1,\xi_2)
 =\frac{(\xi_1-\Mt\xi_2)\,f^\sharp(\xi_1,\xi_2)-(1-\Mt)\,\xi_2\,f^\sharp(\xi_2,\xi_1)}{\xi_1-\xi_2}.
\]
We split the right side into the two constant terms with \(f^\sharp(\xi_1,\xi_2)\) and with \(f^\sharp(\xi_2,\xi_1)\). In both of
them \(1/(\xi_1-\xi_2)\) is expanded in the same way as \(\Gamma(x_2,x_1;\xi_2,\xi_1)\), in powers of \(\xi_2/\xi_1\). In the
second one we exchange the names of \(\xi_1\) and \(\xi_2\), and it is then expanded in powers of \(\xi_1/\xi_2\). So the right
side is \([\xi_1^0\xi_2^0]\,\Gamma''\,f^\sharp(\xi_1,\xi_2)\) with
\[
 \begin{aligned}
 \Gamma''&:=\frac{\xi_1-\Mt\xi_2}{\xi_1-\xi_2}\,\Gamma(x_2,x_1;\xi_2,\xi_1)
  -\frac{(1-\Mt)\,\xi_1}{\xi_2-\xi_1}\,\Gamma(x_2,x_1;\xi_1,\xi_2)\\
 &=\frac{\xi_1\xi_2\,(\xi_1-\Mt x_2)}{(\xi_1-x_1)(\xi_1-x_2)(\xi_2-x_2)}
  -\frac{(1-\Mt)\,\xi_1^2\xi_2\,(\xi_2-\Mt x_2)}{(\xi_1-x_2)(\xi_2-x_1)(\xi_2-x_2)(\xi_2-\Mt\xi_1)}.
 \end{aligned}
\]
The first summand contains no factor with both \(\xi_1\) and \(\xi_2\), so \(\Gamma'\) and \(\Gamma''\) are both expanded in
powers of \(x_i/\xi_j\) and \(\xi_1/\xi_2\). It is therefore enough to prove that \(\Gamma'=\Gamma''\) as rational functions.

As functions of \(x_1\) both are \(0\) at \(\infty\), and they have at most simple poles, at \(\xi_1\) and at \(\xi_2\). Indeed the
numerator of \(\Gamma'\) is \(0\) for \(x_1=x_2\). At \(x_1=\xi_1\) the functions \((\xi_1-x_1)\,\Gamma'\) and
\((\xi_1-x_1)\,\Gamma''\) both have the value \(\xi_1\xi_2\,(\xi_1-\Mt x_2)\,(\xi_1-x_2)^{-1}(\xi_2-x_2)^{-1}\). At \(x_1=\xi_2\)
the value of \((\xi_2-x_1)\,\Gamma'\) is
\[
 -\frac{(1-\Mt)\,\xi_1\xi_2\,(\xi_2-\Mt x_2)}{(\xi_2-x_2)^2(\xi_2-\Mt\xi_1)}
 \Bigl(\xi_2+\frac{x_2\,(\xi_2-\xi_1)}{\xi_1-x_2}\Bigr)
 =-\frac{(1-\Mt)\,\xi_1^2\xi_2\,(\xi_2-\Mt x_2)}{(\xi_1-x_2)(\xi_2-x_2)(\xi_2-\Mt\xi_1)},
\]
and this is the value of \((\xi_2-x_1)\,\Gamma''\). Hence \(\Gamma'=\Gamma''\).
\end{proof}

The homomorphism \(\Giso\) preserves the degree and maps \(z^{-1}\) to \(x\). So by (i) it is the isomorphism of
Theorem~\ref{thm:RLL}(ii) with \(\Giso(1)=1\).

\begin{example}\label{ex:levelone}
We write \(p_1\) for \(p_1[X]\). In the basis \(p_1,x_1,x_2\) of the elements of degree \(1\) in \(\La[x_1,x_2]\), with the images
of the basis vectors as columns,
\[
 \Laxt{1}^{(1)}=\ww{1}\begin{pmatrix}\Mt&\Mq^{-1}(1-\Mt)&0\\0&\Mq^{-1}&0\\0&0&1\end{pmatrix},\quad
 \Laxt{1}^{(2)}=\ww{1}\begin{pmatrix}\Mt&0&\Mq^{-1}(1-\Mt)\\0&1&0\\0&0&\Mq^{-1}\end{pmatrix},\quad
 \RR=\begin{pmatrix}1&0&0\\0&1&0\\0&1-\Mt&\Mt\end{pmatrix}.
\]
Both sides of \eqref{eq:RLLone} are
\[
 \ww{1}^2\begin{pmatrix}\Mt^2&\Mq^{-1}(1-\Mt)&\Mq^{-1}\Mt(1-\Mt)\\0&\Mq^{-1}&0\\0&\Mq^{-1}(1-\Mt)&\Mq^{-1}\Mt\end{pmatrix}.
\]
The operators \(\Laxt{1}^{(1)}\) and \(\Laxt{1}^{(2)}\) do not commute. The images of \(x_1\) under
\(\Laxt{1}^{(1)}\Laxt{1}^{(2)}\) and \(\Laxt{1}^{(2)}\Laxt{1}^{(1)}\) are
\(\ww{1}^2\Mq^{-1}\bigl(x_1+(1-\Mt)\,p_1\bigr)\) and \(\ww{1}^2\Mq^{-1}\bigl(x_1+\Mt(1-\Mt)\,p_1\bigr)\).
\end{example}

\subsection{The Macdonald functions as joint eigenvectors}\label{sec:eigenvectors}

We first compare the series \eqref{eq:Zone} for \(\ww{1}=1\) with \cite{NS}. In terms of the power sums \(p_n[X]+x^n\) the operator
\(\Laxt{1}\) is the operator \(Z\) of \cite[Theorem~3.1]{NS19}, \(\dplus\) is the inclusion \(\delta\) of the symmetric functions in
\cite[(3.10)]{NS19}, and \(\Origone\) is the projection to the terms without \(x\). Hence
\(\mathbf Z_0(-u)=(1+u+u\,J(u))^{-1}\) with the series \(J(u)\) of \cite[Section~3.3]{NS19} by \cite[(3.15)]{NS19}. The generating
function of \cite[(2.2)]{NS} is \(I(u)=u^{-1}J(-u^{-1})\) by the end of \cite[Section~3.3]{NS19}. So
\(I(u)=1-u^{-1}-\mathbf Z_0(u^{-1})^{-1}\).
The proof of Theorem~\ref{thm:NS} does not use this comparison.

The next lemma deduces the commutation from relations of an affine Hecke algebra. Section~\ref{sec:cartan} uses it at every level.

\begin{lemma}\label{lem:symmetric}
Let \(T\), \(y\) and \(y'\) be operators on a vector space over \(\K\) with
\begin{equation}\label{eq:affinetwo}
 (T-\Mt)(T+1)=0,\qquad y\,y'=y'\,y,\qquad T\,y\,T=\Mt\,y'.
\end{equation}
Let \(\phi\) be a linear map to this space with \(T\,\phi=\Mt\,\phi\), and let \(\omega\) be a linear map from this space with
\(\omega\,T=\Mt\,\omega\).
\begin{enumerate}
\item[(i)] For all \(i,j\geq0\) we have \(\omega\,y^i\,T^{-1}\,y^j\,\phi=\omega\,y^j\,T^{-1}\,y^i\,\phi\).
\item[(ii)] For a formal variable \(\eta\) we have
\(\Mt\,T^{-1}\,(1-\eta\,y)^{-1}\,\phi=(1-\eta\,y')^{-1}\,(1-\eta\Mt\,y)\,(1-\eta\,y)^{-1}\,\phi\).
\end{enumerate}
\end{lemma}

\begin{proof}
The relations \eqref{eq:affinetwo} give
\begin{equation}\label{eq:affinemove}
 \Mt\,T^{-1}=T-\Mt+1,\qquad T\,y=y'\,(T-\Mt+1),\qquad(T-\Mt+1)\,y'=y\,T.
\end{equation}

(i) Let \(\mathcal A\) be the algebra with the generators \(T^{\pm1},y,y'\) and the relations \eqref{eq:affinetwo}. The relations do not
change if the order of the factors in every product is reversed. So \(\mathcal A\) has an anti-automorphism \(h\mapsto h^*\) with
\(T^*=T\), \(y^*=y\) and \(y'^*=y'\). By \eqref{eq:affinemove} every element of \(\mathcal A\) is a linear combination of products
\(h=g\,T^e\), where \(g\) is a polynomial in \(y\) and \(y'\), and \(e\in\{0,1\}\). Since \(y\) and \(y'\) commute, \(h^*=T^e\,g\), and
\(\omega\,h\,\phi=\Mt^e\,\omega\,g\,\phi=\omega\,h^*\,\phi\). Hence \(\omega\,h\,\phi=\omega\,h^*\,\phi\) for all \(h\in\mathcal A\). For
\(h=y^i\,T^{-1}\,y^j\) this is (i).

(ii) By \eqref{eq:affinemove}, \(T\) commutes with \(y+y'\) and with \(yy'\), and
\((T-\Mt+1)(1-\eta\,y')\,\phi=(1-\eta\Mt\,y)\,\phi\). We multiply this equation from the left by the inverse of
\((1-\eta\,y)(1-\eta\,y')\), which commutes with \(T\).
\end{proof}

\begin{proof}[Proof of Theorem~\ref{thm:NS}]
\emph{Step 1.} We apply the lemma on \(\La[x_1,x_2]\). Let \(\Flip\) exchange the variables \(x_1\) and \(x_2\). By \eqref{eq:Rone} the
operator \(\RR\,\Flip\) is linear over the polynomials that are symmetric in \(x_1\) and \(x_2\), and it maps \(1\) to \(1\) and \(x_2\) to
\(x_1+x_2-\Mt x_2\). Since \(1\) and \(x_2\) generate \(\La[x_1,x_2]\) over these polynomials,
\((\RR\,\Flip-1)(\RR\,\Flip+\Mt)=0\). In particular \(\RR\) is invertible, and
\begin{equation}\label{eq:heckeone}
 \Hi{1}:=\Mt\,\Flip\,\RR^{-1}=\RR\,\Flip+\Mt-1,\qquad\zz{1}:=\RR\,\Laxt{1}^{(1)},\qquad\zz{2}:=\Mt\,\Laxt{1}^{(2)}\,\RR^{-1}
\end{equation}
satisfy \eqref{eq:affinetwo} with \(T=\Hi{1}\), \(y=\zz{1}\) and \(y'=\zz{2}\). Indeed \((\Hi{1}-\Mt)(\Hi{1}+1)=0\), the exchange
relation \eqref{eq:RLLone} is \(\zz{1}\zz{2}=\zz{2}\zz{1}\), and \(\Hi{1}\zz{1}\Hi{1}=\Mt\,\zz{2}\) because
\(\Flip\,\Laxt{1}^{(1)}\,\Flip=\Laxt{1}^{(2)}\).

For \(f\in\La[x_1]\) put \((\dplus f)(x_1,x_2;X):=f(x_1;X+x_2)\), and for \(F\in\La[x_1,x_2]\) let \(\Origone F\in\La[x_1]\) be the value of
\(F\) at \(x_2=0\). On \(\La\) the operator \(\dplus\), and on \(\La[x_1]\) the operator \(\Origone\), are those of \eqref{eq:Zone} with
\(x=x_1\). So \(\dplus^2\) maps \(\La\) to \(\La[x_1,x_2]\), and \(\Origone^2\) maps \(\La[x_1,x_2]\) to \(\La\). We have
\begin{equation}\label{eq:origone}
 \begin{aligned}
 \Origone\,\RR&=\Origone,&\Origone\,\zz{1}&=\Laxt{1}\,\Origone&&\text{on }\La[x_1,x_2],\\
 \dplus\,\Origone&=\Origone\,\Flip\,\dplus,\qquad&\dplus\,\Laxt{1}&=\zz{1}\,\dplus\qquad&&\text{on }\La[x_1].
 \end{aligned}
\end{equation}
The first equation holds because the second summand in \eqref{eq:Rone} contains the factor \(x_2\). It implies the second one, because
\(\Laxt{1}^{(1)}\) does not act on \(x_2\). In the third one both sides map \(f\) to \(f(0;X+x_1)\). For the last one we apply
\eqref{eq:levelone} to \(\dplus f\). The function \(f(\Mq^{-1}\xi;X+x_1+x_2-\xi)\) is symmetric in \(x_1\) and \(x_2\), so in
\(\zz{1}\,\dplus f\) the operator \(\RR\) acts only on the factor \(1/(1-x_1/\xi)\), and by \eqref{eq:Rone}
\[
 \RR\,\frac1{1-x_1/\xi}=\frac{1-\Mt x_2/\xi}{(1-x_1/\xi)(1-x_2/\xi)}=\frac{\Exp[(1-\Mt)x_2/\xi]}{1-x_1/\xi}.
\]
This is the factor in \(\dplus\,\Laxt{1}f\).

For \(\zeta\in\La\) the element \(\dplus^2\zeta=\zeta(X+x_1+x_2)\) is symmetric in \(x_1\) and \(x_2\), so
\(\RR\,\Flip\,\dplus^2=\dplus^2\). The operator \(\Origone^2\) is the value at \(x_1=x_2=0\), so
\(\Origone^2\,\RR\,\Flip=\Origone^2\,\Flip=\Origone^2\). By \eqref{eq:heckeone}, \(\Hi{1}\,\dplus^2=\Mt\,\dplus^2\) and
\(\Origone^2\,\Hi{1}=\Mt\,\Origone^2\). So the lemma applies to \(\phi=\dplus^2\) and \(\omega=\Origone^2\).

\emph{Step 2.} We prove that the coefficients of \(\Cartan{0}\) commute. By \eqref{eq:origone} and
\(\RR\,\Flip=\Mt\,\Hinv{1}\), for all \(i,j\geq0\)
\[
 \Origone\,\Laxt{1}^i\,\dplus\cdot\Origone\,\Laxt{1}^j\,\dplus
 =\Origone\,\Laxt{1}^i\,\Origone\,\RR\,\Flip\,\dplus\,\Laxt{1}^j\,\dplus
 =\Mt\,\Origone^2\,\zz{1}^i\,\Hinv{1}\,\zz{1}^j\,\dplus^2 .
\]
By Lemma~\ref{lem:symmetric}(i) the right side does not change if \(i\) and \(j\) are exchanged.

\emph{Step 3.} We prove that the \(P_\lambda\) are joint eigenvectors. By \eqref{eq:levelone}, for \(\zeta\in\La\)
\[
 \Origone\,\Laxt{1}\,\dplus\,\zeta=\ww{1}\,[\xi^0]\,\Exp\bigl[(1-\Mt)X/\xi\bigr]\,\zeta\bigl(X+(\Mq^{-1}-1)\xi\bigr).
\]
For \(X=\{y_1,\dots,y_N\}\) the constant term is the sum of the residues of
\[
 \prod_{j=1}^N\frac{\xi-\Mt y_j}{\xi-y_j}\;\zeta\bigl(X+(\Mq^{-1}-1)\xi\bigr)\,\frac{d\xi}\xi
\]
at \(\xi=0\) and at \(\xi=y_1,\dots,y_N\). Hence
\[
 \Origone\,\Laxt{1}\,\dplus\,\zeta=\ww{1}\Bigl(\Mt^N\zeta
 +(1-\Mt)\sum_{j=1}^N\,\prod_{l\neq j}\frac{y_j-\Mt y_l}{y_j-y_l}\;\zeta\big|_{y_j\mapsto\Mq^{-1}y_j}\Bigr).
\]
The sum over \(j\) is \(\Mt^{N-1}D_N^1\,\zeta\), where \(D_N^1\) is the operator \cite[Chapter~VI, (3.4), (3.5)]{Mac} of Macdonald for the
parameters \((\Mq^{-1},\Mt^{-1})\). Let \(E\) be the operator \cite[Chapter~VI, (4.1), (4.3)]{Mac} on \(\La\) for these parameters,
which is the inverse limit of the operators \(\Mt^ND_N^1-\sum_{i=1}^N\Mt^i\). Then
\(\Origone\,\Laxt{1}\,\dplus=\ww{1}\bigl(1+(\Mt^{-1}-1)\,E\bigr)\). The functions \(P_\lambda\) are the same for \((\Mq^{-1},\Mt^{-1})\) and for
\((\Mq,\Mt)\) \cite[Chapter~VI, (4.14)(iv)]{Mac}. They are eigenvectors of \(E\) with pairwise different eigenvalues
\cite[Chapter~VI, (4.7) and its proof]{Mac}. By Step 2 the coefficients of \(\Cartan{0}\) commute with \(E\), so for every \(\lambda\)
there is a power series \(\chi_\lambda(\eta)\) with \(\Cartan{0}\,P_\lambda=\chi_\lambda(\eta)\,P_\lambda\).

\emph{Step 4.}
We compute \(\chi_\lambda(\eta)\) by a recursion in which the first row of \(\lambda\) is removed. The Macdonald function of the
partition without this row is the coefficient of the highest power of \(x_1\) in \(P_\lambda(X+x_1)\), see Step 5. So we consider the
coefficients of the highest powers of \(x_1\).
For \(n\geq0\) let \(\mathcal B_n\) be the space
of all \(F\in\La[x_1,x_2]\) for which the degree of \(F(x_1,x_2;X+x_3)\) in each of the variables \(x_1,x_2,x_3\) is at most \(n\). Let
\([x_1^n]F\) be the coefficient of \(x_1^n\) in \(F\). We show that \(\zz{1}\) and \(\zz{2}\) preserve \(\mathcal B_n\) and that
\begin{equation}\label{eq:topone}
 [x_1^n]\,\zz{1}F=\ww{1}\Mq^{-n}\,[x_1^n]F,\qquad[x_1^n]\,\zz{2}F=\Mt\,\Laxt{1}^{(2)}\,[x_1^n]F,\qquad F\in\mathcal B_n .
\end{equation}

If the degrees of \(F\) in \(x_1\) and \(x_2\) are at most \(n\), then those of \((F-\Flip F)/(x_1-x_2)\) are at most \(n-1\). So by
\eqref{eq:Rone} the degrees of \(\RR F\) are also at most \(n\), and \([x_1^n]\,\RR F=[x_1^n]F\). By \eqref{eq:heckeone} we have
\(\RR^{-1}=\Mt^{-1}\Flip\,(\RR\,\Flip+\Mt-1)\), so the degrees of \(\RR^{-1}F\) are at most \(n\) as well, and
\([x_1^n]\,\RR^{-1}F=[x_1^n]\,\RR\,\RR^{-1}F=[x_1^n]F\).

Let \(f\in\La[x]\) with \(x=x_1\) be an element of \(\mathcal B_n\). Then
\[
 \ww{1}\,\Exp\bigl[(1-\Mt)X/\xi\bigr]\,f(\Mq^{-1}\xi;X+x-\xi)=\sum_{k=0}^nx^kf_k(\xi)
\]
with Laurent series \(f_k\) in \(\xi^{-1}\). Let \(f_k^+\) be the sum of the terms of \(f_k\) with non-negative powers of \(\xi\). By
\eqref{eq:levelone}, \(\Laxt{1}f=\sum_kx^kf_k^+(x)\). The series \(\sum_kx^k(f_k-f_k^+)(x)\) contains only powers of \(x\) less than \(n\),
and
\[
 \sum_{k=0}^nx^kf_k(x)=\ww{1}\,\Exp\bigl[(1-\Mt)X/x\bigr]\,f(\Mq^{-1}x;X)
\]
is \(\ww{1}\Mq^{-n}x^n\,[x^n]f\) plus lower powers of \(x\). Hence the degree of \(\Laxt{1}f\) in \(x\) is at most \(n\), and
\([x^n]\,\Laxt{1}f=\ww{1}\Mq^{-n}\,[x^n]f\).

To see that \(\Laxt{1}f\in\mathcal B_n\), we also have to bound the degree of \(\dplus\,\Laxt{1}f=\RR\,\Laxt{1}^{(1)}\,\dplus f\) in \(x_2\).
The degree of \(f(x_1;X+x_2+x_3)\) in each of the variables \(x_1,x_2,x_3\) is at most \(n\). So the coefficients of the powers of \(x_2\)
in \(\dplus f\) are in \(\mathcal B_n\). Since \(\Laxt{1}^{(1)}\) is linear over \(\K[x_2]\), the degrees of \(\Laxt{1}^{(1)}\,\dplus f\) in
\(x_1\) and \(x_2\) are at most \(n\), and by the properties of \(\RR\) the same holds for \(\RR\,\Laxt{1}^{(1)}\,\dplus f\). Hence
\(\Laxt{1}\) preserves \(\La[x]\cap\mathcal B_n\). It follows that \(\Laxt{1}^{(1)}\) and \(\Laxt{1}^{(2)}\) preserve \(\mathcal B_n\). The
operators \(\RR^{\pm1}\) also preserve \(\mathcal B_n\), because they commute with the substitution \(X\mapsto X+x_3\). This proves
\eqref{eq:topone}.

\emph{Step 5.}
We deduce the recursion.
By \eqref{eq:origone} and Lemma~\ref{lem:symmetric}(ii)
\[
 \dplus\,\Cartan{0}=\Origone\,\RR\,\Flip\,(1-\eta\,\zz{1})^{-1}\,\dplus^2
 =\Origone\,(1-\eta\,\zz{2})^{-1}\,\frac{1-\eta\Mt\,\zz{1}}{1-\eta\,\zz{1}}\,\dplus^2 .
\]
For \(\zeta\in\La\cap\mathcal B_n\) let \(\zeta'\) be the coefficient of \(x^n\) in \(\zeta(X+x)\). The operators \(\dplus\),
\(\Laxt{1}\) and \(\Origone\) preserve these bounds on the degrees, so the coefficients of \(\Cartan{0}\,\zeta\) are in \(\La\cap\mathcal B_n\) and
\(\dplus^2\zeta\in\mathcal B_n\). The coefficient of \(x_1^n\) in \(\dplus^2\zeta\) is \(\zeta'(X+x_2)\), and this is \(\dplus\zeta'\) in the
variable \(x_2\). We compare the coefficients of \(x_1^n\) of both sides. By \eqref{eq:topone} the operator \(\zz{1}\) acts on them by
\(\ww{1}\Mq^{-n}\), and \(\zz{2}\) acts by \(\Mt\,\Laxt{1}\) in the variable \(x_2\). Hence
\begin{equation}\label{eq:rowremoval}
 (\Cartan{0}\,\zeta)'=\frac{1-\eta\Mt\ww{1}\Mq^{-n}}{1-\eta\ww{1}\Mq^{-n}}\;\mathbf Z_0(\Mt\eta)\,\zeta' .
\end{equation}

Let \(\lambda\) be a partition with \(n:=\lambda_1\geq1\), and put \(\lambda^-:=(\lambda_2,\lambda_3,\dots)\). By
\cite[Chapter~VI, (4.7)]{Mac}, \(P_\lambda\) is the monomial symmetric function \(m_\lambda\) plus a linear combination of the
\(m_\mu\) with \(\mu<\lambda\) in the dominance order. These functions are in \(\mathcal B_n\). For a partition \(\mu\) with
\(\mu_1=n\) we have \(m_\mu'=m_{\mu^-}\), and for \(\mu_1<n\) we have \(m_\mu'=0\). So \(P_\lambda'\) is \(m_{\lambda^-}\) plus a linear
combination of the \(m_\nu\) with \(\nu<\lambda^-\). By \eqref{eq:rowremoval} for \(\zeta=P_\lambda\) the function \(P_\lambda'\) is an
eigenvector of \(\mathbf Z_0(\Mt\eta)\), and hence of \(E\). Since the eigenvalues of \(E\) are pairwise different, \(P_\lambda'\) is a
multiple of one of the functions \(P_\nu\), and the comparison of the leading terms gives \(P_\lambda'=P_{\lambda^-}\). Therefore
\[
 \chi_\lambda(\eta)=\frac{1-\eta\Mt\ww{1}\Mq^{-\lambda_1}}{1-\eta\ww{1}\Mq^{-\lambda_1}}\;\chi_{\lambda^-}(\Mt\eta).
\]
Since \(\Laxt{1}1=\ww{1}\), we have \(\chi_\varnothing(\eta)=(1-\eta\ww{1})^{-1}\). It remains to show that the fraction in
\eqref{eq:eigenone} satisfies the same recursion. The box \(\bx{0}{\lambda_1}{1}\) with the content \(\ww{1}\Mq^{-\lambda_1}\) is an
addable corner of \(\lambda\). If the addable and outer corners of \(\lambda^-\) are moved down by one row, then their contents are
multiplied by \(\Mt\). For \(\lambda_1>\lambda_2\) the other addable and outer corners of \(\lambda\) are these boxes and the outer
corner \(\bx{1}{\lambda_1}{1}\) with the content \(\Mt\ww{1}\Mq^{-\lambda_1}\). For \(\lambda_1=\lambda_2\) they are these boxes
without the one that comes from the addable corner \(\bx{0}{\lambda_2}{1}\) of \(\lambda^-\). The factor
\((1-\eta\Mt\ww{1}\Mq^{-\lambda_2})^{-1}\) of this corner is cancelled by the numerator in the recursion.
\end{proof}

\section{The GGS \texorpdfstring{\(R\)}{R}-matrix and the affine Hecke algebra}\label{sec:hecke}

This section states known results on the GGS \(R\)-matrix and on the affine Hecke algebra in our notation, with references.
All later sections use Proposition~\ref{prop:hecke}.
Proposition~\ref{prop:names}(i) gives the entries of \(\RR\), which we use in Section~\ref{sec:leading}. Part (ii) identifies \(\RR\) with
the \(R\)-matrix of Gerstenhaber--Giaquinto--Schack, and no later proof uses it.
For the comparison we adjoin \(\Mt^{1/2}\) to \(\K\).

The flip \(\Flip\) of the two factors of \(\Aux\otimes\Aux\) maps \(f\,\ub{\alpha}\otimes\ub{\beta}\) to
\(\swap(f)\,\ub{\beta}\otimes\ub{\alpha}\). Let
\begin{equation}\label{eq:dd}
 \dd f:=\frac{f-\swap f}{x_1-x_2},\qquad f\in\K[x_1,x_2].
\end{equation}
The Hecke operator \(\Hop\) on \(\Aux\otimes\Aux\) is defined by
\begin{equation}\label{eq:T}
 \begin{aligned}
 \Hop(f\,\ub{\alpha}\otimes\ub{\alpha})
  &:=\bigl(\Mt\,\swap f+(\Mt-1)\,x_1\,\dd f\bigr)\,\ub{\alpha}\otimes\ub{\alpha},\\
 \Hop(f\,\ub{\alpha}\otimes\ub{\beta})
  &:=\swap f\,\ub{\beta}\otimes\ub{\alpha}+(\Mt-1)\,x_1\,\dd f\,\ub{\alpha}\otimes\ub{\beta}
  &&(\alpha<\beta),\\
 \Hop(f\,\ub{\alpha}\otimes\ub{\beta})
  &:=\Mt\,\swap f\,\ub{\beta}\otimes\ub{\alpha}
    +(\Mt-1)\,(\swap f+x_1\,\dd f)\,\ub{\alpha}\otimes\ub{\beta}
  &&(\alpha>\beta).
 \end{aligned}
\end{equation}
On \(\Aux^{\otimes N}\) the operator \(\Hi{i}\) is \(\Hop\) in the factors \(i\) and \(i+1\), and we write \(\Fi{i}\) for the flip of
these factors.
The multiplication by \(x_i\) is denoted by \(x_i\). The operator
\(C_N:=\Fi{N-1}\cdots\Fi{1}\) moves the first factor to the last place. For the comparison with \cite{TU} let \(\gTU\) be the operator
that multiplies \(f\,\ub{\beta_1}\otimes\cdots\otimes\ub{\beta_N}\) by \(\Mt^{n/2}\), where \(n\) is the number of pairs \(i<j\) with
\(\beta_i<\beta_j\), and put \(\Hi{i}':=-\gTU^{-1}(\Hi{i}-\Mt+1)\,\gTU\) for \(1\leq i<N\).

\begin{proposition}\label{prop:hecke}
Let \(N\geq2\).
\begin{enumerate}
\item[(i)] The operators \(\Hi{1},\dots,\Hi{N-1}\) and \(x_1,\dots,x_N\) on \(\Aux^{\otimes N}\) satisfy
the relations of the affine Hecke algebra
\[
 \begin{gathered}
 (\Hi{i}-\Mt)(\Hi{i}+1)=0,\qquad
 \Hi{i}\,\Hi{i+1}\,\Hi{i}=\Hi{i+1}\,\Hi{i}\,\Hi{i+1},\qquad
 \Hi{i}\,x_{i+1}\,\Hi{i}=\Mt\,x_i,\\
 \Hi{i}\,\Hi{j}=\Hi{j}\,\Hi{i}\quad(|i-j|\geq2),\qquad
 \Hi{i}\,x_j=x_j\,\Hi{i}\quad(j\neq i,i+1).
 \end{gathered}
\]
\item[(ii)] The GGS \(R\)-matrix is \(\RR=\Mt\,\Hop^{-1}\Flip=(\Hop-\Mt+1)\,\Flip\), and it satisfies the
Yang--Baxter equation \eqref{eq:YBE}.
\item[(iii)] On \(\Aux^{\otimes N}\),
\begin{equation}\label{eq:productR}
 \Rij{12}\,\Rij{13}\cdots\Rij{1N}
 =\Mt^{N-1}\,\Hinv{1}\cdots\Hinv{N-1}\,\Fi{N-1}\cdots\Fi{1}.
\end{equation}
\item[(iv)] The GGS \(R\)-matrix commutes with \(\Dil\otimes\Dil\) for all values of
\(\ww{1},\dots,\ww{m}\), and \(\Hi{i}\) commutes with \(\Rij{1i}\,\Rij{1,i+1}\) for \(2\leq i<N\).
\end{enumerate}
\end{proposition}

\begin{proof}
(i) This is \cite[Proposition~2.1]{TU}, which is credited there to \cite{Cher94,GRV,KaMS}. In \cite{TU} the parameter \(q^2\) is
\(\Mt\), the generators \(X_j\) act by \(x_j\), and by \cite[(2.24)]{TU} and \(f-\swap f=(x_1-x_2)\,\dd f\) the generators \(T_i\) act by
\(\Hi{i}'\). The relations there are
\((\Hi{i}'+1)(\Hi{i}'-\Mt)=0\), \(\Hi{i}'\,x_i\,\Hi{i}'=\Mt\,x_{i+1}\), and the braid and commutation
relations. The action there is a right action, but the relations do not change if the order of the
factors is reversed. The first relation gives \(\Hi{i}=-\Mt\,\gTU\,(\Hi{i}')^{-1}\gTU^{-1}\), and \(\gTU\) commutes
with \(x_1,\dots,x_N\). Hence the relations for the \(\Hi{i}'\) are equivalent to those in (i).

(ii) By (i), \(\Mt\,\Hop^{-1}=\Hop-\Mt+1\). By \eqref{eq:T} and \eqref{eq:dd}, the operator
\((\Hop-\Mt+1)\,\Flip\) is given by the formulas \eqref{eq:R}. The flips permute the factors, so
\(\Rij{13}=\Mt\,\Fi{2}\Hinv{1}\Fi{1}\Fi{2}\) and
\[
 \Rij{12}\,\Rij{13}\,\Rij{23}=\Mt^3\,\Hinv{1}\Hinv{2}\Hinv{1}\,\Fi{2}\Fi{1}\Fi{2},\qquad
 \Rij{23}\,\Rij{13}\,\Rij{12}=\Mt^3\,\Hinv{2}\Hinv{1}\Hinv{2}\,\Fi{1}\Fi{2}\Fi{1}.
\]
The right sides are equal by the braid relations for the \(\Hi{i}\) and for the \(\Fi{i}\).

(iii) The operator \(C_N\) moves the first factor to the last place. Hence
\(\Rij{1,N+1}=C_N^{-1}\,\Rij{N,N+1}\,C_N=\Mt\,C_N^{-1}\,\Hinv{N}\,\Fi{N}\,C_N\), and
\eqref{eq:productR} follows by induction on \(N\).

(iv) If \(f\) is homogeneous of degree \(d\), then \(\Dil\otimes\Dil\) multiplies
\(f\,\ub{\alpha}\otimes\ub{\beta}\) by \(\ww{\alpha}\ww{\beta}\Mq^{-d}\). By \eqref{eq:R}, \(\RR\)
preserves the degree and the unordered pair of colors. This proves the first statement.
By (ii) and by \eqref{eq:YBE} in the factors \(1,i,i+1\),
\[
 \Hinv{i}\,\Rij{1i}\,\Rij{1,i+1}\,\Fi{i}=\Hinv{i}\,\Fi{i}\,\Rij{1,i+1}\,\Rij{1i}
 =\Rij{1i}\,\Rij{1,i+1}\,\Hinv{i}\,\Fi{i}.
\qedhere\]
\end{proof}

We number the basis of \(\Aux\) by \(\ub{\alpha+mk}:=x^k\ub{\alpha}\), where \(k\geq0\) and \(\alpha\) is a
color. Then \(\Auxn{n}\) is the span of \(\ub{1},\dots,\ub{n}\). Write \(i\prec j\) if the color of \(\ub{i}\) is smaller
than the color of \(\ub{j}\), or if the colors are equal and \(i<j\). For a condition \(E\) let \(\iv{E}\) be \(1\) if
\(E\) holds and \(0\) otherwise.

\begin{proposition}\label{prop:names}
Let \(n\geq1\).
\begin{enumerate}
\item[(i)] The GGS \(R\)-matrix preserves \(\Auxn{n}\otimes\Auxn{n}\), and
\begin{equation}\label{eq:Rbasis}
 \begin{aligned}
 \RR(\ub{i}\otimes\ub{j})&=\Mt^{\iv{i\prec j}}\,\ub{i}\otimes\ub{j}
  +(1-\Mt)\sum_{\substack{l\geq0\\ j+ml<i}}\ub{j+ml}\otimes\ub{i-ml}&&(i\geq j),\\
 \RR(\ub{i}\otimes\ub{j})&=\Mt^{\iv{i\prec j}}\,\ub{i}\otimes\ub{j}
  -(1-\Mt)\sum_{\substack{l\geq1\\ j-ml>i}}\ub{j-ml}\otimes\ub{i+ml}&&(i<j).
 \end{aligned}
\end{equation}
\item[(ii)] Put \(\Mt=e^{-2\hbar}\), and identify \(\ub{i}\in\Auxn{n}\) with the \((n+1-i)\)-th standard
basis vector of \(\mathbb C^n\). Then \(\Mt^{-1/2}\,\RR\) on \(\Auxn{n}\otimes\Auxn{n}\) is the quantum
\(\gl_n\) \(R\)-matrix of Gerstenhaber--Giaquinto--Schack \cite[Definition~1.2]{Sch} for the Belavin--Drinfeld triple
\cite[Definition~1.1]{Sch} that maps the \(i\)-th simple root of \(\gl_n\) to the \((i+m)\)-th simple
root for \(1\leq i<n-m\). The diagonal matrix \(s\) in this definition multiplies
\(\ub{i}\otimes\ub{j}\) by \(\frac12-\iv{i\prec j}\) for \(i\neq j\) and by \(0\) for \(i=j\).
\end{enumerate}
\end{proposition}

\begin{proof}
(i) The formulas follow from \eqref{eq:R} by the expansion of
\((x_1^ax_2^b-x_1^bx_2^a)/(x_1-x_2)\) in monomials. The indices on the right side of \eqref{eq:Rbasis}
are between \(i\) and \(j\).

(ii) We compare \eqref{eq:Rbasis} with \cite[Sections~1.1 and~1.2]{Sch}. The nonzero entries of
\(\Mt^{-1/2}\,\RR\) are \(e^{\pm\hbar}\) on the diagonal and \(\pm(e^{\hbar}-e^{-\hbar})\) off the
diagonal. Hence
\[
 \Mt^{-1/2}\,\RR\equiv1+2\hbar\,r+\tfrac12\hbar^2\pmod{\hbar^3}
\]
for a matrix \(r\) with diagonal part \(s+\frac12\sum_iE_i\otimes E_i\), where \(E_i\) is the projection
to \(\K\ub{i}\). The off-diagonal part of \(r\) is the sum of the off-diagonal part of the matrix
\(r_{st}\) of \cite[(1.4)]{Sch}, which is given by the summands with \(l=0\), and of the matrix \(a\) of
\cite[(1.3)]{Sch}, which is given by the summands with \(l\geq1\). The signs in \cite[(1.3)]{Sch} are
positive because the triple preserves the orientation.

Let \(s_{ij}\) be the eigenvalue of \(s\) on \(\ub{i}\otimes\ub{j}\). It is antisymmetric in \(i,j\). For
\(i>m\) the index \(i-m\) is the immediate predecessor of \(i\) in the order \(\prec\) on
\(\{1,\dots,n\}\). Hence \(s_{ij}-s_{i-m,j}\) is \(\frac12\) for \(j\in\{i,i-m\}\) and \(0\) for the
other \(j\). The difference of these equations for \(i\) and \(i-1\) is the condition
\cite[(1.1)]{Sch} on \(s\). Hence \(r=s+a+r_{st}\) is the classical \(r\)-matrix of the triple.

By Proposition~\ref{prop:hecke}, the operator \(B:=\Mt^{-1/2}\,\Flip\,\RR\) satisfies
\((B-e^{\hbar})(B+e^{-\hbar})=0\), and this is the Hecke relation of \cite[Section~1.2]{Sch}. The
coefficient \(\frac12\) of \(\hbar^2\) above is symmetric under the exchange of the two factors, so it is
equal to \(2r^2\) by \cite[Section~1.2]{Sch}. By \cite[Proposition~1.1]{Sch}, a matrix with entries of
the form \(ce^{b\hbar}\) or \(ce^{b\hbar}(e^{\hbar}-e^{-\hbar})\) is determined by its class modulo
\(\hbar^3\), and the matrix of \cite[Definition~1.2]{Sch} has the class \(1+2\hbar r+2\hbar^2r^2\).
\end{proof}

\begin{remark}\label{rem:aybe}
The GGS \(R\)-matrices of Proposition~\ref{prop:names} are also related to a different geometric construction, in which no Lax
operator appears. If the triple extends to a cyclic permutation of the basis vectors, and if the diagonal part is of the form
\cite[Remark~3.8]{Sch03} for this permutation, then by a theorem of Schedler \cite[Theorem~3.4]{Sch03} the GGS \(R\)-matrix gives a
solution of the associative Yang--Baxter equation with spectral parameters. For the \(R\)-matrix on
\(\Auxn{n}\otimes\Auxn{n}\) this is the case, and the permutation maps every index in \(\{1,\dots,n\}\) to its predecessor in the
order \(\prec\), and the first index to the last. Polishchuk \cite[Theorem~1.7.1]{Pol} constructs solutions
that are equivalent to these from sheaves of orders on a nodal curve of arithmetic genus one, and Lekili and Polishchuk
\cite[Theorem~B]{LP} construct them from Fukaya categories of surfaces. We do not know a relation between these
constructions and the space \(\Pk{2}\).
\end{remark}

\begin{example}\label{ex:R}
For \(n=2\) the matrix does not depend on \(m\). In the basis \(\ub{1}\otimes\ub{1}\),
\(\ub{1}\otimes\ub{2}\), \(\ub{2}\otimes\ub{1}\), \(\ub{2}\otimes\ub{2}\) of
\(\Auxn{2}\otimes\Auxn{2}\),
\[
 \RR=\begin{pmatrix}1&0&0&0\\0&\Mt&1-\Mt&0\\0&0&1&0\\0&0&0&1\end{pmatrix}.
\]
At level one \(\ub{1}=1\) and \(\ub{2}=x\), and the second and third columns are the equations
\[
 \RR\,x_2=\Mt\,x_2,\qquad \RR\,x_1=x_1+(1-\Mt)\,x_2.
\]
At level two \(\ub{1}\) and \(\ub{2}\) are the basis of \(\K^2\).

For \(n=3\) the levels one and two are different. At level one \(\ub{3}=x^2\), and
\[
 \RR\,x_1^2=x_1^2+(1-\Mt)(x_1x_2+x_2^2),\qquad
 \RR\,x_1x_2=x_1x_2,\qquad
 \RR\,x_2^2=\Mt\,x_2^2-(1-\Mt)\,x_1x_2.
\]
At level two \(\ub{3}=x\ub{1}\), and
\[
 \begin{gathered}
 \RR(x_1\,\ub{1}\otimes\ub{1})=(x_1+(1-\Mt)\,x_2)\,\ub{1}\otimes\ub{1},\qquad
 \RR(\ub{2}\otimes\ub{2})=\ub{2}\otimes\ub{2},\\
 \RR(x_2\,\ub{1}\otimes\ub{1})=\Mt\,x_2\,\ub{1}\otimes\ub{1}.
 \end{gathered}
\]
The summands with \(x_1x_2=\ub{2}\otimes\ub{2}\) at level one are those with \(l=1\) in
\eqref{eq:Rbasis}. At level one the triple of Proposition~\ref{prop:names} maps the first simple root of
\(\gl_3\) to the second, and at level two it is empty. At level two the triple is not empty for
\(n=4\), where \(\ub{4}=x\ub{2}\) and
\[
 \RR(x_1\,\ub{2}\otimes\ub{1})=x_1\,\ub{2}\otimes\ub{1}+(1-\Mt)(x_1+x_2)\,\ub{1}\otimes\ub{2}.
\]
\end{example}

\section{The stable limit and the exchange relation}\label{sec:limit}

We prove that the Lax operator is a stable limit of products of \(R\)-matrices (Theorem~\ref{thm:stable}), and we deduce
Theorem~\ref{thm:RLL}(i). For \(N\) particles we multiply the product \(\Rij{12}\Rij{13}\cdots\Rij{1N}\) by a diagonal operator in the
first factor. The result preserves the space of the vectors on which
\(\Hi{2},\dots,\Hi{N-1}\) act by \(\Mt\). For given numbers of particles of each color,
Section~\ref{sec:invariants} identifies the vectors of a given degree in this space with the
elements of \(\Vk{1}\) of this degree, if these numbers are large enough. Section~\ref{sec:Rproduct} shows how the product
depends on the numbers of particles, and it defines the operator \(\Alim\) of \eqref{eq:Laxt}. In Section~\ref{sec:stable} the
numbers of particles go to infinity, and the limit is the Lax operator. For finitely many particles the Yang--Baxter equation gives an
exchange relation, and Section~\ref{sec:relation} deduces Theorem~\ref{thm:RLL}(i) from it in the limit.

In this section and in Sections~\ref{sec:entries} and~\ref{sec:dyck} the Lax operator is the operator \(\Laxt{m}\) of
\eqref{eq:Laxt}. Theorem~\ref{thm:RLL}(ii), which identifies it with the Lax operator of \cite{HL}, is proved in
Section~\ref{sec:isos}, and no proof before that section uses it.

\subsection{Invariants of the Hecke algebra}\label{sec:invariants}

Write \(F_{\beta_1\cdots\beta_N}\in\K[x_1,\dots,x_N]\) for the coefficient of
\(\ub{\beta_1}\otimes\cdots\otimes\ub{\beta_N}\) in \(F\in\Aux^{\otimes N}\), and use the same notation
for the coefficients of an element of \(\Vk{k}\). A weight is a sequence \(M=(M_1,\dots,M_m)\) of
non-negative integers. Put \(|M|:=M_1+\dots+M_m\). A sequence of colors \(\beta_1,\dots,\beta_N\) has
weight \(M\) if every color \(\alpha\) occurs \(M_\alpha\) times in it, and then \(N=|M|\). A vector
\(F\in\Aux^{\otimes N}\) has weight \(M\) if its coefficients at the sequences of other weights are \(0\).
For \(0\leq k\leq N\) put
\begin{equation}\label{eq:Inv}
 \Inv{N}{k}:=\{F\in\Aux^{\otimes N}\mid \Hi{i}F=\Mt\,F\ \text{for}\ k<i<N\}.
\end{equation}

Let \(\swap_i\) and \(\dd_i\) be the operators \(\swap\) and \(\dd\) for the variables \(x_i\) and
\(x_{i+1}\). By \eqref{eq:T}, the equation \(\Hi{i}F=\Mt F\) says that the coefficients of \(F\) with
\(\beta_i=\beta_{i+1}\) are symmetric in \(x_i\) and \(x_{i+1}\), and that for all colors
\(\alpha<\beta\) in the factors \(i\) and \(i+1\)
\begin{equation}\label{eq:reorder}
 F_{\cdots\beta\alpha\cdots}
 =\swap_iF_{\cdots\alpha\beta\cdots}-(1-\Mt^{-1})\,x_{i+1}\,\dd_iF_{\cdots\alpha\beta\cdots}.
\end{equation}

The next lemma assigns to every \(f\in\Vk{k}\) and every weight \(M\) with \(|M|\geq k\) a vector \(\lift{f}{M}\) for \(|M|\)
particles. The alphabets of \(f\) are evaluated at the variables of the last \(|M|-k\) particles.

\begin{lemma}\label{lem:lift}
Let \(f\in\Vk{k}\), and let \(M\) be a weight with \(N:=|M|\geq k\).
\begin{enumerate}
\item[(i)] There is a unique vector \(\lift{f}{M}\in\Inv{N}{k}\) of weight \(M\) such that, for all
sequences \(\beta_1,\dots,\beta_N\) of weight \(M\) with \(\beta_{k+1}\leq\dots\leq\beta_N\), the
coefficient \((\lift{f}{M})_{\beta_1\cdots\beta_N}\) is the value of \(f_{\beta_1\cdots\beta_k}\) at the
alphabets
\[
 \Xa{\alpha}=\{x_i\mid i>k,\ \beta_i=\alpha\}.
\]
\item[(ii)] If all \(M_\alpha\geq d+k\), then \(f\mapsto\lift{f}{M}\) is a bijection from the elements of
\(\Vk{k}\) of degree \(d\) to the vectors in \(\Inv{N}{k}\) of weight \(M\) and degree \(d\).
\end{enumerate}
\end{lemma}

\begin{proof}
(i) By \eqref{eq:reorder} a vector in \(\Inv{N}{k}\) is determined by its coefficients with
\(\beta_{k+1}\leq\dots\leq\beta_N\). This proves the uniqueness.

For the existence we can fix the colors and the powers of \(x\) in the first \(k\) factors, because the
\(\Hi{i}\) with \(i>k\) do not change them. Hence it is enough to treat the case \(k=0\). Let
\(\SG{M}\subset\SG{N}\) be the group of the permutations that preserve the weakly increasing sequence of
weight \(M\). For \(\varphi\in\K[x_1,\dots,x_N]^{\SG{M}}\) put
\[
 F:=\sum_{\tau\in\SG{N}}T_\tau\bigl(\varphi\,\ub{1}^{\otimes M_1}\otimes\cdots\otimes\ub{m}^{\otimes M_m}\bigr),
\]
where \(T_\tau\) is the product of the \(\Hi{i}\) along a reduced expression of \(\tau\). Then
\(\Hi{i}F=\Mt F\) for all \(i\). For \(\tau\in\SG{M}\) the operator \(T_\tau\) multiplies the vector in
brackets by \(\Mt^{|\tau|}\), where \(|\tau|\) is the length of \(\tau\). Let \(\tau_0\) be the shortest
permutation that maps the weakly increasing sequence of weight \(M\) to the weakly decreasing one. Every
\(\tau\in\SG{N}\) is a product \(\tau=\tau'\tau''\), where \(\tau'\) is the shortest element of \(\tau\,\SG{M}\) and
\(\tau''\in\SG{M}\), and \(T_\tau=T_{\tau'}T_{\tau''}\). The length \(|\tau'|\) is the number of the pairs \(j<l\) with
\(\beta_j>\beta_l\) in the image \(\beta_1,\dots,\beta_N\) of the weakly increasing sequence under \(\tau\). Hence
\(|\tau'|\leq|\tau_0|\), with equality only for \(\tau'=\tau_0\). By \eqref{eq:T}, \(\Hi{i}\) increases the number of
these pairs by at most one. Hence only the \(\tau\in\tau_0\SG{M}\) contribute to the coefficient of \(F\) at the weakly
decreasing sequence. This coefficient is \(\tau_0\varphi\), multiplied by
\(\sum_{\tau\in\SG{M}}\Mt^{|\tau|}\neq0\), and \(\varphi\mapsto F\) is injective. In the other direction, the
coefficient of a vector in \(\Inv{N}{0}\) at the weakly increasing sequence is invariant under \(\SG{M}\) and determines the vector.
Both maps preserve the degree, and the spaces of a given degree and weight are finite-dimensional. Hence
both maps are bijective.

(ii) Every sequence \(\beta_1,\dots,\beta_k\) occurs, and every alphabet \(\Xa{\alpha}\) in (i) has at
least \(M_\alpha-k\geq d\) elements. In degree at most \(d\) the evaluation is therefore a bijection from
symmetric functions to symmetric polynomials. The coefficients of a vector in \(\Inv{N}{k}\) with
\(\beta_{k+1}\leq\dots\leq\beta_N\) are symmetric in the variables of each \(\Xa{\alpha}\), so (ii)
follows from (i).
\end{proof}

\subsection{The product of \texorpdfstring{\(R\)}{R}-matrices}\label{sec:Rproduct}

By \eqref{eq:R} the product \(\Rij{12}\cdots\Rij{1N}\) preserves the weight and the degree, and by
Proposition~\ref{prop:hecke}(iv) it commutes with \(\Hi{2},\dots,\Hi{N-1}\). Hence, by
Lemma~\ref{lem:lift}(ii), for every \(d\geq0\) and every weight \(M\) with all \(M_\alpha>d\) there is a unique operator \(A_M\) on
the elements of \(\Vk{1}\) of degree \(d\) with
\[
 \Rij{12}\cdots\Rij{1N}\,\lift{g}{M}=\lift{(A_Mg)}{M},\qquad N=|M|.
\]
The next proposition says that on the vectors \(f\,(\ub{1}+\dots+\ub{\beta})\) the operator \(A_M\) depends on \(M\) only by a power of
\(\Mt\). In the
proof we remove the particles one by one with the following operators.
For a color \(\gamma\) let \(\unitw{\gamma}\) be the weight of the sequence with the single entry
\(\gamma\), and let \(\sel{\gamma}\colon\Aux^{\otimes N}\to\Aux^{\otimes(N-1)}\) be the operator
\[
 (\sel{\gamma}F)_{\beta_1\cdots\beta_{N-1}}:=F_{\beta_1\cdots\beta_{N-1}\gamma}\big|_{x_N=0}.
\]

\begin{proposition}\label{prop:limit}
There is a unique operator \(\Alim\) of degree \(0\) on \(\Vk{1}\) such that, for \(1\leq\beta\leq m\),
every \(f\in\K[x]\otimes\La^{\otimes m}\) of degree \(d\), and every weight \(M\) with all
\(M_\alpha>d\),
\begin{equation}\label{eq:limit}
 \Rij{12}\Rij{13}\cdots\Rij{1N}\,\lift{\bigl(f\,(\ub{1}+\dots+\ub{\beta})\bigr)}{M}
 =\Mt^{M_{\beta+1}+\dots+M_m}\,\lift{\bigl(\Alim(f\,\ub{\beta})\bigr)}{M},\qquad N=|M|.
\end{equation}
\end{proposition}

\begin{proof}
Let \(g:=f\,(\ub{1}+\dots+\ub{\beta})\). We show that \(\Mt^{-(M_{\beta+1}+\dots+M_m)}A_Mg\) does not
depend on \(M\). Then \eqref{eq:limit} defines \(\Alim\).

\emph{Step 1.} For \(h\in\Vk{1}\), \(|M|\geq2\) and \(M_\gamma\geq1\),
\[
 \sel{\gamma}\,\lift{h}{M}=\lift{h}{M-\unitw{\gamma}}.
\]
The operator \(\sel{\gamma}\) commutes with \(\Hi{i}\) for \(i<N-1\). Hence it is enough to compare the
coefficients with \(\beta_2\leq\dots\leq\beta_{N-1}\). For \(F=\lift{h}{M}\) and \(\alpha<\beta\),
\eqref{eq:reorder} gives
\[
 F_{\cdots\beta\alpha\cdots}\big|_{x_{i+1}=0}=\bigl(\swap_iF_{\cdots\alpha\beta\cdots}\bigr)\big|_{x_{i+1}=0}.
\]
So the last color \(\gamma\), together with the value \(0\) of its variable, can be moved to the left past
all larger colors. The result is a coefficient of \(\lift{h}{M}\) at colors
\(\beta_2\leq\dots\leq\beta_N\), in which \(\Xa{\gamma}\) contains the additional variable \(0\). This
variable does not change the power sums.

\emph{Step 2.} For \(g=f\,(\ub{1}+\dots+\ub{\beta})\),
\[
 \sel{\gamma}\,\Rij{1N}\,\lift{g}{M}=\Mt^{\iv{\gamma>\beta}}\,\lift{g}{M-\unitw{\gamma}}.
\]
At \(x_2=0\) the formulas \eqref{eq:R} say that, for \(F\in\Aux\otimes\Aux\),
\[
 (\RR F)_{\delta\gamma}\big|_{x_2=0}=
 \begin{cases}
  F_{\delta\gamma}\big|_{x_2=0}&(\delta\geq\gamma),\\[2pt]
  \bigl(\Mt\,F_{\delta\gamma}+(1-\Mt)\,F_{\gamma\delta}\bigr)\big|_{x_2=0}&(\delta<\gamma).
 \end{cases}
\]
Let \(g_\delta\) be the coefficient of \(\ub{\delta}\) in \(g\). The operator \(\sel{\gamma}\Rij{1N}\)
commutes with \(\Hi{i}\) for \(2\leq i<N-1\). Hence, by Step 1 for \(\gamma\) and for \(\delta\), the
vector \(\sel{\gamma}\Rij{1N}\lift{g}{M}\) is \(\lift{h}{M-\unitw{\gamma}}\) for the element
\(h\in\Vk{1}\) with \(h_\delta=g_\delta\) for \(\delta\geq\gamma\) and
\(h_\delta=\Mt\,g_\delta+(1-\Mt)\,g_\gamma\) for \(\delta<\gamma\). Here \(g_\delta=f\) for
\(\delta\leq\beta\) and \(g_\delta=0\) for \(\delta>\beta\). Hence \(h=g\) if \(\gamma\leq\beta\), and
\(h=\Mt\,g\) if \(\gamma>\beta\).

\emph{Step 3.} The operator \(\sel{\gamma}\) commutes with \(\Rij{12}\cdots\Rij{1,N-1}\). If all entries of
\(M-\unitw{\gamma}\) are larger than \(d\), Steps 1 and 2 give
\[
 \lift{(A_Mg)}{M-\unitw{\gamma}}
 =\Rij{12}\cdots\Rij{1,N-1}\,\sel{\gamma}\,\Rij{1N}\,\lift{g}{M}
 =\Mt^{\iv{\gamma>\beta}}\,\lift{(A_{M-\unitw{\gamma}}\,g)}{M-\unitw{\gamma}}.
\]
Hence \(A_Mg=\Mt^{\iv{\gamma>\beta}}A_{M-\unitw{\gamma}}\,g\). The sum \(M_{\beta+1}+\dots+M_m\) decreases by
\(\iv{\gamma>\beta}\) if \(M\) is replaced by \(M-\unitw{\gamma}\). So
\(\Mt^{-(M_{\beta+1}+\dots+M_m)}A_Mg\) does not change. Two weights with all entries larger than \(d\) are
connected by such steps through a third weight whose entries are at least those of both.
\end{proof}

We deduce two properties of \(\Alim\) that later sections use.

\begin{corollary}\label{cor:Azero}
\begin{enumerate}
\item[(i)] The operator \(\Alim\) is invertible.
\item[(ii)] For \(f\in\K[x]\otimes\La^{\otimes m}\) let \(f(x;0)\) be the value of \(f\) at
\(\pX{n}{\alpha}=0\) for all \(n\) and \(\alpha\). Then
\begin{equation}\label{eq:Azero}
 \bigl(\Alim(f\,\ub{\beta})\bigr)(x;0)=f(x;0)\,(\ub{1}+\dots+\ub{\beta}).
\end{equation}
In degree \(0\) this is
\begin{equation}\label{eq:degreezero}
 \Alim\,\ub{\beta}=\ub{1}+\dots+\ub{\beta},\qquad
 \Laxt{m}\,\ub{\beta}=\ww{\beta}\,(\ub{1}+\dots+\ub{\beta}).
\end{equation}
\end{enumerate}
\end{corollary}

\begin{proof}
(i) By \eqref{eq:limit}, \(A_M=\Alim\,B_M\) with
\[
 B_M(f\,\ub{\beta}):=\Mt^{M_{\beta+1}+\dots+M_m}\,f\,(\ub{\beta}-\Mt^{M_\beta}\,\ub{\beta-1}),\qquad\ub{0}:=0.
\]
The operators \(A_M\) and \(B_M\) are invertible, so \(\Alim\) is invertible.

(ii) For a color \(\delta\) we apply \(N-1\) operators \(\sel{\gamma}\) to \eqref{eq:limit}, so that the weight
\(\unitw{\delta}\) is left. Steps 1 and 2 of the proof of Proposition~\ref{prop:limit} hold for all weights with \(|M|\geq2\) and
\(M_\gamma\geq1\). Hence the right side becomes \(\Mt^{M_{\beta+1}+\dots+M_m}\) times the coefficient of \(\ub{\delta}\) in
\(\bigl(\Alim(f\,\ub{\beta})\bigr)(x;0)\). The left side becomes \(0\) for \(\delta>\beta\). For \(\delta\leq\beta\) all particles with
a color larger than \(\beta\) are removed, and it becomes \(\Mt^{M_{\beta+1}+\dots+M_m}\,f(x;0)\). For \(f=1\) this is the first equation in \eqref{eq:degreezero}, and the second one follows from
\(\Laxt{m}=\Alim\,\Dil\).
\end{proof}

\subsection{The stable limit}\label{sec:stable}

The operator \(\Laxt{m}\) is \(\Alim\,\Dil\) by \eqref{eq:Laxt}. For \(\ww{\alpha}=v_\alpha^{-1}\) it is
\(\Giso\,\Lax{m}\,\Giso^{-1}\) by Theorem~\ref{thm:RLL}(ii), where \(\Lax{m}\) is the Lax operator of \cite{HL}. We obtain it as a limit
of the product \(\Rij{12}\cdots\Rij{1N}\), multiplied by a diagonal operator in the first factor that compensates the power of \(\Mt\) in
\eqref{eq:limit}.

For \(w'=(w'_1,\dots,w'_m)\) the operator \(\Dilw{w'}\) is \(\Dil\) with the
parameters \(w'\) in place of \(w\). For an operator \(B\) on \(\Aux\) let \(B^{(i)}\) be the operator on
\(\Aux^{\otimes N}\) that acts by \(B\) on the \(i\)-th factor. The operators \(\Rij{12}\cdots\Rij{1N}\,\Dilw{w'}^{(1)}\) in the
next theorem are conjugate to multiples of the Cherednik operators for
\(N\) particles with \(m\) colors, which Takemura and Uglov define in \cite[(5.1)]{TU} and credit to \cite{Cher94}.

For finitely many particles the operator \(\Dil\) in \(\Laxt{m}=\Alim\,\Dil\) is replaced by the operator \(\Dilw{w,\theta}\) on \(\Aux\) with
\[
 \Dilw{w,\theta}(x^k\ub{\beta}):=\ww{\beta}\Mq^{-k}x^k\,(\ub{\beta}-\theta_\beta\,\ub{\beta-1}),\qquad \ub{0}:=0,
\]
where \(\theta=(\theta_1,\dots,\theta_m)\in\K^m\). Then \(\Dilw{w,0}=\Dil\).

\begin{theorem}[The Lax operator as a stable limit]\label{thm:stable}
Let \(\ww{1},\dots,\ww{m}\in\K\), and let \(f\in\Vk{1}\) have degree \(d\). For every weight \(M\) with all \(M_\alpha>d\) there is a
unique \(g_M\in\Vk{1}\) of degree \(d\) with
\begin{equation}\label{eq:cherednik}
 \Rij{12}\Rij{13}\cdots\Rij{1N}\,\Dilw{w'}^{(1)}\,\lift{f}{M}=\lift{(g_M)}{M},\qquad
 N:=|M|,\quad w'_\beta:=\ww{\beta}\,\Mt^{-(M_{\beta+1}+\dots+M_m)}.
\end{equation}
\begin{enumerate}
\item[(i)] For \(M_1,\dots,M_m\to\infty\) the coefficients of \(g_M\) converge to those of \(\Laxt{m}f\) in the \(\Mt\)-adic
topology of \(\K\).
\item[(ii)] For every such \(M\), \(g_M=\Alim\,\Dilw{w,\theta}f\) with \(\theta_\beta:=\Mt^{M_\beta}\). At level one \(g_M=\Laxt{1}f\).
\end{enumerate}
\end{theorem}

\begin{proof}
By Lemma~\ref{lem:lift}(ii) there is at most one \(g_M\). We show that \(g_M=\Alim\,\Dilw{w,\theta}f\) satisfies \eqref{eq:cherednik}.
We can assume that \(f=\varphi\,\ub{\beta}\) with \(\varphi\in\K[x]\otimes\La^{\otimes m}\). Let
\(\varphi'\) be \(\varphi\) with \(\Mq^{-1}x\) in place of \(x\). Then
\[
 \Dilw{w'}^{(1)}\,\lift{f}{M}=w'_\beta\,\lift{\bigl(\varphi'(\ub{1}+\dots+\ub{\beta})\bigr)}{M}
 -w'_\beta\,\lift{\bigl(\varphi'(\ub{1}+\dots+\ub{\beta-1})\bigr)}{M}.
\]
By \eqref{eq:limit} the product \(\Rij{12}\cdots\Rij{1N}\) maps this vector to \(\lift{h}{M}\) with
\[
 h=w'_\beta\,\Mt^{M_{\beta+1}+\dots+M_m}\bigl(\Alim(\varphi'\ub{\beta})-\Mt^{M_\beta}\Alim(\varphi'\ub{\beta-1})\bigr)
 =\Alim\,\Dilw{w,\theta}\,f.
\]
At level one \(\Dilw{w,\theta}=\Dil\), because \(\ub{0}=0\). This proves (ii). For \(M_1,\dots,M_m\to\infty\) the numbers
\(\theta_\beta\) converge to \(0\), and \(\Alim\,\Dilw{w,0}=\Alim\,\Dil=\Laxt{m}\). This proves (i).
\end{proof}

We compare the operators on the left side of \eqref{eq:cherednik} with \cite{TU}. For the operators \(\gTU\) and \(\Hi{i}'\) of Section~\ref{sec:hecke} we have
\(\Hi{i}'=-\Mt\,\gTU^{-1}\Hinv{i}\gTU\). Hence \eqref{eq:productR} gives, on
the vectors of weight \(M\),
\[
 \Rij{12}\Rij{13}\cdots\Rij{1N}\,\Dilw{w'}^{(1)}=\Mt^{(N-1)/2}\,\gTU\,Y_1\,\gTU^{-1}.
\]
Here \(Y_1\) is the operator of \cite[(5.1)]{TU} with \(p=\Mq^{-1}\), where \(q^{\nu^\vee}\) is the diagonal matrix that multiplies
\(\ub{\beta}\) by \(w'_\beta\,\Mt^{(M_{\beta+1}+\dots+M_m-M_1-\dots-M_{\beta-1})/2}\). In \cite{TU} the parameter \(p\) is an
integral power of \(q\) and \(\nu\) is an integral weight, and we use the same formula without these conditions. At level one
Nazarov and Sklyanin compute the limit for \(N\to\infty\) in \cite[Theorem~3.1]{NS19}, where the power sums include the
variable \(x_1\).

\begin{example}\label{ex:limit}
At level one let \(p_1:=\pX{1}{1}\), and let \(M=(N)\) with \(N\geq2\). In degree \(1\)
\[
 \lift{x}{M}=x_1,\qquad \lift{p_1}{M}=x_2+\dots+x_N.
\]
By Example~\ref{ex:R}, \(\Rij{1j}\,x_1=x_1+(1-\Mt)\,x_j\) and \(\Rij{1j}\,x_j=\Mt\,x_j\), and
\(\Rij{1j}\,x_i=x_i\) for \(i\neq1,j\). Hence
\[
 \begin{aligned}
 \Rij{12}\cdots\Rij{1N}\,x_1&=x_1+(1-\Mt)(x_2+\dots+x_N),\\
 \Rij{12}\cdots\Rij{1N}\,(x_2+\dots+x_N)&=\Mt\,(x_2+\dots+x_N).
 \end{aligned}
\]
The coefficients do not depend on \(N\), and
\[
 \begin{aligned}
 \Alim\,x&=x+(1-\Mt)\,p_1,&\Alim\,p_1&=\Mt\,p_1,\\
 \Laxt{1}\,x&=\ww{1}\Mq^{-1}\bigl(x+(1-\Mt)\,p_1\bigr),&\Laxt{1}\,p_1&=\ww{1}\Mt\,p_1.
 \end{aligned}
\]
In degree \(1\) the eigenvalues of \(\Laxt{1}\) are \(\ww{1}\Mq^{-1}\) and \(\ww{1}\Mt\), the contents of
the two addable corners \(\bx{0}{1}{1}\) and \(\bx{1}{0}{1}\) of the partition \((1)\).

At level two let \(M=(1,1)\). In degree \(0\)
\[
 \lift{\ub{1}}{M}=\ub{1}\otimes\ub{2},\qquad \lift{\ub{2}}{M}=\ub{2}\otimes\ub{1},
\]
and by Example~\ref{ex:R}
\[
 \Rij{12}\,\lift{\ub{1}}{M}=\Mt\,\lift{\ub{1}}{M},\qquad
 \Rij{12}\,\lift{(\ub{1}+\ub{2})}{M}=\lift{(\ub{1}+\ub{2})}{M}.
\]
These are the equations \eqref{eq:limit} for \(\beta=1\) and \(\beta=2\). Hence
\[
 \Alim\,\ub{1}=\ub{1},\qquad\Alim\,\ub{2}=\ub{1}+\ub{2},\qquad
 \Laxt{2}\,\ub{1}=\ww{1}\,\ub{1},\qquad\Laxt{2}\,\ub{2}=\ww{2}\,(\ub{1}+\ub{2}).
\]
For every weight \(M=(M_1,M_2)\) with \(M_1,M_2\geq1\) the vectors \(g_M\) of Theorem~\ref{thm:stable} for \(f=\ub{1}\) and \(f=\ub{2}\) are
\[
 \ww{1}\,\ub{1}\qquad\text{and}\qquad \ww{2}\,(\ub{1}+\ub{2})-\Mt^{M_2}\ww{2}\,\ub{1},
\]
and the second one converges to \(\Laxt{2}\,\ub{2}\) for \(M_2\to\infty\).
In degree \(0\) the eigenvalues of \(\Laxt{2}\) are \(\ww{1}\) and \(\ww{2}\), the contents of the addable corners
\(\bx{0}{0}{1}\) and \(\bx{0}{0}{2}\) of the empty pair of partitions.
\end{example}

\subsection{The exchange relation}\label{sec:relation}

We deduce Theorem~\ref{thm:RLL}(i) from the Yang--Baxter equation and Theorem~\ref{thm:stable}.

\begin{proof}[Proof of Theorem~\ref{thm:RLL}(i)]
Let \(d\geq0\), let \(M\) be a weight with all \(M_\alpha\geq d+2\), and let \(N\), \(\theta\) and
\(w'\) be as in Theorem~\ref{thm:stable}. On \(\Aux^{\otimes N}\) put
\[
 \mathsf L_i:=\Rij{i3}\Rij{i4}\cdots\Rij{iN}\,\Dilw{w'}^{(i)},\qquad i=1,2.
\]
By the Yang--Baxter equation \eqref{eq:YBE} for the factors \(1,2,j\) with \(j\geq3\) and by
Proposition~\ref{prop:hecke}(iv),
\begin{equation}\label{eq:RLLfinite}
 \Rij{12}\,\mathsf L_1\,\mathsf L_2=\mathsf L_2\,\mathsf L_1\,\Rij{12}.
\end{equation}

Let \(f\in\Vk{2}\) have degree \(d\). The operator \(\Rij{12}\) commutes with
\(\Hi{3},\dots,\Hi{N-1}\), so \(\Rij{12}\lift{f}{M}=\lift{(\Rij{12}f)}{M}\). The operator \(\mathsf L_2\)
acts on the factors \(2,\dots,N\). Fix the color \(\gamma\) and the power of \(x_1\) in the first factor.
The part of \(\lift{f}{M}\) with these data is, as a vector in the other factors,
\(\lift{g}{M-\unitw{\gamma}}\) for an element \(g\in\Vk{1}\) of degree at most \(d\), and all entries
of \(M-\unitw{\gamma}\) are larger than \(d\). By Theorem~\ref{thm:stable}(ii) for the weight
\(M-\unitw{\gamma}\), \(\mathsf L_2\) maps this part to
\(\lift{(\Alim\,\Dilw{w^\gamma,\theta^\gamma}\,g)}{M-\unitw{\gamma}}\), where
\[
 w^\gamma_\beta:=\ww{\beta}\,\Mt^{-\iv{\beta<\gamma}},\qquad
 \theta^\gamma_\beta:=\theta_\beta\,\Mt^{-\iv{\beta=\gamma}}.
\]
Let \(\Laxh{2}_\theta\) be the operator on \(\Vk{2}\) that acts by \(\Alim\,\Dilw{w^\gamma,\theta^\gamma}\) on the
second factor and on \(\La^{\otimes m}\) if the first factor has the color \(\gamma\), and let
\(\Laxh{1}_\theta\) be the same operator with the two factors exchanged. Then
\(\mathsf L_i\,\lift{f}{M}=\lift{(\Laxh{i}_\theta f)}{M}\) for \(i=1,2\). By \eqref{eq:RLLfinite} and
Lemma~\ref{lem:lift}(ii), on the elements of \(\Vk{2}\) of degree \(d\),
\[
 \Rij{12}\,\Laxh{1}_\theta\,\Laxh{2}_\theta=\Laxh{2}_\theta\,\Laxh{1}_\theta\,\Rij{12}
 \qquad\text{for }\theta_\beta=\Mt^{M_\beta}.
\]
Both sides are polynomials in \(\theta_1,\dots,\theta_m\), with operators on a finite-dimensional space as
coefficients. For \(M_1,\dots,M_m\to\infty\) the numbers \(\theta_\beta\) converge to \(0\) in the \(\Mt\)-adic topology of \(\K\), so the
relation also holds for \(\theta=0\). The operator \(\Dilw{w^\gamma,0}\) multiplies \(x^k\ub{\beta}\) by
\(\ww{\beta}\Mq^{-k}\Mt^{-\iv{\beta<\gamma}}\). Hence \(\Laxh{1}_0=\Laxt{m}^{(1)}\Kf{12}=\Laxh{1}\) and
\(\Laxh{2}_0=\Laxt{m}^{(2)}\Kf{21}=\Laxh{2}\).
\end{proof}

\begin{example}\label{ex:RLL}
We continue Example~\ref{ex:limit} at level two. In the basis \(\ub{1}\otimes\ub{1}\),
\(\ub{1}\otimes\ub{2}\), \(\ub{2}\otimes\ub{1}\), \(\ub{2}\otimes\ub{2}\) of the elements of degree \(0\) in
\(\Vk{2}\) the diagonal factors are \(\Kf{12}=\operatorname{diag}(1,\Mt^{-1},1,1)\) and
\(\Kf{21}=\operatorname{diag}(1,1,\Mt^{-1},1)\), and
\[
 \Laxh{1}=\begin{pmatrix}\ww{1}&0&\ww{2}&0\\0&\Mt^{-1}\ww{1}&0&\ww{2}\\0&0&\ww{2}&0\\0&0&0&\ww{2}\end{pmatrix},
 \qquad
 \Laxh{2}=\begin{pmatrix}\ww{1}&\ww{2}&0&0\\0&\ww{2}&0&0\\0&0&\Mt^{-1}\ww{1}&\ww{2}\\0&0&0&\ww{2}\end{pmatrix}.
\]
With the matrix \(\RR\) of Example~\ref{ex:R} both sides of \eqref{eq:RLL} are
\[
 \begin{pmatrix}
 \ww{1}^2&\ww{1}\ww{2}&\Mt^{-1}\ww{1}\ww{2}&\ww{2}^2\\
 0&\ww{1}\ww{2}&\Mt^{-1}(1-\Mt)\,\ww{1}\ww{2}&\ww{2}^2\\
 0&0&\Mt^{-1}\ww{1}\ww{2}&\ww{2}^2\\
 0&0&0&\ww{2}^2
 \end{pmatrix}.
\]
Without the diagonal factors the two sides are different. The coefficients of \(\ub{1}\otimes\ub{1}\) in the
images of \(\ub{2}\otimes\ub{1}\) are \(\ww{1}\ww{2}\) for
\(\Rij{12}\,\Laxt{2}^{(1)}\,\Laxt{2}^{(2)}\) and \((2-\Mt)\,\ww{1}\ww{2}\) for
\(\Laxt{2}^{(2)}\,\Laxt{2}^{(1)}\,\Rij{12}\). By \eqref{eq:degreezero} the same coefficients occur at every
level \(m\geq2\).
\end{example}

\section{The matrix entries of the Lax operator}\label{sec:entries}

We express the operator \(\Alim\) of Proposition~\ref{prop:limit} by explicit operators on symmetric
functions. By Proposition~\ref{prop:hecke}(iii) the product \(\Rij{12}\cdots\Rij{1N}\) consists of Hecke
operators and flips, and the Hecke operators commute with an action of the quantum group of \(\mathfrak{sl}_m\) on
\(\Aux^{\otimes N}\). For \(N\to\infty\) this gives relations that determine all matrix entries of
\(\Alim\) from the first one. The same method gives formulas for two operators
\(\dplus\colon\Vk{0}\to\Vk{1}\) and \(\dminus\colon\Vk{1}\to\Vk{0}\). They are needed for the action of the double
Dyck path algebra in the next section.
The proofs in the later sections use only two results of this section. These are Proposition~\ref{prop:dpm} on the operators
\(\dplus\) and \(\dminus\), with its proof, and Theorem~\ref{thm:entries}(i), by which \eqref{eq:Laxt} is \eqref{eq:levelone} at level
one. The other parts of Theorem~\ref{thm:entries} make the Lax operator explicit at every level.

\subsection{Operators on symmetric functions}\label{sec:operators}

As in \eqref{eq:levelone}, \([\xi^0]\) denotes the constant term of a series in a formal variable \(\xi\), and \(\Exp\) is the
plethystic exponential. For
\(f\in\La^{\otimes m}\) let \(f(\Xa{\alpha}\pm\xi)\) be the result of the substitution
\(\pX{n}{\alpha}\mapsto\pX{n}{\alpha}\pm\xi^n\) for all \(n\geq1\). We write only the alphabets that change, and we
separate them by a vertical bar. For \(1\leq\alpha<m\) define operators on \(\La^{\otimes m}\) by
\begin{equation}\label{eq:EF}
 \begin{aligned}
 \Eop{\alpha}f&:=[\xi^0]\,\Exp\bigl[(1-\Mt^{-1})\Xa{\alpha}/\xi\bigr]\,
  f(\Xa{\alpha}-\xi\,|\,\Xa{\alpha+1}+\xi),\\
 \Fop{\alpha}f&:=[\xi^0]\,\Exp\bigl[(1-\Mt)\Xa{\alpha+1}/\xi\bigr]\,
  f(\Xa{\alpha}+\xi\,|\,\Xa{\alpha+1}-\xi).
 \end{aligned}
\end{equation}
They act on \(\K[x]\otimes\La^{\otimes m}\) and on \(\Vk{1}\) through the factor \(\La^{\otimes m}\). They come from the generators of
the quantum group (Lemma~\ref{lem:ef}). For every
color \(\alpha\) define an operator on \(\K[x]\otimes\La^{\otimes m}\) by
\begin{equation}\label{eq:aone}
 \aone{\alpha}f(x;\Xa{\alpha}):=[\xi^0]\,\frac{\Exp\bigl[(1-\Mt)\Xa{\alpha}/\xi\bigr]}{1-x/\xi}\,
 f(\xi;\Xa{\alpha}+x-\xi),
\end{equation}
where \(1/(1-x/\xi)\) is expanded in powers of \(x/\xi\), and \(\Xa{\alpha}+x-\xi\) stands for the substitution
\(\pX{n}{\alpha}\mapsto\pX{n}{\alpha}+x^n-\xi^n\) for all \(n\geq1\). All these constant terms are finite sums, because
\(f\) is a polynomial.

Let \(e_{\alpha\beta}\) be the matrix units, \(e_{\alpha\beta}(f\,\ub{\gamma})=\iv{\beta=\gamma}\,f\,\ub{\alpha}\), and
put \(e_{0\beta}:=0\). The operator \(\Mt^{e_{\alpha\alpha}}\) multiplies \(f\,\ub{\alpha}\) by \(\Mt\) and
fixes \(f\,\ub{\gamma}\) for \(\gamma\neq\alpha\). The entries \(B_{\alpha\beta}\) of an operator \(B\) on
\(\Vk{1}\) are the operators on \(\K[x]\otimes\La^{\otimes m}\) with
\(B(f\,\ub{\beta})=\sum_\alpha B_{\alpha\beta}(f)\,\ub{\alpha}\).

\begin{theorem}[The matrix entries]\label{thm:entries}
\begin{enumerate}
\item[(i)] The first entry of \(\Alim\) is \(\Alim_{11}=\aone{1}\).
\item[(ii)] For \(1\leq\alpha<m\),
\begin{equation}\label{eq:intertwine}
 \begin{aligned}
 \Alim\,\bigl(\Mt^{1-e_{\alpha\alpha}}\,\Eop{\alpha}-(1-\Mt)\,e_{\alpha-1,\alpha}\bigr)
  &=\bigl(\Mt^{1-e_{\alpha\alpha}}\,\Eop{\alpha}-(1-\Mt)\,e_{\alpha,\alpha+1}\bigr)\,\Alim,\\
 \Alim\,\bigl(\Mt^{e_{\alpha\alpha}}\,\Fop{\alpha}+(1-\Mt)\,e_{\alpha+1,\alpha}\bigr)
  &=\bigl(\Mt^{e_{\alpha+1,\alpha+1}}\,\Fop{\alpha}+(1-\Mt)\,e_{\alpha+1,\alpha}\bigr)\,\Alim.
 \end{aligned}
\end{equation}
\item[(iii)] For \(m\geq2\) the entries of the first column satisfy
\[
 (1-\Mt)\,\Alim_{21}=[\Eop{1},\Alim_{11}],\qquad
 (1-\Mt)\,\Alim_{\alpha+1,1}=\Eop{\alpha}\,\Alim_{\alpha1}-\Mt\,\Alim_{\alpha1}\,\Eop{\alpha}
 \quad(2\leq\alpha<m).
\]
\item[(iv)] For \(1\leq\beta<m\) the entries of the column \(\beta+1\) satisfy
\[
 \begin{aligned}
 (1-\Mt)\,\Alim_{\alpha,\beta+1}
  &=\Fop{\beta}\,\Alim_{\alpha\beta}-\Mt\,\Alim_{\alpha\beta}\,\Fop{\beta}&&(\alpha\neq\beta+1),\\
 (1-\Mt)\,\Alim_{\beta+1,\beta+1}
  &=\Mt\,[\Fop{\beta},\Alim_{\beta+1,\beta}]+(1-\Mt)\,\Alim_{\beta\beta}.
 \end{aligned}
\]
\end{enumerate}
\end{theorem}

By (i), (iii) and (iv) all entries of \(\Alim\) are determined by the operator \(\aone{1}\) and the operators
\(\Eop{\alpha}\) and \(\Fop{\alpha}\), which do not involve \(x\). By \eqref{eq:Laxt} the entry of \(\Laxt{m}\) with
the indices \(\alpha,\beta\) is the operator \(f(x)\mapsto\ww{\beta}\,\Alim_{\alpha\beta}\,f(\Mq^{-1}x)\).

\subsection{The first entry}\label{sec:gauss}

In the following proofs we evaluate the constant terms at finite alphabets. For \(X=\{y_1,\dots,y_n\}\)
the series \(\Exp[(1-\Mt)X/\xi]\) is the expansion at \(\xi=\infty\) of
\[
 \prod_{l=1}^n\frac{\xi-\Mt y_l}{\xi-y_l},
\]
and the same holds with \(\Mt^{-1}\) in place of \(\Mt\). The constant term of the expansion of a rational function
\(\Psi(\xi)\) at \(\xi=\infty\) is the sum of the residues of \(\Psi(\xi)\,d\xi/\xi\) at all finite points.

\begin{proof}[Proof of Theorem~\ref{thm:entries}(i)]
\emph{Step 1.} We show that \(\Alim_{11}\) is the operator \(\Alim\) for the color \(1\) alone, where the power sums of the other
alphabets are constants. Let \(f\in\K[x]\otimes\La^{\otimes m}\) have degree \(d\), let \(M\) be a weight with all \(M_\alpha>d\), and
put \(N:=|M|\) and \(n:=M_1\).
Let \(F:=\lift{(f\,\ub{1})}{M}\) be the vector of Lemma~\ref{lem:lift}(i) for \(f\,\ub{1}\).
We compute coefficients at the sequences of colors with
\(\beta_1=\dots=\beta_n=1\) and \(\beta_{n+1},\dots,\beta_N>1\).
Let \(j>n\) and \(F':=\Rij{1,j+1}\cdots\Rij{1N}F\). By \eqref{eq:R} the coefficient of \(\Rij{1j}F'\) at such
a sequence is \(\Mt\) times that of \(F'\), plus an expression in the coefficient of \(F'\) at the sequence with
\(\beta_1\) and \(\beta_j\) exchanged. The last coefficient is \(0\). Indeed the first color \(\beta_j\) of
the new sequence is larger than \(1\), the operators \(\Rij{1,j+1},\dots,\Rij{1N}\) exchange it only with the
colors \(\beta_{j+1},\dots,\beta_N>1\), and the first color in \(F\) is \(1\). Hence
\(\Rij{1,n+1}\cdots\Rij{1N}F\) and \(\Mt^{N-n}F\) have the same coefficients at these sequences. The operators
\(\Rij{12},\dots,\Rij{1n}\) do not change the colors of these sequences, so
\[
 \bigl(\Rij{12}\cdots\Rij{1N}\,F\bigr)_{\beta_1\cdots\beta_N}
 =\Mt^{M_2+\dots+M_m}\,\bigl(\Rij{12}\cdots\Rij{1n}\,F\bigr)_{\beta_1\cdots\beta_N}.
\]
Both sides are given by \eqref{eq:limit}, the left
side for the colors \(1,\dots,m\) and the right side for the color \(1\) alone. This proves the claim.

\emph{Step 2.} Let \(m=1\), let \(f\in\K[x]\otimes\La\) have
degree \(d\), let \(N>d\), and put \(X:=\{x_2,\dots,x_N\}\). By \cite[Proposition~2.4]{NS19} and the formula
\cite[(2.15)]{NS19},
\[
 \Rij{12}\cdots\Rij{1N}\,f(x_1;X)=\prod_{l\geq2}\frac{x_1-\Mt x_l}{x_1-x_l}\,f(x_1;X)
 +\sum_{j\geq2}\frac{(\Mt-1)\,x_j}{x_1-x_j}\,\prod_{l\neq1,j}\frac{x_j-\Mt x_l}{x_j-x_l}\,f(x_j;X+x_1-x_j).
\]
The summands are the residues of
\[
 \prod_{l\geq2}\frac{\xi-\Mt x_l}{\xi-x_l}\,f(\xi;X+x_1-\xi)\,\frac{d\xi}{\xi-x_1}
\]
at \(\xi=x_1\) and \(\xi=x_j\). By \eqref{eq:aone} their sum is \(\aone{1}f(x_1;X)\). By \eqref{eq:limit} it
is \(\Alim f(x_1;X)\).
\end{proof}

\subsection{The quantum group}\label{sec:quantumgroup}

Takemura and Uglov define an action of the quantum group of \(\mathfrak{sl}_m\) on \(\Aux^{\otimes N}\) by the formulas
\cite[(2.17), (2.18)]{TU} for \(N=1\) and the coproduct \(\Delta^-\) of \cite[(2.9), (2.10)]{TU}. For \(1\leq\alpha<m\) we use
its generators in the form
\begin{equation}\label{eq:qgroup}
 \begin{aligned}
 \qe{\alpha}(f\,\ub{\beta_1}\otimes\cdots\otimes\ub{\beta_N})
  &:=\sum_{i:\,\beta_i=\alpha+1}\Mt^{\#\{j>i\,:\,\beta_j=\alpha\}}\,
   f\,\ub{\beta_1}\otimes\cdots\otimes\ub{\alpha}\otimes\cdots\otimes\ub{\beta_N},\\
 \qf{\alpha}(f\,\ub{\beta_1}\otimes\cdots\otimes\ub{\beta_N})
  &:=\sum_{i:\,\beta_i=\alpha}\Mt^{\#\{j<i\,:\,\beta_j=\alpha+1\}}\,
   f\,\ub{\beta_1}\otimes\cdots\otimes\ub{\alpha+1}\otimes\cdots\otimes\ub{\beta_N},
 \end{aligned}
\end{equation}
where the new vector \(\ub{\alpha}\) or \(\ub{\alpha+1}\) is in the factor \(i\). Let \(\Mt\) be the parameter \(q^2\) of
\cite{TU}, and let \(\gTU\) and \(\Hi{i}'\) be the operators of Section~\ref{sec:hecke}. On the vectors of weight \(M\)
\[
 \qe{\alpha}=\Mt^{M_\alpha/2}\,\gTU\,\dot F_{m-\alpha}\,\gTU^{-1},\qquad
 \qf{\alpha}=\Mt^{M_{\alpha+1}/2}\,\gTU\,\dot E_{m-\alpha}\,\gTU^{-1},
\]
where \(\dot E_a\) and \(\dot F_a\) are the generators in \cite{TU}. They commute with \(x_1,\dots,x_N\) and with the
operators \(\Hi{i}'\) by the proof of \cite[Proposition~5.2]{TU}. Hence
\begin{equation}\label{eq:efcommute}
 \qe{\alpha}\,\Hi{i}=\Hi{i}\,\qe{\alpha},\qquad\qf{\alpha}\,\Hi{i}=\Hi{i}\,\qf{\alpha}\qquad(1\leq i<N).
\end{equation}

On the vectors \(\lift{f}{M}\) of Lemma~\ref{lem:lift}
with \(f\in\La^{\otimes m}\) the generators depend on the weight only by a power of \(\Mt\), and
they are given by the operators \(\Eop{\alpha}\) and \(\Fop{\alpha}\). For a weight \(M'\) put \(\theta'_\beta:=\Mt^{M'_\beta}\).

\begin{lemma}\label{lem:ef}
Let \(f\in\La^{\otimes m}\), let \(M\) be a weight, and let \(1\leq\alpha<m\).
\begin{enumerate}
\item[(i)] If \(M_{\alpha+1}\geq1\) and \(M'=M+\unitw{\alpha}-\unitw{\alpha+1}\), then
\[
 (1-\Mt)\,\qe{\alpha}\,\lift{f}{M}=\lift{(f-\theta'_\alpha\,\Eop{\alpha}f)}{M'}.
\]
\item[(ii)] If \(M_\alpha\geq1\) and \(M'=M-\unitw{\alpha}+\unitw{\alpha+1}\), then
\[
 (1-\Mt)\,\qf{\alpha}\,\lift{f}{M}=\lift{(\Fop{\alpha}f-\theta'_{\alpha+1}\,f)}{M'}.
\]
\end{enumerate}
\end{lemma}

\begin{proof}
(i) By \eqref{eq:efcommute} the vector \(\qe{\alpha}\lift{f}{M}\) is in \(\Inv{N}{0}\), and it has weight \(M'\).
By Lemma~\ref{lem:lift} it is determined by its coefficient at the weakly increasing sequence of weight
\(M'\). Let \(\Xa{1},\dots,\Xa{m}\) be the alphabets of this sequence, and let \(y_1,\dots,y_n\) with
\(n:=M'_\alpha\) be the variables of the factors of color \(\alpha\), in the order of the factors. For
\(1\leq r\leq n\) let \(\varphi_r\) be the coefficient of \(\lift{f}{M}\) at the sequence in which the factor
with the variable \(y_r\) has the color \(\alpha+1\) instead of \(\alpha\). By \eqref{eq:qgroup} the coefficient of
\(\qe{\alpha}\lift{f}{M}\) is
\[
 \sum_{r=1}^n\Mt^{n-r}\,\varphi_r,\qquad\text{where}\quad
 \varphi_n=f(\Xa{\alpha}-y_n\,|\,\Xa{\alpha+1}+y_n).
\]
By \eqref{eq:reorder}, with the exchange \(\swap_r\) of \(y_r\) and \(y_{r+1}\),
\[
 \varphi_r=\frac{y_r-\Mt^{-1}y_{r+1}}{y_r-y_{r+1}}\,\swap_r\varphi_{r+1}
 -\frac{(1-\Mt^{-1})\,y_{r+1}}{y_r-y_{r+1}}\,\varphi_{r+1}.
\]
Hence the coefficient of \(\qe{\alpha}\lift{f}{M}\) is
\[
 \sum_{j=1}^nc_j\,f(\Xa{\alpha}-y_j\,|\,\Xa{\alpha+1}+y_j)
\]
with rational functions \(c_j\) of \(y_1,\dots,y_n\) that do not depend on \(f\). Only \(\varphi_1\) contributes to
the summand with \(j=1\), so
\[
 c_1=\Mt^{n-1}\prod_{l\geq2}\frac{y_1-\Mt^{-1}y_l}{y_1-y_l}=\prod_{l\geq2}\frac{\Mt y_1-y_l}{y_1-y_l}.
\]
For every \(f\) the sum is symmetric in \(y_1,\dots,y_n\). Its values for \(f=1\) and
\(f=\pX{k}{\alpha+1}\), \(k\geq1\), determine the \(c_j\). Hence a permutation of the variables \(y_l\) permutes the
\(c_j\), and
\[
 c_j=\prod_{l\neq j}\frac{\Mt y_j-y_l}{y_j-y_l}.
\]
By \eqref{eq:EF}, \(\Eop{\alpha}f\) is the sum of the residues of
\[
 \prod_{l=1}^n\frac{\xi-\Mt^{-1}y_l}{\xi-y_l}\,f(\Xa{\alpha}-\xi\,|\,\Xa{\alpha+1}+\xi)\,\frac{d\xi}{\xi}.
\]
The residue at \(\xi=0\) is \(\Mt^{-n}f\), and the residue at \(\xi=y_j\) is
\((\Mt-1)\,\Mt^{-n}\,c_j\,f(\Xa{\alpha}-y_j\,|\,\Xa{\alpha+1}+y_j)\). We multiply by \(\Mt^n=\theta'_\alpha\) and obtain
(i).

(ii) The proof is similar. Let \(y_1,\dots,y_n\) with \(n:=M'_{\alpha+1}\) be the variables of the factors of
color \(\alpha+1\) in the weakly increasing sequence of weight \(M'\), and let \(\varphi_r\) be the coefficient of
\(\lift{f}{M}\) at the sequence in which the factor with the variable \(y_r\) has the color \(\alpha\) instead of
\(\alpha+1\). The coefficient of \(\qf{\alpha}\lift{f}{M}\) is \(\sum_r\Mt^{r-1}\varphi_r\) with
\(\varphi_1=f(\Xa{\alpha}+y_1\,|\,\Xa{\alpha+1}-y_1)\), and \eqref{eq:reorder} expresses \(\varphi_{r+1}\) by
\(\varphi_r\). Only \(\varphi_n\) contributes to the summand with \(y_n\), and the coefficient is
\[
 \sum_{j=1}^n\,\prod_{l\neq j}\frac{y_j-\Mt y_l}{y_j-y_l}\;f(\Xa{\alpha}+y_j\,|\,\Xa{\alpha+1}-y_j).
\]
By \eqref{eq:EF}, \(\Fop{\alpha}f\) is the sum of the residue \(\Mt^nf\) at \(\xi=0\) and of the residues at the
\(y_j\), which are the summands of this sum multiplied by \(1-\Mt\).
\end{proof}

If \(\Mt\) is the parameter \(q^2\) of \cite{Vas}, the two sums over \(j\) in this proof are the
constant terms in \(z\) of the operators \(\hat{\mathbf E}_\alpha(z)\) and \(\hat{\mathbf F}_\alpha(z)\) of Vasserot
\cite[Section~2.2]{Vas}, divided by \((q-q^{-1})\,q^{1-n}\).

By \eqref{eq:productR} the product \(\Rij{12}\cdots\Rij{1N}\) consists of Hecke operators and of the operator \(C_N\) of
Section~\ref{sec:hecke}, which moves the first factor to the last place. So we also need the operators \eqref{eq:qgroup} for the
order \(2,\dots,N,1\) of the factors. We denote them by \(\qe{\alpha}^\circ\) and \(\qf{\alpha}^\circ\).

\begin{lemma}\label{lem:efone}
Let \(h\in\Vk{1}\), let \(M\) be a weight with all \(M_\gamma\geq1\), and let \(1\leq\alpha<m\).
\begin{enumerate}
\item[(i)] If \(M_{\alpha+1}\geq2\) and \(M'=M+\unitw{\alpha}-\unitw{\alpha+1}\), then
\[
 \begin{aligned}
 (1-\Mt)\,\qe{\alpha}\,\lift{h}{M}
  &=\lift{\bigl(h-\theta'_\alpha\Mt^{-1}\,(\Mt^{1-e_{\alpha\alpha}}\,\Eop{\alpha}
   -(1-\Mt)\,e_{\alpha,\alpha+1})\,h\bigr)}{M'},\\
 (1-\Mt)\,\qe{\alpha}^\circ\,\lift{h}{M}
  &=\lift{\bigl((\Mt^{e_{\alpha\alpha}}+(1-\Mt)\,e_{\alpha,\alpha+1})\,h
   -\theta'_\alpha\,\Eop{\alpha}h\bigr)}{M'}.
 \end{aligned}
\]
\item[(ii)] If \(M_\alpha\geq2\) and \(M'=M-\unitw{\alpha}+\unitw{\alpha+1}\), then
\[
 \begin{aligned}
 (1-\Mt)\,\qf{\alpha}\,\lift{h}{M}
  &=\lift{\bigl((\Mt^{e_{\alpha+1,\alpha+1}}\,\Fop{\alpha}+(1-\Mt)\,e_{\alpha+1,\alpha})\,h
   -\theta'_{\alpha+1}\,h\bigr)}{M'},\\
 (1-\Mt)\,\qf{\alpha}^\circ\,\lift{h}{M}
  &=\lift{\bigl(\Fop{\alpha}h-\theta'_{\alpha+1}\Mt^{-1}\,(\Mt^{1-e_{\alpha+1,\alpha+1}}
   -(1-\Mt)\,e_{\alpha+1,\alpha})\,h\bigr)}{M'}.
 \end{aligned}
\]
\end{enumerate}
\end{lemma}

\begin{proof}
Let \(\qe{\alpha}'\) and \(\qf{\alpha}'\) be the operators \eqref{eq:qgroup} for the factors \(2,\dots,N\). On the
vectors of weight \(M\)
\[
 \begin{aligned}
 \qe{\alpha}&=\qe{\alpha}'+\Mt^{M_\alpha}\,e_{\alpha,\alpha+1}^{(1)},&\qquad
 \qe{\alpha}^\circ&=\Mt^{e_{\alpha\alpha}^{(1)}}\,\qe{\alpha}'+e_{\alpha,\alpha+1}^{(1)},\\
 \qf{\alpha}&=\Mt^{e_{\alpha+1,\alpha+1}^{(1)}}\,\qf{\alpha}'+e_{\alpha+1,\alpha}^{(1)},&\qquad
 \qf{\alpha}^\circ&=\qf{\alpha}'+\Mt^{M_{\alpha+1}}\,e_{\alpha+1,\alpha}^{(1)}.
 \end{aligned}
\]
For \(h=f\,\ub{\delta}\) the factors \(2,\dots,N\) of \(\lift{h}{M}\) form the vector \(\lift{f}{M-\unitw{\delta}}\),
where \(x_1\) is a constant. By Lemma~\ref{lem:ef} for the weight \(M-\unitw{\delta}\),
\[
 \begin{aligned}
 (1-\Mt)\,\qe{\alpha}'\,\lift{h}{M}
  &=\lift{(h-\theta'_\alpha\,\Mt^{-e_{\alpha\alpha}}\,\Eop{\alpha}h)}{M'},\\
 (1-\Mt)\,\qf{\alpha}'\,\lift{h}{M}
  &=\lift{(\Fop{\alpha}h-\theta'_{\alpha+1}\,\Mt^{-e_{\alpha+1,\alpha+1}}\,h)}{M'}.
 \end{aligned}
\]
In (i) \(M-\unitw{\alpha+1}=M'-\unitw{\alpha}\), so \(e_{\alpha,\alpha+1}^{(1)}\) maps \(\lift{h}{M}\) to
\(\lift{(e_{\alpha,\alpha+1}h)}{M'}\), and \(\Mt^{M_\alpha}=\theta'_\alpha\Mt^{-1}\). In (ii)
\(M-\unitw{\alpha}=M'-\unitw{\alpha+1}\), so \(e_{\alpha+1,\alpha}^{(1)}\) maps \(\lift{h}{M}\) to
\(\lift{(e_{\alpha+1,\alpha}h)}{M'}\), and \(\Mt^{M_{\alpha+1}}=\theta'_{\alpha+1}\Mt^{-1}\). This gives the four formulas.
\end{proof}

By the definition of \(C_N\) we have
\(\qe{\alpha}\,C_N=C_N\,\qe{\alpha}^\circ\) and \(\qf{\alpha}\,C_N=C_N\,\qf{\alpha}^\circ\). By
\eqref{eq:productR} and \eqref{eq:efcommute}
\begin{equation}\label{eq:efR}
 \qe{\alpha}\,\Rij{12}\cdots\Rij{1N}=\Rij{12}\cdots\Rij{1N}\,\qe{\alpha}^\circ,\qquad
 \qf{\alpha}\,\Rij{12}\cdots\Rij{1N}=\Rij{12}\cdots\Rij{1N}\,\qf{\alpha}^\circ.
\end{equation}

\begin{proof}[Proof of Theorem~\ref{thm:entries}(ii)--(iv)]
(ii) Let \(f\in\K[x]\otimes\La^{\otimes m}\) have degree \(d\), let \(M\) be a weight with all
\(M_\gamma\geq d+2\), let \(M'\) be the weight of Lemma~\ref{lem:efone}(i), and let \(\beta\) be a color. Put
\(\ubs{0}:=0\) and
\[
 \ubs{\beta}:=\ub{1}+\dots+\ub{\beta},\qquad
 \rho_\beta:=\Mt^{M_{\beta+1}+\dots+M_m},\qquad
 \rho'_\beta:=\Mt^{M'_{\beta+1}+\dots+M'_m}.
\]
We apply the first equation of \eqref{eq:efR}, multiplied by \(1-\Mt\), to \(\lift{(f\,\ubs{\beta})}{M}\). By
\eqref{eq:limit} and Lemma~\ref{lem:efone}(i) the left side is
\[
 \rho_\beta\,\lift{\bigl((1-\theta'_\alpha\Mt^{-1}\,(\Mt^{1-e_{\alpha\alpha}}\,\Eop{\alpha}
 -(1-\Mt)\,e_{\alpha,\alpha+1}))\,\Alim(f\,\ub{\beta})\bigr)}{M'}.
\]
For the right side,
\[
 (\Mt^{e_{\alpha\alpha}}+(1-\Mt)\,e_{\alpha,\alpha+1})\,\ubs{\beta}=
 \begin{cases}
  \ubs{\beta}&(\beta\neq\alpha),\\
  \Mt\,\ubs{\alpha}+(1-\Mt)\,\ubs{\alpha-1}&(\beta=\alpha),
 \end{cases}
\]
and \(\rho'_\beta=\rho_\beta\) for \(\beta\neq\alpha\), \(\rho'_\alpha=\Mt^{-1}\rho_\alpha\) and, if \(\alpha\geq2\),
\(\rho'_{\alpha-1}=\theta'_\alpha\,\rho'_\alpha\). By Lemma~\ref{lem:efone}(i) and \eqref{eq:limit} for the weight
\(M'\) the right side is
\[
 \rho_\beta\,\lift{\bigl(\Alim\,(1-\theta'_\alpha\Mt^{-1}\,(\Mt^{1-e_{\alpha\alpha}}\,\Eop{\alpha}
 -(1-\Mt)\,e_{\alpha-1,\alpha}))(f\,\ub{\beta})\bigr)}{M'}.
\]
By Lemma~\ref{lem:lift}(ii) the two elements of \(\Vk{1}\) are equal. The summands \(\Alim(f\,\ub{\beta})\) cancel,
and the other summands are the first relation in \eqref{eq:intertwine}.

Now let \(M'\) be the weight of Lemma~\ref{lem:efone}(ii), and define \(\rho'_\beta\) by the same formula. Then
\[
 (\Mt^{1-e_{\alpha+1,\alpha+1}}-(1-\Mt)\,e_{\alpha+1,\alpha})\,\ubs{\beta}=
 \begin{cases}
  \Mt\,\ubs{\beta}&(\beta\neq\alpha),\\
  \ubs{\alpha}-(1-\Mt)\,\ubs{\alpha+1}&(\beta=\alpha),
 \end{cases}
\]
and \(\rho'_\beta=\rho_\beta\) for \(\beta\neq\alpha\), \(\rho'_\alpha=\Mt\,\rho_\alpha\) and
\(\theta'_{\alpha+1}\,\rho'_{\alpha+1}=\rho'_\alpha\). In the same way the second equation of \eqref{eq:efR} gives
\[
 \bigl(\Mt^{e_{\alpha+1,\alpha+1}}\,\Fop{\alpha}+(1-\Mt)\,e_{\alpha+1,\alpha}-\theta'_{\alpha+1}\bigr)\,\Alim
 =\Alim\,\bigl(\Mt^{e_{\alpha\alpha}}\,\Fop{\alpha}+(1-\Mt)\,e_{\alpha+1,\alpha}-\theta'_{\alpha+1}\bigr),
\]
and this is the second relation in \eqref{eq:intertwine}.

(iii) We apply the first relation to \(f\,\ub{1}\). The coefficients of \(\ub{\alpha}\) give
\(\Alim_{11}\Eop{1}f=\Eop{1}\Alim_{11}f-(1-\Mt)\,\Alim_{21}f\) for \(\alpha=1\) and
\(\Mt\,\Alim_{\alpha1}\Eop{\alpha}f=\Eop{\alpha}\Alim_{\alpha1}f-(1-\Mt)\,\Alim_{\alpha+1,1}f\) for \(\alpha\geq2\).

(iv) We apply the second relation for the index \(\beta\) in place of \(\alpha\) to \(f\,\ub{\beta}\) and compare
the coefficients of \(\ub{\alpha}\). The left side gives
\(\Mt\,\Alim_{\alpha\beta}\Fop{\beta}f+(1-\Mt)\,\Alim_{\alpha,\beta+1}f\). The right side gives
\(\Fop{\beta}\Alim_{\alpha\beta}f\) for \(\alpha\neq\beta+1\) and
\(\Mt\,\Fop{\beta}\Alim_{\beta+1,\beta}f+(1-\Mt)\,\Alim_{\beta\beta}f\) for \(\alpha=\beta+1\).
\end{proof}

\subsection{The operators \texorpdfstring{\(\dplus\) and \(\dminus\)}{d+ and d-}}\label{sec:dpm}

The operators \(\dplus\) and \(\dminus\) of the double Dyck path algebra are limits of two maps for finitely many particles. The
first map is the inclusion of \(\Inv{N}{0}\) in \(\Inv{N}{1}\), see \eqref{eq:Inv}. The second map is a multiplication by \(x_1\), followed
by a symmetrization that maps \(\Inv{N}{1}\) to \(\Inv{N}{0}\). It is \(\Mt\) times the sum of the operators
\[
 \mathsf S_j:=\Hinv{j-1}\cdots\Hinv{1}\,x_1\qquad(1\leq j\leq N)\qquad\text{on }\Aux^{\otimes N}.
\]
For \(N\to\infty\) both maps are given by operators between \(\Vk{0}=\La^{\otimes m}\) and \(\Vk{1}\).

\begin{proposition}\label{prop:dpm}
\begin{enumerate}
\item[(i)] There are unique operators \(\dplus\colon\Vk{0}\to\Vk{1}\) of degree \(0\) and
\(\dminus\colon\Vk{1}\to\Vk{0}\) of degree \(1\) such that, for all \(f\in\Vk{0}\) and \(h\in\Vk{1}\) of degree
\(d\) and every weight \(M\) with all \(M_\alpha\geq d+m\),
\begin{equation}\label{eq:dpm}
 \lift{f}{M}=\lift{(\dplus f)}{M},\qquad
 \Mt\,(\mathsf S_1+\dots+\mathsf S_N)\,\lift{h}{M}=\lift{(\dminus h)}{M},\qquad N=|M|.
\end{equation}
\item[(ii)] Write \(\dplus f=\sum_\alpha d_{+,\alpha}(f)\,\ub{\alpha}\) and
\(\dminus(f\,\ub{\alpha})=d_{-,\alpha}(f)\). Then
\[
 d_{+,1}f=f(\Xa{1}+x),\qquad
 d_{-,m}f=\frac{\Mt^2}{\Mt-1}\,[\xi^0]\,\xi\,\Exp\bigl[(1-\Mt^{-1})\Xa{m}/\xi\bigr]\,f(\xi;\Xa{m}-\xi),
\]
and for \(1\leq\alpha<m\)
\[
 (1-\Mt)\,d_{+,\alpha+1}=\Eop{\alpha}\,d_{+,\alpha}-\Mt\,d_{+,\alpha}\,\Eop{\alpha},\qquad
 (1-\Mt)\,d_{-,\alpha}=\Mt\,[d_{-,\alpha+1},\Eop{\alpha}].
\]
\end{enumerate}
\end{proposition}

\begin{proof}
\emph{Step 1.} We show that \(\mathsf S_1+\dots+\mathsf S_N\) maps \(\Inv{N}{1}\) to \(\Inv{N}{0}\). Let
\(F\in\Inv{N}{1}\) and \(1\leq i<N\). By the relations in Proposition~\ref{prop:hecke}(i), \(\Hi{i}\,\mathsf S_j\) is
equal to \(\mathsf S_j\,\Hi{i}\) for \(j<i\) and to \(\mathsf S_j\,\Hi{i+1}\) for \(j>i+1\). Hence
\(\Hi{i}\,\mathsf S_jF=\Mt\,\mathsf S_jF\) for \(j\neq i,i+1\). Since \(\Hi{i}\,\mathsf S_{i+1}=\mathsf S_i\) and
\(\Hi{i}=\Mt\,\Hinv{i}+\Mt-1\),
\[
 \Hi{i}\,(\mathsf S_i+\mathsf S_{i+1})=\Mt\,\mathsf S_{i+1}+(\Mt-1)\,\mathsf S_i+\mathsf S_i
 =\Mt\,(\mathsf S_i+\mathsf S_{i+1}).
\]
By Lemma~\ref{lem:lift}(ii), for every weight \(M\) with all \(M_\alpha>d\) there are unique operators
\(\dplus^M\) and \(\dminus^M\) on the elements of degree \(d\) with the property \eqref{eq:dpm} for this \(M\). It
remains to prove that their components \(d_{+,\alpha}^M\) and \(d_{-,\alpha}^M\) are given by the formulas in (ii) if
all \(M_\alpha\geq d+m\).

\emph{Step 2.} The sequences \(1,\beta_2,\dots,\beta_N\) with \(\beta_2\leq\dots\leq\beta_N\) are weakly increasing.
Hence \(d_{+,1}^Mf=f(\Xa{1}+x)\).

For \(d_{-,m}^M\) let \(y_1,\dots,y_n\) with \(n:=M_m\) be the variables of the factors of color \(m\) in the weakly
increasing sequence of weight \(M\), and let \(\psi_j\) be the coefficient of
\(\mathsf S_j\,\lift{(f\,\ub{m})}{M}\) at this sequence. The first color in \(\lift{(f\,\ub{m})}{M}\) is \(m\), and
\(\Hi{1},\dots,\Hi{j-1}\) permute only the first \(j\) colors. Hence \(\psi_j=0\) for \(j\leq N-n\). By
\eqref{eq:T}, for \(F'\in\Aux\otimes\Aux\) and \(\alpha<\beta\) the coefficient of \(\Hop^{-1}F'\) at
\(\ub{\alpha}\otimes\ub{\beta}\) is \(\swap F'_{\beta\alpha}\), plus an expression in \(F'_{\alpha\beta}\). Hence
\(\psi_{N-n+1}=y_1\,f(y_1;\Xa{m}-y_1)\). For two factors of the same color \eqref{eq:T} gives
\[
 \Hop^{-1}\varphi=\frac{\Mt^{-1}x_1-x_2}{x_1-x_2}\,\swap\varphi+\frac{(1-\Mt^{-1})\,x_2}{x_1-x_2}\,\varphi,
 \qquad\varphi\in\K[x_1,x_2].
\]
As in the proof of Lemma~\ref{lem:ef}, the sum of the \(\psi_j\) is
\[
 \sum_{j=1}^nc_j\,y_j\,f(y_j;\Xa{m}-y_j),\qquad
 c_j=\prod_{l\neq j}\frac{y_j-\Mt^{-1}y_l}{y_j-y_l}.
\]
Indeed only \(\psi_N\) contributes to the summand with \(j=n\), and by Step 1 the sum is symmetric in
\(y_1,\dots,y_n\). The summands multiplied by \(1-\Mt^{-1}\) are the residues of
\[
 \prod_{l=1}^n\frac{\xi-\Mt^{-1}y_l}{\xi-y_l}\,f(\xi;\Xa{m}-\xi)\,d\xi
\]
at the points \(\xi=y_j\), and there are no other finite poles. This is the formula for \(d_{-,m}\).

\emph{Step 3.} Let \(1\leq\alpha<m\), let \(M\) and \(M'=M+\unitw{\alpha}-\unitw{\alpha+1}\) be weights with all
entries larger than \(d\), and put
\[
 B:=1-\theta'_\alpha\Mt^{-1}\,\bigl(\Mt^{1-e_{\alpha\alpha}}\,\Eop{\alpha}-(1-\Mt)\,e_{\alpha,\alpha+1}\bigr)
 \qquad\text{on }\Vk{1}.
\]
We apply \((1-\Mt)\,\qe{\alpha}\) to the equations \eqref{eq:dpm} for \(M\). The operator \(\qe{\alpha}\) commutes with
\(x_1\) and with the Hecke operators, so Lemma~\ref{lem:ef}(i) and Lemma~\ref{lem:efone}(i) give
\[
 \dplus^{M'}\,(1-\theta'_\alpha\,\Eop{\alpha})=B\,\dplus^M,\qquad
 \dminus^{M'}\,B=(1-\theta'_\alpha\,\Eop{\alpha})\,\dminus^M.
\]
If \(d_{+,\alpha}^M\) and \(d_{+,\alpha}^{M'}\) are given by (ii), then the coefficients of \(\ub{\alpha}\) in the
first relation show that \(d_{+,\alpha+1}^M\) is given by (ii). If \(d_{-,\alpha+1}^M\) and \(d_{-,\alpha+1}^{M'}\)
are given by (ii), then the second relation, applied to \(f\,\ub{\alpha+1}\), shows that \(d_{-,\alpha}^{M'}\) is
given by (ii). By Step 2 and induction, \(d_{+,\alpha}^M\) is given by (ii) for all \(M\) with entries at
least \(d+\alpha\), and \(d_{-,\alpha}^M\) is given by (ii) for all \(M\) with entries at least \(d+1+m-\alpha\).
\end{proof}

\begin{example}\label{ex:entries}
We continue Example~\ref{ex:limit} at level two and consider the elements of degree \(1\). Put
\(a:=\pX{1}{1}\) and \(b:=\pX{1}{2}\). By \eqref{eq:EF} and \eqref{eq:aone}
\[
 \begin{aligned}
 \Eop{1}\,x&=x,&\Eop{1}\,a&=\Mt^{-1}a,&\Eop{1}\,b&=b+(1-\Mt^{-1})\,a,\\
 \Fop{1}\,x&=x,&\Fop{1}\,a&=a+(1-\Mt)\,b,&\Fop{1}\,b&=\Mt\,b,\\
 \aone{1}\,x&=x+(1-\Mt)\,a,&\aone{1}\,a&=\Mt\,a,&\aone{1}\,b&=b.
 \end{aligned}
\]
For instance \([\Eop{1},\aone{1}]\,x=\Eop{1}(x+(1-\Mt)\,a)-\aone{1}\,x=(1-\Mt)(\Mt^{-1}-1)\,a\), so
\(\Alim_{21}\,x=(\Mt^{-1}-1)\,a\). In the basis \(x,a,b\) Theorem~\ref{thm:entries} gives
\[
 \begin{gathered}
 \Alim_{11}=\begin{pmatrix}1&0&0\\1-\Mt&\Mt&0\\0&0&1\end{pmatrix},\qquad
 \Alim_{12}=\begin{pmatrix}1&0&0\\1-\Mt&\Mt&0\\1-\Mt&0&\Mt\end{pmatrix},\\
 \Alim_{21}=\begin{pmatrix}0&0&0\\\Mt^{-1}-1&0&1-\Mt^{-1}\\0&0&0\end{pmatrix},\qquad
 \Alim_{22}=\begin{pmatrix}1&0&0\\1-\Mt&1&\Mt-1\\1-\Mt&0&\Mt\end{pmatrix}.
 \end{gathered}
\]
In the basis \(x\,\ub{1},a\,\ub{1},b\,\ub{1},x\,\ub{2},a\,\ub{2},b\,\ub{2}\) the Lax operator is
\[
 \Laxt{2}=\begin{pmatrix}
 \Mq^{-1}\ww{1}&0&0&\Mq^{-1}\ww{2}&0&0\\
 (1-\Mt)\Mq^{-1}\ww{1}&\Mt\ww{1}&0&(1-\Mt)\Mq^{-1}\ww{2}&\Mt\ww{2}&0\\
 0&0&\ww{1}&(1-\Mt)\Mq^{-1}\ww{2}&0&\Mt\ww{2}\\
 0&0&0&\Mq^{-1}\ww{2}&0&0\\
 (\Mt^{-1}-1)\Mq^{-1}\ww{1}&0&(1-\Mt^{-1})\ww{1}&(1-\Mt)\Mq^{-1}\ww{2}&\ww{2}&(\Mt-1)\ww{2}\\
 0&0&0&(1-\Mt)\Mq^{-1}\ww{2}&0&\Mt\ww{2}
 \end{pmatrix}.
\]
Its eigenvalues are the contents of the addable corners of the two pairs of partitions of size \(1\). They are
\(\Mq^{-1}\ww{1},\Mt\ww{1},\ww{2}\) for the pair \(((1),\varnothing)\) and
\(\Mq^{-1}\ww{2},\Mt\ww{2},\ww{1}\) for the pair \((\varnothing,(1))\). The eigenvectors for the pair
\(((1),\varnothing)\) are, in this order,
\[
 \begin{gathered}
 x\,\ub{1}-\frac{(\Mt-1)\,\ww{1}}{(\Mq\Mt-1)(\Mq\ww{2}-\ww{1})}\,a\,\ub{1}
 +\frac{(\Mt-1)\,\ww{1}}{\Mt\,(\Mq\ww{2}-\ww{1})}\,a\,\ub{2},\\
 a\,\ub{1},\qquad a\,\ub{2}-\frac{\Mt\ww{2}}{\Mt\ww{1}-\ww{2}}\,a\,\ub{1}.
 \end{gathered}
\]
The operators of Proposition~\ref{prop:dpm} are
\[
 \begin{aligned}
 \dplus\,a&=(x+a)\,\ub{1}+\Mt^{-1}a\,\ub{2},&\dminus\,\ub{1}&=\Mt\,a,\\
 \dplus\,b&=b\,\ub{1}+\bigl(x+b+(1-\Mt^{-1})\,a\bigr)\,\ub{2},&\dminus\,\ub{2}&=\Mt\,b.
 \end{aligned}
\]
The formulas for \(\dplus\,a\) and \(\dminus\,\ub{1}\) can already be seen for \(M=(1,1)\). There the vectors
\(\lift{a}{M}\), \(\lift{(\dplus\,a)}{M}\) and \((\mathsf S_1+\mathsf S_2)\,\lift{\ub{1}}{M}\) are all equal to
\(x_1\,\ub{1}\otimes\ub{2}+\Mt^{-1}x_2\,\ub{2}\otimes\ub{1}\).
\end{example}

\section{The double Dyck path algebra}\label{sec:dyck}

We prove Theorem~\ref{thm:dyck}(i), which contains the exchange relation as one of the relations of the double Dyck path
algebra. Section~\ref{sec:dyckoperators} states the relations. Section~\ref{sec:finiteN} deduces them from relations of Cherednik
operators for finitely many particles. In Section~\ref{sec:joint} we compute a basis of joint eigenvectors of the operators \(\zz{i}\)
of \eqref{eq:zz} and of the commuting operators of Section~\ref{sec:cartan}.
Section~\ref{sec:leading} determines the leading terms of the eigenvectors in \(\La^{\otimes m}\).
In Section~\ref{sec:geometry} this basis is compared with the fixed
points of the torus on the spaces \(\Pk{k}\). Put \(q_3:=\Mt/\Mq\).

\subsection{The operators}\label{sec:dyckoperators}

On \(\Vk{k}\) the operators \(\Hi{i}\), \(\Rij{ij}\) and \(x_i\) act on the factors \(\Aux\).
Let \(\dplus\colon\Vk{k}\to\Vk{k+1}\) be the operator \(\dplus\) of Proposition~\ref{prop:dpm} on the factor
\(\La^{\otimes m}\), with the new factor \(\Aux\) in the last place. Let \(\dminus^{(k)}\colon\Vk{k}\to\Vk{k-1}\) be
the operator \(\dminus\) of Proposition~\ref{prop:dpm} on the \(k\)-th factor \(\Aux\) and on \(\La^{\otimes m}\).
For \(k\geq1\) put
\begin{equation}\label{eq:dminusk}
 \dminus:=\dminus^{(k)}\,\Hi{k-1}\cdots\Hi{1}\colon\Vk{k}\to\Vk{k-1},\qquad
 \Comm:=\dplus\,\dminus-\dminus\,\dplus\colon\Vk{k}\to\Vk{k}.
\end{equation}

On \(\Vk{1}\) the operator
\(\zz{1}\) of \eqref{eq:zz}
is the Lax operator \(\Laxt{m}\). On \(\Vk{2}\),
\(\Hi{1}=\Mt\,\Flip\,\RR^{-1}\) by Proposition~\ref{prop:hecke}(ii), and
\(\Flip\,\Laxh{1}\,\Flip=\Laxh{2}\). Hence
\begin{equation}\label{eq:zztwo}
 \zz{1}=\RR\,\Laxh{1},\qquad \zz{2}=\Mt\,\Laxh{2}\,\RR^{-1},\qquad
 \zz{2}\,\zz{1}=\Mt\,\Laxh{2}\,\Laxh{1},\qquad
 \zz{1}\,\zz{2}=\Mt\,\RR\,\Laxh{1}\,\Laxh{2}\,\RR^{-1},
\end{equation}
and the exchange relation \eqref{eq:RLL} is the relation \(\zz{1}\zz{2}=\zz{2}\zz{1}\) on \(\Vk{2}\).

\begin{proposition}\label{prop:dyck}
The following relations hold on \(\Vk{k}\).
\begin{enumerate}
\item[(i)] \(\zz{i}\,\zz{j}=\zz{j}\,\zz{i}\) for all \(i,j\), and \(\Hi{i}\,\zz{j}=\zz{j}\,\Hi{i}\) for
\(j\neq i,i+1\).
\item[(ii)] \(\dplus\,\Hi{i}=\Hi{i}\,\dplus\), \(\dplus\,\zz{i}=\zz{i}\,\dplus\) and
\(\Hi{k+1}\,\dplus^2=\Mt\,\dplus^2\).
\item[(iii)] \(\dminus\,\Hi{i+1}=\Hi{i}\,\dminus\) for \(1\leq i\leq k-2\),
\(\dminus\,\zz{i+1}=\zz{i}\,\dminus\) for \(1\leq i\leq k-1\), and \(\dminus^2\,\Hi{1}=\Mt\,\dminus^2\) for
\(k\geq2\).
\item[(iv)] For \(k\geq1\),
\[
 \Comm\,\zz{1}=\Mq\Mt\,\Hi{k-1}\cdots\Hi{1}\,\zz{1}\,x_1,\qquad
 \zz{k}\,(\Mt\,\dplus\,\dminus-\dminus\,\dplus)=q_3\,\Comm\,\zz{1}.
\]
\item[(v)] \(\Comm\,\dplus=\Hi{k}\,\dplus\,\Comm\) for \(k\geq1\), and
\(\Comm\,\dminus\,\Hi{1}=\dminus\,\Comm\) for \(k\geq2\).
\end{enumerate}
\end{proposition}

We prove this proposition in Section~\ref{sec:finiteN}. It implies Theorem~\ref{thm:dyck}(i).

\begin{proof}[Proof of Theorem~\ref{thm:dyck}(i)]
The relations of the operators \(\Hi{i}\) with each other, the definition \(\Hi{i}\zz{i}\Hi{i}=\Mt\zz{i+1}\) and all relations
of the proposition except the first one in (iv) are the defining relations \cite[Definition~3.2.4]{CGM} of the double Dyck path
algebra with \((\Mt,\Mq^{-1})\) in place of \((q,t)\), for the action of the generators given in the theorem. The element
\(\varphi\) of \cite{CGM} acts by \((\Mt-1)^{-1}\Comm\).
\end{proof}

The operator \(\zz{1}\) is invertible by Corollary~\ref{cor:Azero}(i), so the first relation in
Proposition~\ref{prop:dyck}(iv) expresses the multiplication by \(x_1\) in terms of the generators and \(\zz{1}^{-1}\).

For finitely many particles these operators and their relations are due to Bechtloff Weising
\cite[Definition~3.2 and Proposition~3.4]{BW}. By \cite[Theorem~3.12]{BW} a sequence
of modules over double affine Hecke algebras with compatible maps between them has a limit that is a module over the double
Dyck path algebra. This theorem does not apply to the operators in this paper (Remark~\ref{rem:bw}), and we prove the relations directly.

\subsection{Finitely many particles}\label{sec:finiteN}

We first prove the relations (i)--(iv) of Proposition~\ref{prop:dyck} for Cherednik operators on the spaces \(\Inv{N}{k}\) of
\eqref{eq:Inv}.
By Lemma~\ref{lem:lift}(ii) both sides of such a relation become operators on \(\Vk{k}\). They are polynomials in the numbers
\(\theta_\beta=\Mt^{M_\beta}\) for a weight \(M\), and for \(\theta=0\) we obtain the relation on \(\Vk{k}\).
The relations (v) follow from (ii)--(iv), from the invertibility of \(\zz{1}\) and from the relations of \(x_1\) with \(\dplus\)
and \(\dminus\).

Let \(N\geq2\), and let \(w'=(w'_1,\dots,w'_m)\) be arbitrary parameters. On \(\Aux^{\otimes N}\) define
\begin{equation}\label{eq:Ych}
 \cyc:=C_N\,\Dilw{w'}^{(1)},\qquad
 \Ych{1}:=\Rij{12}\cdots\Rij{1N}\,\Dilw{w'}^{(1)},\qquad
 \Ych{i+1}:=\Mt^{-1}\,\Hi{i}\,\Ych{i}\,\Hi{i}\quad(1\leq i<N).
\end{equation}
By \eqref{eq:productR}
\begin{equation}\label{eq:Ycyc}
 \Ych{i}=\Mt^{N-i}\,\Hinv{i}\cdots\Hinv{N-1}\,\cyc\,\Hi{1}\cdots\Hi{i-1}\qquad(1\leq i\leq N),
\end{equation}
and the definitions of \(C_N\) and \(\Dilw{w'}\) give
\begin{equation}\label{eq:cyc}
 \cyc\,\Hi{i+1}=\Hi{i}\,\cyc\quad(1\leq i\leq N-2),\qquad
 \cyc\,x_{i+1}=x_i\,\cyc\quad(1\leq i<N),\qquad
 \cyc\,x_1=\Mq^{-1}x_N\,\cyc.
\end{equation}
The operators \(\Hi{i}\), \(x_i\) and \(\cyc\) satisfy the relations of a double affine Hecke algebra (Remark~\ref{rem:bw}), and the
\(\Ych{i}\) are its Cherednik operators. Let \(\mathsf S_j=\Hinv{j-1}\cdots\Hinv{1}\,x_1\), as in Section~\ref{sec:dpm}.

\begin{lemma}\label{lem:daha}
The following relations hold on \(\Aux^{\otimes N}\).
\begin{enumerate}
\item[(i)] \(\Ych{i}\,\Ych{j}=\Ych{j}\,\Ych{i}\) for all \(i,j\), and \(\Hi{i}\,\Ych{j}=\Ych{j}\,\Hi{i}\) for
\(j\neq i,i+1\).
\item[(ii)] \(\Ych{i}\,\mathsf S_j=\mathsf S_j\,\Ych{i+1}\) for \(i<j\), and
\(\Ych{N}\,\mathsf S_N=\Mq^{-1}\,\mathsf S_N\,\Ych{1}\).
\item[(iii)] \(\mathsf S_i\,\mathsf S_j=\mathsf S_j\,\mathsf S_{i+1}\,\Hi{1}\) for \(i<j\).
\end{enumerate}
\end{lemma}

\begin{proof}
We use the relation \(\Hi{i}\,x_{i+1}\,\Hi{i}=\Mt\,x_i\) in the forms \(x_{i+1}\Hi{i}=\Mt\,\Hinv{i}x_i\) and
\(\Hinv{i}x_i=\Mt^{-1}x_{i+1}\Hi{i}\).

(i) In \cite[Section~5.1]{TU} these relations are given for integral weights. In general they follow from the exchange
relation. By
Proposition~\ref{prop:hecke}(iv), \(\Ych{1}\) commutes with \(\Hi{2},\dots,\Hi{N-1}\). Let \(\mathsf L_1\) and
\(\mathsf L_2\) be the operators in \eqref{eq:RLLfinite}. Then \(\Ych{1}=\Rij{12}\,\mathsf L_1\), and
\(\Ych{2}=\Mt\,\mathsf L_2\,\Rij{12}^{-1}\) because \(\Hi{1}=\Mt\,\Fi{1}\,\Rij{12}^{-1}\). By \eqref{eq:RLLfinite},
\(\Ych{1}\Ych{2}=\Mt\,\mathsf L_2\,\mathsf L_1=\Ych{2}\Ych{1}\). The other relations follow from these by the braid
relations.

(ii) We have \(\Ych{N}\,\mathsf S_N=\cyc\,x_1=\Mq^{-1}x_N\,\cyc\). Since
\(\mathsf S_N=\Mt^{1-N}x_N\,\Hi{N-1}\cdots\Hi{1}\), \eqref{eq:Ycyc} gives \(\mathsf S_N\,\Ych{1}=x_N\,\cyc\). This proves
the second relation. Put \(\mathcal C:=\Hinv{N-1}\cdots\Hinv{1}\), so that \(\mathsf S_N=\mathcal C\,x_1\) and
\(\Hi{i}\,\mathcal C=\mathcal C\,\Hi{i+1}\) for \(i\leq N-2\). Then
\[
 \begin{aligned}
 \Ych{N-1}\,\mathsf S_N&=\Mt\,\Hinv{N-1}\,\cyc\,\Hi{1}\cdots\Hi{N-2}\,\mathcal C\,x_1
  =\Mt\,\Hinv{N-1}\,\cyc\,\mathcal C\,\Hi{2}\cdots\Hi{N-1}\,x_1,\\
 \mathsf S_N\,\Ych{N}&=\mathcal C\,\cyc\,x_2\,\Hi{1}\cdots\Hi{N-1}
  =\Mt\,\mathcal C\,\cyc\,\Hinv{1}\,\Hi{2}\cdots\Hi{N-1}\,x_1.
 \end{aligned}
\]
The right sides are equal, because \(\mathcal C\,\cyc\,\Hinv{1}=\Hinv{N-1}\,\cyc\,\mathcal C\) by \eqref{eq:cyc}. Hence
\(\Ych{N-1}\mathsf S_N=\mathsf S_N\Ych{N}\). For \(i\leq N-2\) the relation \(\Ych{i}\mathsf S_N=\mathsf S_N\Ych{i+1}\)
follows by descending induction from \(\Ych{i}=\Mt\,\Hinv{i}\,\Ych{i+1}\,\Hinv{i}\) and
\(\Hinv{i}\,\mathsf S_N=\mathsf S_N\,\Hinv{i+1}\). For \(i<j<N\) the operator \(\Ych{i}\) commutes with
\(\Hi{j},\dots,\Hi{N-1}\), and \(\mathsf S_j=\Hi{j}\cdots\Hi{N-1}\,\mathsf S_N\).

(iii) The operator \(x_1x_2\) commutes with \(\Hi{1}\). Hence for \(j\geq2\) the operators \(x_1\,\mathsf S_j\) and
\(\mathsf S_j\,\mathsf S_2\,\Hi{1}\) are both equal to \(\Mt^{-1}\,\Hinv{j-1}\cdots\Hinv{2}\,x_1x_2\,\Hi{1}\), and
\begin{equation}\label{eq:xS}
 x_1\,\mathsf S_j=\mathsf S_j\,\mathsf S_2\,\Hi{1}\qquad(j\geq2).
\end{equation}
We multiply this from the left by \(\Hinv{i-1}\cdots\Hinv{1}\) and use
\(\Hinv{l}\,\mathsf S_j=\mathsf S_j\,\Hinv{l+1}\) for \(l<j-1\).
\end{proof}

\begin{proof}[Proof of Proposition~\ref{prop:dyck}]
\emph{Step 1.} We first prove (i)--(iv) for finitely many particles and \(k\leq N-2\). Here \(\Vk{k}\) is replaced by the space
\(\Inv{N}{k}\) of \eqref{eq:Inv}, \(\zz{i}\) by \(\Ych{i}\), \(\dplus\) by the inclusion
\(\Inv{N}{k}\subset\Inv{N}{k+1}\), and \(\dminus\) by the operator
\[
 \Mt^k\,(\mathsf S_k+\dots+\mathsf S_N)\colon\Inv{N}{k}\to\Inv{N}{k-1}.
\]
The image of this operator is in \(\Inv{N}{k-1}\) as in Step 1 of the proof of Proposition~\ref{prop:dpm}.

(i) is Lemma~\ref{lem:daha}(i), and (ii) holds by the definition of \(\Inv{N}{k}\). The first two relations in (iii)
follow from \(\Hi{i}\,\mathsf S_j=\mathsf S_j\,\Hi{i+1}\) for \(i<j-1\) and from Lemma~\ref{lem:daha}(ii). For the third
one, Lemma~\ref{lem:daha}(iii) gives on \(\Inv{N}{k}\)
\[
 \Mt^{1-2k}\,\dminus^2=\sum_{i\geq k-1}\,\sum_{j\geq k}\mathsf S_i\,\mathsf S_j
 =\Bigl(\sum_{i\geq j\geq k}\mathsf S_i\,\mathsf S_j\Bigr)(1+\Hi{1}),
\]
because the summands with \(i<j\) are \(\mathsf S_j\,\mathsf S_{i+1}\,\Hi{1}\). Since
\((1+\Hi{1})\,\Hi{1}=\Mt\,(1+\Hi{1})\), this proves \(\dminus^2\Hi{1}=\Mt\,\dminus^2\).

For (iv) put \(\mathsf Q_j:=\mathsf S_j+(1-\Mt)\sum_{l>j}\mathsf S_l\). On \(\Inv{N}{k}\)
\[
 \Mt\,\dplus\,\dminus-\dminus\,\dplus=\Mt^{k+1}\,\mathsf S_k,\qquad \Comm=\Mt^k\,\mathsf Q_k.
\]
For \(k\leq j<N\) we have \(\Hi{j}\,\mathsf S_{j+1}=\mathsf S_j\), and
\(\Hi{j}\,\mathsf S_l=\mathsf S_l\,\Hi{j+1}=\Mt\,\mathsf S_l\) on \(\Inv{N}{k}\) for \(l>j+1\). Hence
\(\Hi{j}\,\mathsf Q_j=\Mt\,\mathsf Q_{j+1}\) on \(\Inv{N}{k}\), and
\[
 \Comm=\Mt^N\,\Hinv{k}\cdots\Hinv{N-1}\,\mathsf S_N.
\]
By the proof of Lemma~\ref{lem:daha}(ii), \(\mathsf S_N\Ych{1}=x_N\cyc=\Mq\,\cyc\,x_1\), and
\(\cyc=\Mt^{1-N}\,\Hi{N-1}\cdots\Hi{1}\,\Ych{1}\) by \eqref{eq:Ycyc}. Hence
\(\Comm\,\Ych{1}=\Mq\Mt\,\Hi{k-1}\cdots\Hi{1}\,\Ych{1}\,x_1\). Moreover
\(\Ych{k}\,\mathsf S_k=\Mt^{1-k}\,\Hi{k-1}\cdots\Hi{1}\,\Ych{1}\,x_1\), so
\[
 \Ych{k}\,(\Mt\,\dplus\,\dminus-\dminus\,\dplus)=\Mt^2\,\Hi{k-1}\cdots\Hi{1}\,\Ych{1}\,x_1=q_3\,\Comm\,\Ych{1}.
\]

\emph{Step 2.} Let \(f\in\Vk{k}\) have degree \(d\), and let \(M\) be a weight whose entries are larger than a number
that depends only on \(d\), \(k\) and \(m\). Let \(N\), \(\theta\) and \(w'\) be as in Theorem~\ref{thm:stable}. Then
\begin{equation}\label{eq:limitk}
 \begin{gathered}
 \lift{f}{M}=\lift{(\dplus f)}{M},\qquad
 \Mt^k\,(\mathsf S_k+\dots+\mathsf S_N)\,\lift{f}{M}=\lift{(\dminus f)}{M}\quad(k\geq1),\\
 \Ych{i}\,\lift{f}{M}=\lift{(\zz{i,\theta}f)}{M}\quad(1\leq i\leq k)
 \end{gathered}
\end{equation}
with operators \(\zz{i,\theta}\) on \(\Vk{k}\) that are polynomials in \(\theta\) and satisfy \(\zz{i,0}=\zz{i}\).
Moreover \(\Hi{i}\,\lift{f}{M}=\lift{(\Hi{i}f)}{M}\) for \(i<k\) by the definition of \(\lift{f}{M}\).
In the proof of each equation we fix the colors and the powers of \(x\) in the factors on which the operators do not
act, as in the proof of Theorem~\ref{thm:RLL}(i). The first equation is Proposition~\ref{prop:dpm} for the factors
\(k+1,\dots,N\). The second one is Proposition~\ref{prop:dpm} for the factors \(k,\dots,N\), because
\(x_k\,\Hi{k-1}\cdots\Hi{1}=\Mt^{k-1}\,\Hinv{k-1}\cdots\Hinv{1}\,x_1\). For the third one let
\(\gamma_2,\dots,\gamma_k\) be the colors of the factors \(2,\dots,k\). By Theorem~\ref{thm:stable}(ii) for the factors
\(1,k+1,\dots,N\) and the weight \(M-\unitw{\gamma_2}-\dots-\unitw{\gamma_k}\), the equation holds for \(i=1\) and
\[
 \zz{1,\theta}=\Rij{12}\cdots\Rij{1k}\,\bigl(\Alim\,\Dilw{\bar w,\bar\theta}\bigr)^{(1)},\qquad
 \bar w_\beta=\ww{\beta}\,\Mt^{-\#\{j\,:\,\gamma_j>\beta\}},\quad
 \bar\theta_\beta=\theta_\beta\,\Mt^{-\#\{j\,:\,\gamma_j=\beta\}}.
\]
For \(\theta=0\) this is \(\zz{1}\). Put \(\zz{i+1,\theta}:=\Mt^{-1}\Hi{i}\,\zz{i,\theta}\,\Hi{i}\).

By Lemma~\ref{lem:lift}(ii), Step 1 proves the relations (i)--(iv) for the operators \(\zz{i,\theta}\) with
\(\theta_\beta=\Mt^{M_\beta}\). On the elements of degree \(d\) both sides of each relation are polynomials in \(\theta\). So
the relations hold for all \(\theta\), and in particular for \(\theta=0\).

\emph{Step 3.} It remains to prove (v). By (iv), \(\Comm=\Mq\Mt\,\Hi{k-1}\cdots\Hi{1}\,\zz{1}\,x_1\,\zz{1}^{-1}\) on
\(\Vk{k}\). By the definition of \(\dplus\) and by (ii) the operators \(x_1\), \(\zz{1}\) and \(\Hi{i}\) with \(i<k\)
commute with \(\dplus\), so \(\Comm\,\dplus=\Hi{k}\,\dplus\,\Comm\). For the second relation, \eqref{eq:xS} and Step 2 give
\(x_1\,\dminus=\dminus\,\Hinv{1}\,x_1\,\Hi{1}\) on \(\Vk{k}\) with \(k\geq2\). With (iii) and
\(\Hi{1}\zz{1}=\Mt\,\zz{2}\Hinv{1}\),
\[
 \begin{aligned}
 \Comm\,\dminus\,\Hi{1}\,\zz{1}&=\Mt\,\Comm\,\zz{1}\,\dminus\,\Hinv{1}
  =\Mq\Mt^2\,\Hi{k-2}\cdots\Hi{1}\,\zz{1}\,x_1\,\dminus\,\Hinv{1}\\
 &=\Mq\Mt^2\,\Hi{k-2}\cdots\Hi{1}\,\dminus\,\zz{2}\,\Hinv{1}\,x_1
  =\Mq\Mt\,\dminus\,\Hi{k-1}\cdots\Hi{1}\,\zz{1}\,x_1=\dminus\,\Comm\,\zz{1}.\qedhere
 \end{aligned}
\]
\end{proof}

\begin{remark}\label{rem:bw}
We compare the operators of this section with \cite{BW}. The elements \(T_i\), \(X_i\)
and \(\pi\) of the positive double affine Hecke algebra there, with \((\Mt,\Mq^{-1})\) in place of \((q,t)\), act on
\(\Aux^{\otimes N}\) by \(\Mt\,\Hinv{N-i}\), \(x_{N+1-i}\) and \(\cyc\). The map \(F\mapsto\mathsf S_N^k\,F\) on
\(\Inv{N}{k}\) transforms the operators \(\Mt\,\Hinv{k-i}\), \(\Ych{k+1-i}\), \(\dplus\) and \(\dminus\) into the
operators \(T_i\), \(z_i\), \(\Mt^{-k}d_+\) and \(\Mt^k(\Mt-1)^{-1}d_-\) there. The maps between the spaces for different \(N\)
are here the operators \(\sel{\gamma}\) of Section~\ref{sec:Rproduct}. They are not compatible in
the sense of \cite[Definition~3.8]{BW}. The definition requires that the last variable \(X_N\), which is \(x_1\) in our
notation, is mapped to \(0\), and \(\sel{\gamma}\) maps \(x_N\) to \(0\).
\end{remark}

\subsection{A family of commuting operators}\label{sec:cartan}

The eigenvalues of \(\zz{1},\dots,\zz{k}\) on a joint eigenvector will be the contents of boxes \(b_1,\dots,b_k\). They do not determine
the \(m\)-tuple \(\bl\) to which these boxes are added, and on \(\Vk{0}\) there are no operators \(\zz{i}\). We therefore define further
commuting operators whose eigenvalues determine \(\bl\). Let \(\eta\) be a formal variable.
For \(k=0\) the operators are the coefficients of the series \eqref{eq:Zm},
and we prove that they commute as in Section~\ref{sec:eigenvectors}.

Let \(\Orig\colon\Vk{k+1}\to\Vk{k}\) be the operator that maps
\(f\,\ub{\beta_1}\otimes\cdots\otimes\ub{\beta_{k+1}}\) to
\(\iv{\beta_{k+1}=1}\,f|_{x_{k+1}=0}\,\ub{\beta_1}\otimes\cdots\otimes\ub{\beta_k}\).
For \(k\geq0\) define a power series in \(\eta\) with operators on \(\Vk{k}\) as coefficients, and a function
\(\hfun\), by
\begin{equation}\label{eq:cartan}
 \Cartan{k}:=\Orig\,(1-\eta\,\zz{k+1})^{-1}\,\dplus\,\prod_{i=1}^k\frac{1-\eta\Mt\,\zz{i}}{1-\eta\,\zz{i}},\qquad
 \hfun(y):=\frac{(1-y)(1-q_3y)}{(1-\Mt y)(1-\Mq^{-1}y)}.
\end{equation}
The function \(\hfun\) describes how the eigenvalues of \(\Cartan{k}\) change when a box is added, see \eqref{eq:chif}. Part (ii) of
the next lemma is needed for the computation of these eigenvalues in Section~\ref{sec:joint}.

\begin{lemma}\label{lem:cartan}
\begin{enumerate}
\item[(i)] The coefficients of \(\Cartan{k}\) commute with each other, with \(\zz{1},\dots,\zz{k}\) and with
\(\Hi{1},\dots,\Hi{k-1}\).
\item[(ii)] On \(\Vk{k}\) we have \(\Cartan{k+1}\,\dplus=\dplus\,\Cartan{k}\), and
\(\Cartan{k-1}\,\dminus=\dminus\,\Cartan{k}\,\hfun(\eta\,\zz{1})\) for \(k\geq1\).
\end{enumerate}
\end{lemma}

\begin{proof}
\emph{Step 1.} We state the relations of \(\Orig\). By \eqref{eq:R} the vectors \(\RR F\) and \(F\) have the same coefficient of
\(\ub{1}\) in the second factor at \(x_2=0\), for all \(F\in\Aux\otimes\Aux\). Hence \(\Orig\,\Rij{ij}=\Orig\) on \(\Vk{j}\) for
\(i<j\). On \(\Vk{k+1}\)
\begin{equation}\label{eq:origk}
 \Orig\,\zz{i}=\zz{i}\,\Orig\quad(1\leq i\leq k),\qquad
 \Orig\,\Hi{i}=\Hi{i}\,\Orig\quad(1\leq i<k),\qquad
 \dplus\,\Orig=\Orig\,\Fi{k+1}\,\dplus .
\end{equation}
For \(\zz{1}\) this follows from \(\Orig\,\Rij{1,k+1}=\Orig\) and \(\Orig\,\Kf{1,k+1}=\Orig\), because no color is smaller than \(1\),
and for the other \(\zz{i}\) from \eqref{eq:zz}. The last equation holds because \(\dplus\) acts on \(\La^{\otimes m}\) and adds the last
factor. By Proposition~\ref{prop:dpm}(ii) we have \(\Orig\,\dplus=1\) on \(\Vk{k}\).

On \(\Vk{k+2}\) we have \(\Orig^2\,\Rij{k+1,k+2}\,\Fi{k+1}=\Orig^2\,\Fi{k+1}=\Orig^2\), and
\(\Rij{k+1,k+2}\,\Fi{k+1}=\Mt\,\Hinv{k+1}\) by Proposition~\ref{prop:hecke}(ii), so \(\Orig^2\,\Hi{k+1}=\Mt\,\Orig^2\). By
\eqref{eq:zz} and Propositions~\ref{prop:hecke}(i) and~\ref{prop:dyck}(i), (ii), Lemma~\ref{lem:symmetric} applies on \(\Vk{k+2}\) to
\(T=\Hi{k+1}\), \(y=\zz{k+1}\), \(y'=\zz{k+2}\), \(\phi=\dplus^2\) and \(\omega=\Orig^2\).

\emph{Step 2.} We prove (i). By \eqref{eq:origk} and Proposition~\ref{prop:dyck}(i), (ii) the operators \(\Orig\,\zz{k+1}^n\,\dplus\),
\(n\geq0\), on \(\Vk{k}\) commute with \(\zz{1},\dots,\zz{k}\) and with \(\Hi{1},\dots,\Hi{k-1}\). As in the proof of
Lemma~\ref{lem:symmetric}(ii), \(\Hi{i}\) commutes with \(\zz{i}+\zz{i+1}\) and with \(\zz{i}\zz{i+1}\), and by
Proposition~\ref{prop:dyck}(i) it commutes with the other \(\zz{j}\). The product over \(i\) in \eqref{eq:cartan} is symmetric in
\(\zz{1},\dots,\zz{k}\), so it commutes with \(\Hi{1},\dots,\Hi{k-1}\). For \(i,j\geq0\)
\[
 \Orig\,\zz{k+1}^i\,\dplus\cdot\Orig\,\zz{k+1}^j\,\dplus
 =\Orig\,\zz{k+1}^i\,\Orig\,\Rij{k+1,k+2}\,\Fi{k+1}\,\dplus\,\zz{k+1}^j\,\dplus
 =\Mt\,\Orig^2\,\zz{k+1}^i\,\Hinv{k+1}\,\zz{k+1}^j\,\dplus^2 ,
\]
and by Lemma~\ref{lem:symmetric}(i) the right side does not change if \(i\) and \(j\) are exchanged. Hence the coefficients of
\(\Cartan{k}\) commute with each other.

\emph{Step 3.} We prove (ii). In the same way Lemma~\ref{lem:symmetric}(ii) gives
\[
 \dplus\,\Orig\,(1-\eta\,\zz{k+1})^{-1}\,\dplus
 =\Mt\,\Orig\,\Hinv{k+1}\,(1-\eta\,\zz{k+1})^{-1}\,\dplus^2
 =\Orig\,(1-\eta\,\zz{k+2})^{-1}\,\frac{1-\eta\Mt\,\zz{k+1}}{1-\eta\,\zz{k+1}}\,\dplus^2 .
\]
Since \(\dplus\) commutes with \(\zz{1},\dots,\zz{k+1}\), this proves the first equation.

For the second equation let \(k\geq1\). We first show that \(\Orig\,\dminus=\Mt\,\dminus\,\Orig\) on \(\Vk{k+1}\). Let
\(\Orig'\colon\Vk{k+1}\to\Vk{k}\) be the operator that maps a vector to the coefficient of \(\ub{1}\) in the \(k\)-th factor at \(x_k=0\).
By Step 1 and \(\Hi{k}=\Mt\,\Fi{k}\,\Rij{k,k+1}^{-1}\) we have \(\Orig'\,\Hi{k}=\Mt\,\Orig\). The operator \(\dminus^{(k+1)}\) removes the last
factor and does not act on the \(k\)-th factor, so \(\Orig\,\dminus^{(k+1)}=\dminus^{(k)}\,\Orig'\). With \eqref{eq:dminusk} and
\eqref{eq:origk}
\[
 \Orig\,\dminus=\dminus^{(k)}\,\Orig'\,\Hi{k}\,\Hi{k-1}\cdots\Hi{1}=\Mt\,\dminus^{(k)}\,\Hi{k-1}\cdots\Hi{1}\,\Orig=\Mt\,\dminus\,\Orig .
\]
Put \(B:=\Mt\,\dplus\,\dminus-\dminus\,\dplus\) on \(\Vk{k}\). Then \(\Orig B=\Mt\,\dminus-\Mt\,\dminus=0\) because \(\Orig\,\dplus=1\), and
\(\zz{k}B=q_3\,\Comm\,\zz{1}\) by Proposition~\ref{prop:dyck}(iv). Since \(\Mt\Mq^{-1}=q_3\),
\[
 \Mt\,\dplus\,\dminus\,(1-\Mq^{-1}\eta\,\zz{1})-\dminus\,\dplus\,(1-q_3\eta\,\zz{1})=B-\eta q_3\,\Comm\,\zz{1}=(1-\eta\,\zz{k})\,B .
\]
We multiply this from the left by \(\Orig\,(1-\eta\,\zz{k})^{-1}\). On \(\Vk{k+1}\) we have \(\zz{k}\,\dminus=\dminus\,\zz{k+1}\) by
Proposition~\ref{prop:dyck}(iii) and \(\Orig\,\dminus=\Mt\,\dminus\,\Orig\). Hence
\[
 \Mt\,\Orig\,(1-\eta\,\zz{k})^{-1}\,\dplus\,\dminus\,(1-\Mq^{-1}\eta\,\zz{1})
 =\Mt\,\dminus\,\Orig\,(1-\eta\,\zz{k+1})^{-1}\,\dplus\,(1-q_3\eta\,\zz{1}) .
\]
We multiply this from the right by \(\Mt^{-1}(1-\Mq^{-1}\eta\,\zz{1})^{-1}\prod_{i=2}^k(1-\eta\Mt\,\zz{i})(1-\eta\,\zz{i})^{-1}\). On
\(\Vk{k}\) we have \(\dminus\,\zz{i+1}=\zz{i}\,\dminus\) for \(1\leq i<k\) by Proposition~\ref{prop:dyck}(iii). By \eqref{eq:cartan} the
result is the second equation.
\end{proof}

\subsection{Joint eigenvectors}\label{sec:joint}

For an \(m\)-tuple \(\bl\) of partitions let \(|\bl|\) be the number of its boxes, and let \(\Add{\bl}\) and
\(\Rem{\bl}\) be the sets of its addable and removable corners. For \(b\in\Add{\bl}\) let \(\bl+b\) be the \(m\)-tuple
\(\bl\) with the additional box \(b\). For \(b=\bx{i}{j}{\alpha}\) put \(\bplus{b}:=\bx{i+1}{j+1}{\alpha}\), so that
\(\ceig{\bplus{b}}=q_3\,\ceig{b}\), and let \(\Remp{\bl}:=\{\bplus{r}\mid r\in\Rem{\bl}\}\) be the set of the outer corners of
\(\bl\). A good chain of length \(k\) \cite[Definition~3.17]{GoGS} is a sequence
\((\bl;b_1,\dots,b_k)\) such that \(b_i\) is an addable corner of \(\bl+b_1+\dots+b_{i-1}\) for \(1\leq i\leq k\), and no
two of the boxes \(b_1,\dots,b_k\) are in the same row of the same color. The condition in \cite{GoGS} is that no two of the
boxes are neighbors in a row. It is equivalent, because all boxes between two boxes \(b_i\) and \(b_j\) in the same row are also
boxes of the chain. Put \(\ceig{i}:=\ceig{b_i}\) and
\begin{equation}\label{eq:chif}
 \chif{\bl}:=\frac{\prod_{r\in\Remp{\bl}}(1-\eta\,\ceig{r})}{\prod_{b\in\Add{\bl}}(1-\eta\,\ceig{b})}
 =\prod_{\alpha=1}^m\frac1{1-\eta\ww{\alpha}}\prod_{b\in\bl}\hfun(\eta\,\ceig{b}).
\end{equation}
The second equation follows by cancellation, because \(\Mt\ceig{b}\), \(\Mq^{-1}\ceig{b}\) and \(q_3\ceig{b}\) are the
contents of the box below \(b\), of the box to the right of \(b\) and of \(\bplus{b}\).

The formulas of the next proposition are those of the calibrated modules of \cite[Definition~3.20]{GoGS}, with \((\Mt,\Mq^{-1})\) in
place of \((q,t)\), with the generators acting as in Theorem~\ref{thm:dyck}(i), and with the chains in the opposite order.

\begin{proposition}\label{prop:joint}
The spaces \(\Vk{k}\), \(k\geq0\), have bases of vectors \(\Ie{\bl}{b_1,\dots,b_k}\), indexed by the good chains of
length \(k\), with the following properties. The degree of \(\Ie{\bl}{b_1,\dots,b_k}\) is \(|\bl|\). For \(k=0\) we write
\(I(\bl)\), and \(I(\varnothing)=1\).
\begin{enumerate}
\item[(i)] The vector \(\Ie{\bl}{b_1,\dots,b_k}\) is an eigenvector of \(\zz{i}\) with the eigenvalue \(\ceig{i}\) for
\(1\leq i\leq k\), and of \(\Cartan{k}\) with the eigenvalue \(\chif{\bl}\).
\item[(ii)] For \(k\geq1\), \(\dminus\,\Ie{\bl}{b_1,\dots,b_k}=\Ie{\bl+b_1}{b_2,\dots,b_k}\).
\item[(iii)] For \(1\leq i<k\),
\[
 \Hi{i}\,\Ie{\bl}{b_1,\dots,b_k}=\frac{(1-\Mt)\,\ceig{i+1}}{\ceig{i}-\ceig{i+1}}\,\Ie{\bl}{b_1,\dots,b_k}
 +\frac{\Mt\ceig{i}-\ceig{i+1}}{\ceig{i}-\ceig{i+1}}\,\Ie{\bl}{\dots,b_{i+1},b_i,\dots}.
\]
If \(b_i\) and \(b_{i+1}\) cannot be exchanged in the good chain, then \(\ceig{i+1}=\Mt\ceig{i}\) and the last term is
absent.
\item[(iv)] With \(\bmu:=\bl+b_1+\dots+b_k\),
\[
 \dplus\,\Ie{\bl}{b_1,\dots,b_k}=\Mt^k\sum_{b_{k+1}}\cadd{\bmu}{b_{k+1}}\,
 \prod_{i=1}^k\frac{\ceig{k+1}-\Mq^{-1}\ceig{i}}{\ceig{k+1}-q_3\ceig{i}}\;\Ie{\bl}{b_1,\dots,b_{k+1}},
\]
where the sum is over the boxes \(b_{k+1}\) for which \((\bl;b_1,\dots,b_{k+1})\) is a good chain. The numbers
\(\cadd{\bmu}{b}\in\K\), \(b\in\Add{\bmu}\), are not zero.
\end{enumerate}
\end{proposition}

\begin{proof}
A joint eigenvector for a good chain \((\bl;b_1,\dots,b_k)\) is a non-zero vector in \(\Vk{k}\) of degree \(|\bl|\) with
the eigenvalues in (i). The contents \(\ceig{i}\) determine the boxes \(b_i\). For \(r\in\Rem{\bl}\) the box below \(r\) is
not in \(\bl\), so \(\bplus{r}\) is not an addable corner, and the poles of \(\chif{\bl}\) determine
\(\Add{\bl}\) and hence \(\bl\). So the joint eigenvectors for different good chains are linearly independent.

\emph{Step 1.} The vector \(1\in\Vk{0}\) is an eigenvector of \(\Cartan{0}\) with the eigenvalue \(\chif{\varnothing}\). By
Proposition~\ref{prop:dpm}, \(\dplus1=\ubs{m}\) with \(\ubs{\beta}=\ub{1}+\dots+\ub{\beta}\). Put
\(y_\beta:=(1-\eta\,\Laxt{m})^{-1}\,\ubs{\beta}\) and \(y_0:=0\). By \eqref{eq:degreezero},
\((1-\eta\Laxt{m})^{-1}\ub{\beta}=\ub{\beta}+\eta\ww{\beta}\,y_\beta\), so
\((1-\eta\ww{\beta})\,y_\beta=y_{\beta-1}+\ub{\beta}\). Hence
\(\Cartan{0}\,1=\Orig\,y_m=\prod_\beta(1-\eta\ww{\beta})^{-1}\).

\emph{Step 2.} Suppose that, for some \(n\geq0\) and \(k\geq1\), the elements of degree \(n\) in \(\Vk{k-1}\) have a basis
of joint eigenvectors indexed by the good chains of length \(k-1\) with \(|\bl|=n\). We prove the same statement for
\(\Vk{k}\). Let \(v\) be the joint eigenvector for \((\bl;b_1,\dots,b_{k-1})\). We show that the poles in \(\eta\) of the following vector are the points \(\ceig{b_k}^{-1}\) for the good chains
\((\bl;b_1,\dots,b_k)\). By \eqref{eq:cartan}
\begin{equation}\label{eq:poles}
 \Orig\,(1-\eta\,\zz{k})^{-1}\,\dplus\,v
 =\chif{\bl}\prod_{i=1}^{k-1}\frac{1-\eta\,\ceig{i}}{1-\eta\Mt\,\ceig{i}}\;v
 =\frac{\prod_{r\in\Remp{\bl}}(1-\eta\,\ceig{r})}{\prod_{a\in\Add{\bl}}(1-\eta\,\Mt^{s_a}\ceig{a})}\;v,
\end{equation}
where \(s_a\) is the number of the boxes \(b_i\) in the column and color of \(a\). Indeed no two of the boxes \(b_i\) are
in the same row of the same color, so every \(b_i\) is the first box after the end of its row of \(\bl\), and this row can be
empty. Hence a column that contains boxes \(b_i\) has an addable corner \(a\) of \(\bl\), and these boxes are the \(s_a\) boxes
in this column from \(a\) downwards. Let \(g_a\) be the
number of the rows of \(\bl\) that have the same color and the same length as the row of \(a\), so that \(s_a\leq g_a\). If
this length is \(0\), then \(g_a=\infty\). Otherwise the last of these rows ends in a removable
corner. The corresponding outer corner has the content \(\Mt^{g_a}\ceig{a}\), and every outer corner is obtained in this way. Hence the
factor for \(a\) cancels if and only if \(s_a=g_a\). The poles of \eqref{eq:poles} are therefore simple, and they are the
points \(\ceig{b_k}^{-1}\) for the boxes \(b_k\) such that \((\bl;b_1,\dots,b_k)\) is a good chain. At each of these poles
\(1-\eta\,\zz{k}\) is not invertible on the finite-dimensional space \(\K[\zz{k}]\,\dplus v\). So this space contains an
eigenvector of \(\zz{k}\) with the eigenvalue \(\ceig{b_k}\), and by Proposition~\ref{prop:dyck}(i), (ii) and
Lemma~\ref{lem:cartan} it is a joint eigenvector for \((\bl;b_1,\dots,b_k)\).

It remains to count. Let \(\kappa_i\) be the column and \(\alpha_i\) the color of \(b_i\), and let \(\bl'\) be the
\(m\)-tuple of partitions that consists of the rows of \(\bl\) in which there is no box \(b_i\). The rows of the same length
and color receive their boxes from the top to the bottom. Hence
\((\bl;b_1,\dots,b_k)\mapsto(\kappa_1,\alpha_1,\dots,\kappa_k,\alpha_k;\bl')\) is a bijection from the good chains of length
\(k\) with \(|\bl|=n\) to an index set of a basis of the elements of degree \(n\) in \(\Vk{k}\), which are the products of
\(x_1^{\kappa_1}\cdots x_k^{\kappa_k}\,\ub{\alpha_1}\otimes\cdots\otimes\ub{\alpha_k}\) with the elements of a basis of
\(\La^{\otimes m}\) indexed by \(\bl'\).

\emph{Step 3.} Let \(v\in\Vk{k}\), \(k\geq1\), be a joint eigenvector for \((\bl;b_1,\dots,b_k)\), and suppose that the
statement of Step 2 holds for \(\Vk{k+1}\) and \(n=|\bl|\). Then \(\dminus v\) is a joint eigenvector for
\((\bl+b_1;b_2,\dots,b_k)\). By Proposition~\ref{prop:dyck}(iii) and Lemma~\ref{lem:cartan}(ii) it has the right
eigenvalues, because \(\chif{\bl+b_1}=\chif{\bl}\,\hfun(\eta\,\ceig{1})\). We show that it is not zero. If \(\dminus v=0\),
then \(\Comm v=-\dminus\dplus v\), and Proposition~\ref{prop:dyck}(iv) gives
\[
 \ceig{1}\,\Comm v=\Mq\Mt\,\Hi{k-1}\cdots\Hi{1}\,\zz{1}\,x_1v\neq0,\qquad
 \zz{k}\,\Comm v=q_3\,\ceig{1}\,\Comm v.
\]
The vector \(\dplus v\) is a sum of joint eigenvectors for good chains \((\bl;b_1,\dots,b_{k+1})\), and
\(\zz{k}\dminus=\dminus\zz{k+1}\). So \(\Comm v\) is a sum of eigenvectors of \(\zz{k}\) with the eigenvalues
\(\ceig{k+1}\), and there is such a chain with \(\ceig{k+1}=q_3\ceig{1}\), that is, \(b_{k+1}=\bplus{b_1}\). Then the box to
the right of \(b_1\) is in \(\bl+b_1+\dots+b_k\). It is not in \(\bl\), so it is one of the boxes \(b_2,\dots,b_k\), and
\((\bl;b_1,\dots,b_k)\) is not a good chain. This is a contradiction.

\emph{Step 4.} By Step 1 the elements of degree \(0\) in \(\Vk{0}\) have a basis as in Step 2. If this is true for the
elements of degree \(n\) in \(\Vk{0}\), then by Step 2 it is true for the elements of degree \(n\) in all \(\Vk{k}\). For an
\(m\)-tuple \(\bmu\) with \(n+1\) boxes choose \(b\in\Rem{\bmu}\), and apply Step 3 to the good chain \((\bmu-b;b)\). This gives
a joint eigenvector in \(\Vk{0}\) for every such \(\bmu\), and their number is the dimension of the space of the elements of
degree \(n+1\) in \(\La^{\otimes m}\). By induction all \(\Vk{k}\) have bases of joint eigenvectors indexed by the good
chains. Choose joint eigenvectors \(I(\bmu)\) in \(\Vk{0}\), with \(I(\varnothing)=1\), and normalize the others by
\(\dminus^k\,\Ie{\bl}{b_1,\dots,b_k}=I(\bl+b_1+\dots+b_k)\). Then (i) and (ii) hold.

\emph{Step 5.} We prove (iii). The operator \(\Hi{i}\) commutes with \(\Cartan{k}\), with \(\zz{j}\) for \(j\neq i,i+1\), with
\(\zz{i}+\zz{i+1}\) and with \(\zz{i}\zz{i+1}\). So \(\Hi{i}\,\Ie{\bl}{b_1,\dots,b_k}\) is a combination of the two vectors in
(iii). The relation
\(\zz{i+1}\,(\Hi{i}+1-\Mt)=\Hi{i}\,\zz{i}\) determines the coefficient of the first one. The sum of the coefficients is \(\Mt\),
because \(\dminus^{i+1}\,\Hi{i}=\Mt\,\dminus^{i+1}\) by Proposition~\ref{prop:dyck}(iii). If \(b_i\) and \(b_{i+1}\) cannot be
exchanged, then \(b_{i+1}\) is the box below \(b_i\).

\emph{Step 6.} We prove (iv). By Step 2, \(\dplus\,I(\bmu)\) is a combination of the vectors \(\Ie{\bmu}{b}\) with
\(b\in\Add{\bmu}\), and the coefficients \(\cadd{\bmu}{b}\) are not zero because of the poles of \eqref{eq:poles}. This is
(iv) for \(k=0\). For \(k\geq1\) let \(a_b\) be the coefficient of \(\Ie{\bl}{b_1,\dots,b_k,b}\) in
\(\dplus\,\Ie{\bl}{b_1,\dots,b_k}\), and let \(a'_b\) be the coefficient of \(\Ie{\bl+b_1}{b_2,\dots,b_k,b}\) in
\(\dplus\,\Ie{\bl+b_1}{b_2,\dots,b_k}\). We apply the second relation of Proposition~\ref{prop:dyck}(iv) to
\(\Ie{\bl}{b_1,\dots,b_k}\) and compare the coefficients of \(\Ie{\bl+b_1}{b_2,\dots,b_k,b}\). This gives
\[
 \ceig{b}\,(\Mt\,a'_b-a_b)=q_3\ceig{1}\,(a'_b-a_b),\qquad\text{so}\qquad
 a_b=\Mt\,\frac{\ceig{b}-\Mq^{-1}\ceig{1}}{\ceig{b}-q_3\ceig{1}}\,a'_b,
\]
with \(a_b=0\) if \((\bl;b_1,\dots,b_k,b)\) is not a good chain. Here \(\ceig{b}\neq q_3\ceig{1}\), because the box
\(\bplus{b_1}\) is excluded by the argument at the end of Step 3. The \(m\)-tuple \(\bmu\) is the same for both chains, so (iv)
follows by induction on \(k\).
\end{proof}

By (i), (ii) and (iv) the vector \(1\in\Vk{0}\) generates the sum of all \(\Vk{k}\) under the operators \(\zz{i}\),
\(\dplus\) and \(\dminus\), because the contents \(\ceig{k+1}\) in (iv) are pairwise different and the coefficients there are
not zero.
As a module over the double Dyck path algebra, this sum is the calibrated module of \cite[Definition~3.20]{GoGS} for the partially
ordered set of the \(m\)-tuples of partitions, with the contents of the boxes as weights and the numbers \(\cadd{\bmu}{b}\) as edge
functions. By \cite[Lemma~3.24 and Corollary~3.27]{GoGS} the modules for different edge functions are isomorphic.

\begin{example}\label{ex:joint}
We continue Examples~\ref{ex:RLL} and~\ref{ex:entries} at level two and consider the elements of degree \(0\) in
\(\Vk{2}\). In the basis \(\ub{1}\otimes\ub{1}\), \(\ub{1}\otimes\ub{2}\), \(\ub{2}\otimes\ub{1}\),
\(\ub{2}\otimes\ub{2}\),
\[
 \zz{1}=\begin{pmatrix}\ww{1}&0&\ww{2}&0\\0&\ww{1}&(1-\Mt)\ww{2}&\Mt\ww{2}\\0&0&\ww{2}&0\\0&0&0&\ww{2}\end{pmatrix},
 \qquad
 \zz{2}=\begin{pmatrix}\Mt\ww{1}&\ww{2}&(\Mt-1)\ww{2}&0\\0&\ww{2}&(\Mt-1)\ww{2}&0\\0&0&\ww{1}&\Mt\ww{2}\\
 0&0&0&\Mt\ww{2}\end{pmatrix}.
\]
There are four good chains of length two that begin with the empty pair. For a suitable normalization the joint
eigenvectors are
\[
 \begin{aligned}
 \Ie{\varnothing}{\bx{0}{0}{1},\bx{1}{0}{1}}&=\ub{1}\otimes\ub{1},\\
 \Ie{\varnothing}{\bx{0}{0}{1},\bx{0}{0}{2}}&=\frac{\Mt\ww{1}-\ww{2}}{\ww{1}-\ww{2}}\,\ub{1}\otimes\ub{2}
  -\frac{\ww{2}}{\ww{1}-\ww{2}}\,\ub{1}\otimes\ub{1},\\
 \Ie{\varnothing}{\bx{0}{0}{2},\bx{0}{0}{1}}&=\ub{2}\otimes\ub{1}
  -\frac{(1-\Mt)\,\ww{2}}{\ww{1}-\ww{2}}\,\ub{1}\otimes\ub{2}-\frac{\ww{2}}{\ww{1}-\ww{2}}\,\ub{1}\otimes\ub{1},\\
 \Ie{\varnothing}{\bx{0}{0}{2},\bx{1}{0}{2}}&=\ub{2}\otimes\ub{2}
  +\frac{\Mt\ww{2}}{\Mt\ww{2}-\ww{1}}\,(\ub{1}\otimes\ub{2}+\ub{2}\otimes\ub{1})
  +\frac{\Mt\ww{2}^2}{(\ww{2}-\ww{1})(\Mt\ww{2}-\ww{1})}\,\ub{1}\otimes\ub{1}.
 \end{aligned}
\]
The eigenvalues of \((\zz{1},\zz{2})\) are, in this order, \((\ww{1},\Mt\ww{1})\), \((\ww{1},\ww{2})\),
\((\ww{2},\ww{1})\) and \((\ww{2},\Mt\ww{2})\). With \(a=\pX{1}{1}\) and \(b=\pX{1}{2}\) as in
Example~\ref{ex:entries}, the operator \(\dminus=\dminus^{(2)}\,\Hi{1}\) is
\[
 \begin{aligned}
 \dminus(\ub{1}\otimes\ub{1})&=\Mt^2a\,\ub{1},&\dminus(\ub{2}\otimes\ub{1})&=\Mt^2b\,\ub{1}+\Mt(\Mt-1)\,a\,\ub{2},\\
 \dminus(\ub{1}\otimes\ub{2})&=\Mt a\,\ub{2},&\dminus(\ub{2}\otimes\ub{2})&=\Mt^2b\,\ub{2}.
 \end{aligned}
\]
It maps the second joint eigenvector to
\[
 \frac{\Mt\,(\Mt\ww{1}-\ww{2})}{\ww{1}-\ww{2}}\Bigl(a\,\ub{2}-\frac{\Mt\ww{2}}{\Mt\ww{1}-\ww{2}}\,a\,\ub{1}\Bigr),
\]
a multiple of the eigenvector of \(\Laxt{2}\) for the pair \(((1),\varnothing)\) and the eigenvalue \(\ww{2}\) in
Example~\ref{ex:entries}.
\end{example}

\begin{remark}\label{rem:secondaction}
The commutation of the operators \(\Orig\,\zz{1}^{n+1}\,\dplus\), \(n\geq0\), on \(\Vk{0}\) is also a consequence of theorems on the Dyck
path algebra \cite[Definition~5.1]{CM}. By \cite[Theorem~7.15]{GoGS} its elements \(d_-(d_+d_--d_-d_+)^nd_+\) at the vertex \(0\)
commute on the polynomial representation of Carlsson and Mellit. By \cite[Theorem~5.2]{CM} an element that begins at the vertex \(0\)
is determined by its action on \(1\) in this representation. So these elements commute in the algebra and in all its modules. We show
that the algebra has a second action on \(\bigoplus_{k\geq0}\Vk{k}\), in which they act on \(\Vk{0}\) by
\((1-\Mt)^n\,\Orig\,\zz{1}^{n+1}\,\dplus\).

On \(\Vk{k}\) put
\(\mathcal E_j:=\Hi{j-1}\cdots\Hi{1}\,\zz{1}\) for \(1\leq j\leq k\), and \(\dminus':=\Orig\,\mathcal E_k\) for \(k\geq1\). By
\eqref{eq:origk} and Step 1 of the proof of Lemma~\ref{lem:cartan},
\(\dplus\,\Orig=\Mt\,\Orig\,\Hinv{k}\,\dplus\) on \(\Vk{k}\), and \(\Orig\,\dplus=1\). So on
\(\Vk{k}\), by Propositions~\ref{prop:hecke}(i) and~\ref{prop:dyck}(ii),
\[
 \dplus\,\dminus'-\dminus'\,\dplus=\Orig\,(\Mt\,\Hinv{k}-\Hi{k})\,\mathcal E_k\,\dplus=(1-\Mt)\,\Orig\,\mathcal E_k\,\dplus
 =(1-\Mt)\,\mathcal E_k .
\]
Since \(\zz{1}\) commutes with \(\Hi{2},\dots,\Hi{k-1}\) and with \(\Hi{1}\,\zz{1}\,\Hi{1}\), the braid relations give
\(\mathcal E_k\,\Hi{i+1}=\Hi{i}\,\mathcal E_k\) for \(1\leq i\leq k-2\) and
\(\mathcal E_{k-1}\,\mathcal E_k\,\Hi{1}=\mathcal E_k^2\) for \(k\geq2\). With \eqref{eq:origk} and
\(\Orig^2\,\Hi{k-1}=\Mt\,\Orig^2\) it follows that
\[
 \dminus'\,\Hi{i+1}=\Hi{i}\,\dminus',\qquad (\dminus')^2\,\Hi{1}=\Mt\,(\dminus')^2,\qquad
 \mathcal E_{k+1}\,\dplus=\Hi{k}\,\dplus\,\mathcal E_k,\qquad \mathcal E_{k-1}\,\dminus'\,\Hi{1}=\dminus'\,\mathcal E_k .
\]
So the relations in Proposition~\ref{prop:dyck}(ii), (iii) and (v) that do not contain an operator \(\zz{i}\) also hold for \(\dminus'\) and
\((1-\Mt)\,\mathcal E_k\) in place of \(\dminus\) and \(\Comm\). Together with the relations of \(\Hi{1},\dots,\Hi{k-1}\) in
Proposition~\ref{prop:hecke}(i) these are the relations \cite[Definition~5.1]{CM} for \(q=\Mt\), where \(T_i\) acts on \(\Vk{k}\) by
\(\Mt\,\Hinv{k-i}\). On \(\Vk{1}\) we have \(\mathcal E_1=\zz{1}\) and \(\dminus'=\Orig\,\zz{1}\), which gives the operators above.
\end{remark}

\subsection{Leading terms}\label{sec:leading}

We prove Theorem~\ref{thm:eigenm}. Proposition~\ref{prop:joint} gives joint eigenvectors of the coefficients of \(\Cartan{0}\) with the
eigenvalues in \eqref{eq:eigenm}. We show that \(\Cartan{0}\) is triangular in the basis of the functions \(m_\bl\), and we compare its
diagonal entries with these eigenvalues.

For an \(m\)-tuple \(\bmu\) of partitions, a number \(k\geq0\) and a color \(\alpha\) let \(\bmu\cup(k)_\alpha\) be the \(m\)-tuple \(\bmu\)
with an additional row of length \(k\) in the color \(\alpha\). For \(k=0\) it is \(\bmu\). The vectors \(x^k\ub{\alpha}\,m_\bmu\) are a
basis of \(\Vk{1}\). We assign the \(m\)-tuple \(\bmu\cup(k)_\alpha\) to \(x^k\ub{\alpha}\,m_\bmu\in\Vk{1}\), and the \(m\)-tuple \(\bl\) to
\(m_\bl\in\La^{\otimes m}\). The basis vectors of \(\Vk{1}\) with the \(m\)-tuple \(\bl\) correspond to the addable corners of \(\bl\).
Indeed \(\bl\) has an addable corner in the column \(k\) of the color \(\alpha\) if and only if \(k=0\) or \(\lambda^{(\alpha)}\) has a row
of length \(k\), and then it has only one.

\begin{lemma}\label{lem:leading}
Let \(\bl\) be an \(m\)-tuple of partitions.
\begin{enumerate}
\item[(i)] The operators \(\dplus\), \(\Laxt{m}\) and \(\Orig\) map the basis vectors with the \(m\)-tuple \(\bl\) to linear combinations of
basis vectors with \(m\)-tuples \(\leq\bl\).
\item[(ii)] Let \(x^k\ub{\alpha}\,m_\bmu\) be a basis vector with the \(m\)-tuple \(\bl\), and let \(a\in\Add{\bl}\) be the addable corner in
the column \(k\) of the color \(\alpha\). Then \((\Laxt{m}-\ceig{a})\,x^k\ub{\alpha}\,m_\bmu\) is a linear combination of basis vectors with
\(m\)-tuples \(<\bl\) and of the basis vectors \(x^l\ub{\gamma}\,m_{\bmu'}\) with the \(m\)-tuple \(\bl\) and \(\gamma+ml<\alpha+mk\).
\end{enumerate}
\end{lemma}

\begin{proof}
\emph{Step 1.} We compare basis vectors of \(\Aux^{\otimes N}\). The type of \(\ub{i_1}\otimes\cdots\otimes\ub{i_N}\) is the partition with
the parts \(i_1,\dots,i_N\). By \eqref{eq:Rbasis}
\begin{equation}\label{eq:Rleading}
 \RR(\ub{i}\otimes\ub{j})=\Mt^{\iv{i\prec j}}\,\ub{i}\otimes\ub{j}+(1-\Mt)\,\iv{i>j}\,\ub{j}\otimes\ub{i}+\cdots,
\end{equation}
where the dots stand for a linear combination of vectors \(\ub{i'}\otimes\ub{j'}\) with \(i'+j'=i+j\) for which \(i'\) and \(j'\) are
strictly between \(i\) and \(j\). If two parts \(i,j\) of a partition are replaced by such numbers \(i',j'\), then the result is smaller in
the dominance order. Since \(\Hop=\RR\,\Flip+\Mt-1\), the \(R\)-matrices and the Hecke operators on \(\Aux^{\otimes N}\) map a basis vector
of type \(\nu\) to a linear combination of basis vectors of types \(\leq\nu\).

Let \(S\) be a set of partitions with \(N\) parts that contains with every \(\nu\) all partitions with \(N\) parts that are \(\leq\nu\), and
let \(\mathcal F_S\subset\Aux^{\otimes N}\) be the span of the basis vectors whose types are in \(S\). The \(R\)-matrices and the Hecke
operators preserve \(\mathcal F_S\).

\emph{Step 2.} Let \(d\geq0\), and let \(M\) be a weight with \(|M|=N\) and all \(M_\alpha\geq d\). For an \(m\)-tuple \(\bmu\) with \(d\)
boxes let \(\nu_M(\bmu)\) be the partition with the parts \(\alpha+m\mu^{(\alpha)}_i\), where \(1\leq\alpha\leq m\) and
\(1\leq i\leq M_\alpha\). We show that an element \(f\in\La^{\otimes m}\) of degree \(d\) is a linear combination of the \(m_\bmu\) with
\(\nu_M(\bmu)\in S\) if and only if \(\lift{f}{M}\in\mathcal F_S\).

A vector in \(\Aux^{\otimes N}\) is the sum of its components for the sequences of the colors of the \(N\) factors. By
Lemma~\ref{lem:lift}(i) the component of \(\lift{(m_\bmu)}{M}\) with weakly increasing colors is a sum of different basis vectors of type
\(\nu_M(\bmu)\), and \(\nu_M(\bmu)\) determines \(\bmu\). So \(f\) is a linear combination as above if and only if the component of
\(F:=\lift{f}{M}\) with weakly increasing colors is in \(\mathcal F_S\). We show that then all other components of \(F\) are in
\(\mathcal F_S\). Fix colors \(\alpha<\beta\) for the factors \(i\) and \(i+1\) and the colors of the other factors. Let \(F'\) be the
component of \(F\) with \(\alpha\) in the factor \(i\) and \(\beta\) in the factor \(i+1\), and let \(F''\) be the component with \(\beta\)
and \(\alpha\) in these factors. By \eqref{eq:T} the component of \(\Hi{i}F=\Mt F\) with the colors of \(F'\) is
\[
 (\Hi{i}F')'+\Mt\,\Fi{i}F''=\Mt F',
\]
where \((\Hi{i}F')'\) is the component of \(\Hi{i}F'\) with these colors. So \(F'\in\mathcal F_S\) implies \(F''\in\mathcal F_S\). Every sequence
of colors of weight \(M\) is obtained from the weakly increasing one by such exchanges of neighbors.

\emph{Step 3.} We show the same for \(\Vk{1}\). Suppose that all \(M_\alpha>d\). Then an element \(h\in\Vk{1}\) of degree \(d\) is a linear
combination of basis vectors with \(m\)-tuples \(\bmu\) such that \(\nu_M(\bmu)\in S\) if and only if \(\lift{h}{M}\in\mathcal F_S\). By the
uniqueness in Lemma~\ref{lem:lift}(i), for \(f\in\La^{\otimes m}\)
\[
 \lift{(x^k\ub{\alpha}\,f)}{M}=\ub{\alpha+mk}\otimes\lift{f}{M-\unitw{\alpha}},\qquad
 \nu_M\bigl(\bmu\cup(k)_\alpha\bigr)=\nu_{M-\unitw{\alpha}}(\bmu)\cup(\alpha+mk).
\]
So it is enough to consider the elements \(h=x^k\ub{\alpha}\,f\), and we apply Step 2 to \(f\), to the weight \(M-\unitw{\alpha}\) and to the
set of the partitions \(\nu\) with \(\nu\cup(\alpha+mk)\in S\). This set has the property in Step 1, because for partitions \(\nu,\rho\) of
the same number and for \(c\geq1\)
\begin{equation}\label{eq:union}
 \nu\leq\rho\quad\text{if and only if}\quad\nu\cup(c)\leq\rho\cup(c).
\end{equation}
Indeed the conjugate partition of \(\nu\cup(c)\) is the sum of the conjugate partition of \(\nu\) and \((1^c)\), and conjugation reverses the
dominance order \cite[Chapter~I, (1.8), (1.11)]{Mac}.

By \eqref{eq:union} for \(c=1,\dots,m\), the condition \(\nu_M(\bmu)\leq\nu_M(\bl)\) for \(m\)-tuples \(\bmu\) and \(\bl\) with \(n\) boxes
does not depend on \(M\), if all \(M_\alpha\geq n\). So it is equivalent to \(\bmu\leq\bl\).

\emph{Step 4.} We prove (i). The operator \(\Orig\) maps \(x^k\ub{\alpha}\,m_\bmu\) to \(m_\bmu\) for \(k=0\) and \(\alpha=1\), and to \(0\)
otherwise. For the other two operators let \(n:=|\bl|\), let \(M\) be a weight with all \(M_\alpha\geq n+m\), and let \(S\) be the set of the
partitions with \(|M|\) parts that are \(\leq\nu_M(\bl)\). By \eqref{eq:dpm} and Step 2,
\(\lift{(\dplus\,m_\bl)}{M}=\lift{(m_\bl)}{M}\in\mathcal F_S\), and Step 3 gives the statement for \(\dplus\). Now let \(b\in\Vk{1}\) be a
basis vector with the \(m\)-tuple \(\bl\), so that \(\lift{b}{M}\in\mathcal F_S\) by Step 3, and let \(g_M\) be the element of
Theorem~\ref{thm:stable} for \(f=b\). The operator \(\Dilw{w'}^{(1)}\) in \eqref{eq:cherednik} is diagonal, so \(\lift{(g_M)}{M}\in\mathcal F_S\)
by Step 1. By Step 3, \(g_M\) is a linear combination of basis vectors with \(m\)-tuples \(\leq\bl\). This holds for all \(M\) as above, and
therefore also for the limit \(\Laxt{m}\,b\) of Theorem~\ref{thm:stable}(i).

\emph{Step 5.} We prove (ii). Let \(b:=x^k\ub{\alpha}\,m_\bmu\), let \(M\), \(S\) and \(g_M\) be as in Step 4, and put \(N:=|M|\). Let
\(\mathcal E\subset\mathcal F_S\) be the span of the basis vectors \(\ub{i_1}\otimes\cdots\otimes\ub{i_N}\) that have a type
\(<\nu_M(\bl)\), or that have the type \(\nu_M(\bl)\) and \(i_1<\alpha+mk\). By \eqref{eq:Rleading} the operators \(\Rij{1j}\) preserve
\(\mathcal E\), and modulo \(\mathcal E\) they multiply a basis vector of type \(\nu_M(\bl)\) with \(i_1=\alpha+mk\) by
\(\Mt^{\iv{i_1\prec i_j}}\). By Step 3, \(\lift{b}{M}\) is a linear combination of such basis vectors modulo \(\mathcal E\). So modulo
\(\mathcal E\) the operator in \eqref{eq:cherednik} multiplies \(\lift{b}{M}\) by \(w'_\alpha\,\Mq^{-k}\,\Mt^s\), where \(s\) is the number
of the parts \(i\) of \(\nu_M(\bl)\) with \(\alpha+mk\prec i\). These are the \(M_{\alpha+1}+\dots+M_m\) parts for the larger colors and the
parts \(\alpha+m\lambda^{(\alpha)}_i\) with \(\lambda^{(\alpha)}_i>k\). The number of the latter is the index of the row of \(a\). By the
definition of \(w'_\alpha\) in \eqref{eq:cherednik}, \(w'_\alpha\,\Mq^{-k}\,\Mt^s=\ceig{a}\), and therefore
\(\lift{(g_M-\ceig{a}\,b)}{M}\in\mathcal E\). All basis vectors in \(\lift{(x^l\ub{\gamma}\,m_{\bmu'})}{M}\) have \(i_1=\gamma+ml\). Hence, by
Step 3 for \(S\) and for the set of the partitions \(<\nu_M(\bl)\), the element \(g_M-\ceig{a}\,b\) is a linear combination of the basis
vectors in (ii), and so is the limit \((\Laxt{m}-\ceig{a})\,b\).
\end{proof}

\begin{proof}[Proof of Theorem~\ref{thm:eigenm}]
Part (i) is Lemma~\ref{lem:cartan}(i) for \(k=0\). We prove (ii).

\emph{Step 1.} Let \(\La^{\leq\bl}\) be the span of the \(m_\bmu\) with \(\bmu\leq\bl\), and let \(\La^{<\bl}\) be the span of the \(m_\bmu\)
with \(\bmu<\bl\). By Lemma~\ref{lem:leading}(i) the coefficients of \(\Cartan{0}\) preserve both spaces, so modulo \(\La^{<\bl}\) they
multiply \(m_\bl\) by the coefficients of a power series \(\vartheta_\bl(\eta)\). We show that \(\vartheta_\bl(\eta)\) is the series
\(\chif{\bl}\) of \eqref{eq:chif}, which is the eigenvalue in \eqref{eq:eigenm}.

Consider the span of the basis vectors of \(\Vk{1}\) with \(m\)-tuples \(\leq\bl\) and its quotient by the span of those with \(m\)-tuples
\(<\bl\). By Lemma~\ref{lem:leading}(ii) the operator \(\Laxt{m}\) is triangular on this quotient, and its diagonal entries are the contents
\(\ceig{a}\) of the corners \(a\in\Add{\bl}\). So by \eqref{eq:Zm} the product of \(\vartheta_\bl(\eta)\) and
\(\prod_{a\in\Add{\bl}}(1-\eta\,\ceig{a})\) is a polynomial in \(\eta\).

On the elements of degree \(n\) in \(\La^{\otimes m}\) the characteristic polynomial of \(\Cartan{0}\) has the zeros \(\vartheta_\bl(\eta)\)
with \(|\bl|=n\), and by Proposition~\ref{prop:joint}(i) it has the zeros \(\chif{\bmu}\) with \(|\bmu|=n\). So for every \(\bl\) there is an
\(m\)-tuple \(\bmu\) with \(|\bmu|=|\bl|\) and \(\vartheta_\bl(\eta)=\chif{\bmu}\). The contents of different boxes are different monomials
in \(\ww{1},\dots,\ww{m}\), \(\Mt\) and \(\Mq^{-1}\), and no outer corner of \(\bmu\) is an addable corner. So the poles of \(\chif{\bmu}\)
are the points \(\ceig{a}^{-1}\) with \(a\in\Add{\bmu}\), and \(\Add{\bmu}\subset\Add{\bl}\). A box is not in \(\bmu\) if and only if \(\bmu\) has an addable
corner of the same color whose row and column are at most those of the box. Hence a box that is not in \(\bmu\) is not in \(\bl\), and
\(\bmu=\bl\) because the numbers of boxes are equal.

\emph{Step 2.} The series \(\chif{\bmu}\) are pairwise different. By Step 1, \(\La^{\leq\bl}\) is therefore the span of the vectors
\(I(\bmu)\) of Proposition~\ref{prop:joint} with \(\bmu\leq\bl\), and \(\La^{<\bl}\) is the span of those with \(\bmu<\bl\). So the
coefficient of \(m_\bl\) in \(I(\bl)\) is not zero. The vectors \(I(\bl)\) are arbitrary joint eigenvectors in Step 4 of the proof of
Proposition~\ref{prop:joint}, and we choose them such that this coefficient is \(1\). Then they have the form \eqref{eq:leading}, they are a basis of \(\La^{\otimes m}\), and they satisfy
\eqref{eq:eigenm}. By \eqref{eq:chif} the eigenvalue of \(\Orig\,\Laxt{m}\,\dplus\) on \(I(\bl)\), which is the coefficient of \(\eta\) in
\(\chif{\bl}\), is
\[
 \sum_{\alpha=1}^m\ww{\alpha}-(1-\Mt)(1-\Mq^{-1})\sum_{b\in\bl}\ceig{b}.
\]
The contents of different boxes are different monomials, so these eigenvalues are pairwise different. Hence every eigenvector of
\(\Orig\,\Laxt{m}\,\dplus\) is a multiple of one of the vectors \(I(\bmu)\). The largest \(m\)-tuple in \(I(\bmu)\) is \(\bmu\), so
\(I(\bl)\) is the only eigenvector of the form \eqref{eq:leading}.
\end{proof}

\begin{example}\label{ex:leading}
We write out the order and the first eigenvectors of Theorem~\ref{thm:eigenm} at level two. The partitions \(\nu(\bl)\) of the pairs
\(\bl\) with two boxes are
\[
 \begin{array}{c|ccccc}
 \bl&((1,1),\varnothing)&((1),(1))&(\varnothing,(1,1))&((2),\varnothing)&(\varnothing,(2))\\\hline
 \nu(\bl)&(3,3,2,2)&(4,3,2,1)&(4,4,1,1)&(5,2,2,1)&(6,2,1,1)
 \end{array}
\]
The pairs \((\varnothing,(1,1))\) and \(((2),\varnothing)\) are not comparable, and otherwise every pair is smaller than the pairs to the
right of it. In the order of \cite[Example~3.6]{AFHKSY}, which belongs to the generalized Macdonald functions, \(((2),\varnothing)\) is smaller
than \(((1),(1))\). The first four eigenvectors are
\[
 \begin{aligned}
 I((1,1),\varnothing)&=m_{((1,1),\varnothing)},\qquad
 I((1),(1))=m_{((1),(1))}-\frac{(1+\Mt)\,\ww{2}}{\Mt\ww{1}-\ww{2}}\,m_{((1,1),\varnothing)},\\
 I(\varnothing,(1,1))&=m_{(\varnothing,(1,1))}+\frac{\Mt\ww{2}}{\Mt\ww{2}-\ww{1}}\,m_{((1),(1))}
 +\frac{\Mt\ww{2}^2}{(\ww{2}-\ww{1})(\Mt\ww{2}-\ww{1})}\,m_{((1,1),\varnothing)},\\
 I((2),\varnothing)&=m_{((2),\varnothing)}+\frac{(1-\Mt)\,\Mq\ww{2}}{\Mt\,(\ww{1}-\Mq\ww{2})}\,m_{((1),(1))}
 +\frac{(1-\Mt)\bigl((1+\Mq)\,\Mt\ww{1}+\Mq\,(1-\Mq\Mt)\,\ww{2}\bigr)}{\Mt\,(1-\Mq\Mt)(\ww{1}-\Mq\ww{2})}\,m_{((1,1),\varnothing)}.
 \end{aligned}
\]
The coefficient of \(m_{(\varnothing,(1,1))}\) in \(I((2),\varnothing)\) is zero, because these two pairs are not comparable. For one box
\(((1),\varnothing)<(\varnothing,(1))\), and the vectors \(I((1),\varnothing)\) and \(I(\varnothing,(1))\) are the two eigenvectors in
Example~\ref{ex:traces}.
\end{example}

\section{The geometric \texorpdfstring{\(R\)}{R}-matrix}\label{sec:geometry}

We prove Theorem~\ref{thm:dyck}(ii), Theorem~\ref{thm:geomR}, Theorem~\ref{thm:RLL}(ii) and Theorem~\ref{thm:kernel}. The
joint eigenvectors of Proposition~\ref{prop:joint} and the fixed points of the torus on the spaces \(\Pk{k}\) of
\eqref{eq:flags} have the same index set, the good chains. We compare the action of the operators of
Section~\ref{sec:dyck} on the eigenvectors with push-forwards and pull-backs at the fixed points. The kernels are obtained by
a smooth base change from the Grothendieck--Springer resolution.

\subsection{Flags of sheaves}\label{sec:flags}

We show that the spaces of flags of sheaves are smooth over spaces of flags of vector spaces with an endomorphism. In particular
\(\Pk{k}\) is the pull-back, along a smooth map, of the quotient by \(GL_k\) of the Grothendieck--Springer resolution of \(\gl_k\).

Let a flag \eqref{eq:flags} in \(\Pk{k}\) be given. Since \(\cy\,F_0\subset F_k\), the quotient \(F_0/F_k\) is a vector space
of dimension \(k\) with the endomorphism \(\cx\). For a subset \(J\subset\{1,\dots,k-1\}\) let \(\PkJ{k}{J}\) be the space
of the flags \eqref{eq:flags} without the sheaves \(F_i\), \(i\in J\). Thus \(\PkJ{k}{\varnothing}=\Pk{k}\) and
\(\PkJ{2}{\{1\}}=\Qtwo\). Fix a flag of subspaces of \(\mathbb C^k\) of the dimensions \(k-i\) with \(0<i<k\) and
\(i\notin J\). Let \(\mathfrak q_J\) be the algebra of the endomorphisms of \(\mathbb C^k\) that preserve it, and let
\(Q_J\) be the group of the invertible elements of \(\mathfrak q_J\). The vector space \(F_0/F_k\) with the subspaces
\(F_i/F_k\) and the endomorphism \(\cx\) defines a map from \(\PkJ{k}{J}\) to the quotient stack
\([\mathfrak q_J/Q_J]\).

\begin{lemma}\label{lem:flags}
The space \(\PkJ{k}{J}\) and the map \(\PkJ{k}{J}\to[\mathfrak q_J/Q_J]\) are smooth.
\end{lemma}

For \(J=\varnothing\) the smoothness of \(\Pk{k}\) is \cite[Theorem~5.2]{GoGS}, with a different proof.

\begin{proof}
The stack \([\mathfrak q_J/Q_J]\) is smooth, so it is enough to consider the map. We use the infinitesimal criterion.
Let \(A'\to A\) be a surjection of local Artinian \(\mathbb C\)-algebras with residue field \(\mathbb C\) whose kernel
\(\mathfrak a\) is annihilated by the maximal ideal of \(A'\). Let a flag over \(A\) be given, and let
\(\varphi\colon F_0\to E\) be the projection to \(E:=F_0/F_k\). Let \(E'\) be an extension of \(E\), with its subspaces and the endomorphism \(\cx\),
to \(A'\). We regard \(E\) and \(E'\) as sheaves supported on the line \(\cy=0\) in \(\mathbb C^2\). It is enough to extend
\(F_0\) to a framed sheaf \(F_0'\) over \(A'\) and \(\varphi\) to a surjection \(\varphi'\colon F_0'\to E'\). The kernel of
\(\varphi'\) contains \(\cy\,F_0'\), and the preimages of the subspaces of \(E'\) are the other sheaves of the flag over
\(A'\).

Let a bar denote the restriction to the residue field, and let \((j)\) denote the tensor product with
\(\mathcal O_{\Ptwo}(j)\). The moduli space \(\Gies{m}{n}\) is smooth, and its tangent space at \(\bar F_0\) is
\(\operatorname{Ext}^1(\bar F_0,\bar F_0(-1))\) \cite[Section~2.1]{N1}. So \(F_0\) has an extension \(F_0'\), and the group
\(\operatorname{Ext}^1(\bar F_0,\bar F_0(-1))\otimes\mathfrak a\) acts simply transitively on the set of these extensions. Let
\([E']\) be the class of \(E'\) as an extension of \(E\) by \(\bar E\otimes\mathfrak a\), and let \([F_0']\) be the class of
\(F_0'\) as an extension of \(F_0\) by \(\bar F_0\otimes\mathfrak a\). A homomorphism \(\varphi'\) that extends \(\varphi\) exists if
and only if the two extensions \(\varphi^*[E']\) and \(\bar\varphi_*[F_0']\) of \(F_0\) by \(\bar E\otimes\mathfrak a\) are equal. On
both of them the multiplication by the elements of \(\mathfrak a\) is given by \(\bar\varphi\). So \(\mathfrak a\) annihilates their
difference, and since \(F_0\) is flat over \(A\), the difference \(\varphi^*[E']-\bar\varphi_*[F_0']\) is a class in
\(\operatorname{Ext}^1(\bar F_0,\bar E)\otimes\mathfrak a\). If \(F_0'\) is changed by an element \(a\) of the group above, then
this class changes by \(-\bar\varphi_*a\). Here \(\bar\varphi_*\) is given by the map \(\bar F_0(-1)\to\bar E(-1)\), and
\(\bar E(-1)=\bar E\) because the support of \(\bar E\) does not meet the line at infinity. So it is enough that
\[
 \bar\varphi_*\colon\operatorname{Ext}^1(\bar F_0,\bar F_0(-1))\to\operatorname{Ext}^1(\bar F_0,\bar E)
\]
is surjective. The cokernel of \(\bar\varphi_*\) is contained in \(\operatorname{Ext}^2(\bar F_0,\bar F_k(-1))\), and by Serre
duality this is the dual space of \(\operatorname{Hom}(\bar F_k,\bar F_0(-2))\). For \(j\geq2\) let a homomorphism
\(\bar F_k\to\bar F_0(-j)\) be given. Its restriction to the line at infinity is a map from \(\mathcal O^m\) to
\(\mathcal O(-j)^m\), so it is zero, and the image of the homomorphism is in \(\bar F_0(-j-1)\). Hence every homomorphism
\(\bar F_k\to\bar F_0(-2)\) is zero, and \(\bar\varphi_*\) is surjective. The map \(\varphi'\) is surjective by Nakayama's
lemma.
\end{proof}

In the notation of Section~\ref{sec:mainresults}, the map \(\forg{i}\colon\Pk{k}\to\PkJ{k}{\{i\}}\) forgets \(F_i\), and the maps
\(p^-,p^+\colon\Pk{k+1}\to\Pk{k}\) forget the smallest sheaf \(F_{k+1}\) and the largest sheaf \(F_0\).

The fixed points of the torus on \(\Pk{k}\) are indexed by the good chains of length \(k\). At the fixed point
\((\bl;b_1,\dots,b_k)\) the sheaf \(F_i\) is the fixed point \(\bl+b_1+\dots+b_i\) of \(\Gies{m}{n+i}\) with \(n=|\bl|\).
The multiplication by \(\cy\) maps a box to the box on its right, so the condition \(\cy\,F_0\subset F_k\) says that no two
of the boxes \(b_i\) are in the same row of the same color. The character of \(\taut_i\) at this point is
\(\ceig{b_i}^{-1}\). Let \(\fpt{\bl}{b_1,\dots,b_k}\in\Kth{\Pk{k}}\) be the class of the structure sheaf of the point. By the
localization theorem these classes are a basis of \(\Kth{\Pk{k}}\). Push-forwards and pull-backs in localized
\(K\)-theory are given by \cite[(14)]{HL}. A push-forward maps the class of a fixed point to the class of its image. In a pull-back along
\(f\colon X\to Y\) the coefficient of a fixed point \(x\in X\) in the pull-back of the class of \(y=f(x)\) is
\[
 \Lambda_{-1}(T_y^\vee Y)/\Lambda_{-1}(T_x^\vee X),\qquad\Lambda_{-1}(V):=\sum_i(-1)^i\Lambda^iV.
\]

\begin{lemma}\label{lem:fixed}
Let \((\bl;b_1,\dots,b_k)\) be a good chain, \(\ceig{i}:=\ceig{b_i}\) and \(\bmu:=\bl+b_1+\dots+b_k\).
\begin{enumerate}
\item[(i)] For \(1\leq i<k\),
\[
 (\Mt\,\pulf{i}\pushf{i}-1)\,\fpt{\bl}{b_1,\dots,b_k}
 =\frac{(1-\Mt)\,\ceig{i+1}}{\ceig{i}-\ceig{i+1}}\,\fpt{\bl}{b_1,\dots,b_k}
 +\frac{\Mt\ceig{i}-\ceig{i+1}}{\ceig{i}-\ceig{i+1}}\,\fpt{\bl}{\dots,b_{i+1},b_i,\dots}.
\]
\item[(ii)] \(\pushp\,\fpt{\bl}{b_1,\dots,b_k}=\fpt{\bl+b_1}{b_2,\dots,b_k}\) for \(k\geq1\).
\item[(iii)] For \(b\in\Add{\bmu}\) put
\begin{equation}\label{eq:residue}
 \res{\bmu}{b}:=\frac{\prod_{r\in\Remp{\bmu}}(1-\ceig{b}/\ceig{r})}{\prod_{b'\in\Add{\bmu},\,b'\neq b}(1-\ceig{b}/\ceig{b'})}.
\end{equation}
Then
\[
 (1-\Mt^{-1})\,\pulm\,\fpt{\bl}{b_1,\dots,b_k}=\Mt^k\sum_{b_{k+1}}\res{\bmu}{b_{k+1}}\,
 \prod_{i=1}^k\frac{\ceig{k+1}-\Mq^{-1}\ceig{i}}{\ceig{k+1}-q_3\ceig{i}}\;\fpt{\bl}{b_1,\dots,b_{k+1}}.
\]
\end{enumerate}
The last term in (i) and the sum in (iii) are to be read as in Proposition~\ref{prop:joint}.
\end{lemma}

\begin{proof}
(i) Put \(E_i:=F_{i-1}/F_{i+1}\). This is a vector bundle of rank two on \(\PkJ{k}{\{i\}}\) with the endomorphism \(\cx\),
and \(\Pk{k}\) is the space of the lines \(L\subset E_i\) with \(\cx L\subset L\). At a point of \(\Pk{k}\) we have
\(L=\taut_{i+1}\) and \(E_i/L=\taut_i\). For \(J=\{i\}\) the map \([\mathfrak q_J/Q_J]\to[\gl_2/GL_2]\) given by the block of
size two is smooth. Hence, by Lemma~\ref{lem:flags}, the inclusion \(\Pk{k}\subset\mathbb P(E_i)\) is the pull-back, along a
smooth map, of the quotient by \(GL_2\) of the inclusion
\begin{equation}\label{eq:springer}
 \{(X,L)\mid XL\subset L\}\subset\gl_2\times\mathbb P^1.
\end{equation}
This is a subbundle of the trivial bundle over \(\mathbb P^1\) with the fiber \(\gl_2\), and it is the zero scheme of the
section \(X\colon L\to\mathbb C^2/L\) of a line bundle. The torus acts on \(\cx\) with the weight \(\Mt^{-1}\), so the
corresponding section on \(\mathbb P(E_i)\) is an equivariant map \(L\to\Mt\,E_i/L\). Hence, in the \(K\)-theory of
\(\Pk{k}\),
\begin{equation}\label{eq:tangent}
 T\Pk{k}-\pulf{i}T\PkJ{k}{\{i\}}=(1-\Mt)\,\taut_i\,\taut_{i+1}^{-1}.
\end{equation}
At the fixed point \((\bl;b_1,\dots,b_k)\) the dual of this class is \((1-\Mt^{-1})\,\ceig{i}/\ceig{i+1}\). So the
coefficients of the two classes in (i) in \(\pulf{i}\pushf{i}\,\fpt{\bl}{b_1,\dots,b_k}\) are
\begin{equation}\label{eq:pipi}
 \frac{1-\Mt^{-1}\ceig{i}/\ceig{i+1}}{1-\ceig{i}/\ceig{i+1}}\qquad\text{and}\qquad
 \frac{1-\Mt^{-1}\ceig{i+1}/\ceig{i}}{1-\ceig{i+1}/\ceig{i}}.
\end{equation}
This proves (i).

(ii) holds by definition. (iii) is \cite[Lemma~5.8]{GoGS} with \(q=\Mt^{-1}\), \(t=\Mq\), \(a_\alpha=v_\alpha\),
\(x=\ceig{k+1}^{-1}\) and \(w_i=\ceig{i}^{-1}\). The factor that depends only on \(\bmu\) is \(\res{\bmu}{b_{k+1}}\) by
\cite[(15)]{HL}.
\end{proof}

\subsection{The isomorphisms}\label{sec:isos}

The isomorphisms \(\Omk{k}\) of Theorem~\ref{thm:dyck}(ii) send the joint eigenvectors of Proposition~\ref{prop:joint} to
multiples of the classes of the fixed points.

\begin{proof}[Proof of Theorem~\ref{thm:dyck}(ii)]
By Proposition~\ref{prop:joint} the vector \(1\in\Vk{0}\) generates the sum of all \(\Vk{k}\) under the operators
\(\zz{i}\), \(\dplus\) and \(\dminus\). Hence the family is unique.

For the existence we need numbers \(\nfac{\bmu}\neq0\) with \(\nfac{\bmu+b}\,\cadd{\bmu}{b}=\nfac{\bmu}\,\res{\bmu}{b}\). With these
factors the formulas of Lemma~\ref{lem:fixed} become those of Proposition~\ref{prop:joint}. Let \(\bmu\) be an \(m\)-tuple of partitions, and let
\(b\neq b'\) be two of its addable corners. By
Proposition~\ref{prop:dyck}(ii), \(\dplus^2I(\bmu)\) is an eigenvector of \(\Hi{1}\) with the eigenvalue \(\Mt\). By
Proposition~\ref{prop:joint}(iii), (iv) this equation determines the number
\[
 \frac{\cadd{\bmu}{b}\,\cadd{\bmu+b}{b'}}{\cadd{\bmu}{b'}\,\cadd{\bmu+b'}{b}}
\]
as a rational function of \(\ceig{b}\) and \(\ceig{b'}\), see \cite[(3.14)]{GoGS}. No factor in these formulas is zero,
because the box below \(b\), the box to the right of \(b\) and the box \(\bplus{b}\) are not addable corners of \(\bmu\). The numbers
\eqref{eq:residue} satisfy the same equation. Indeed \((\pulm)^2\) on \(\Kth{\Pk{0}}\) is a pull-back along a map that
factors through \(\pi\), the two numbers in \eqref{eq:pipi} have the sum \(1+\Mt^{-1}\), so that
\(\pi_*\pi^*=1+\Mt^{-1}\), and hence \(\Mt\,\pi^*\pi_*-1\) is \(\Mt\) on the image of \((\pulm)^2\). By
Lemma~\ref{lem:fixed} the coefficients in this equation are those of Proposition~\ref{prop:joint} with
\(\res{\bmu}{b}\) in place of \(\cadd{\bmu}{b}\). Hence there are numbers \(\nfac{\bmu}\in\K\) with
\[
 \nfac{\varnothing}=1,\qquad\nfac{\bmu+b}\,\cadd{\bmu}{b}=\nfac{\bmu}\,\res{\bmu}{b}\quad(b\in\Add{\bmu}),
\]
because any two orders in which the boxes of an \(m\)-tuple can be added are connected by exchanges of two consecutive
boxes. This argument is from \cite[Theorem~3.26]{GoGS}. The numbers \(\res{\bmu}{b}\) and hence \(\nfac{\bmu}\) are not zero,
because no outer corner of \(\bmu\) is an addable corner. The equations
\[
 \Omk{k}\,\Ie{\bl}{b_1,\dots,b_k}:=\nfac{\bmu}\,\Bigl(\frac{\Mq\Mt}{1-\Mt}\Bigr)^{|\bl|}\,\ceig{b_1}\cdots\ceig{b_k}\,
 \fpt{\bl}{b_1,\dots,b_k},\qquad\bmu:=\bl+b_1+\dots+b_k,
\]
define isomorphisms \(\Omk{k}\), and \eqref{eq:isos} follows from Proposition~\ref{prop:joint} and
Lemma~\ref{lem:fixed}.
\end{proof}

\begin{remark}\label{rem:literature}
The action of the double Dyck path algebra on the spaces \(\Kth{\Pk{k}}\) is defined in \cite[Section~5]{CGM} for \(m=1\), and
it is extended to every \(m\) in \cite[Section~5]{GoGS}. In our notation, and with the indices in the opposite order, the generators
act on \(\Kth{\Pk{k}}\) by \(\taut_i\), \(\pulf{i}\pushf{i}-\Mt^{-1}\), \(\pushp\) and \(\Mt^{-k}(\Mt^{-1}-1)\,\pulm\). By
\eqref{eq:isos} these operators correspond to \(\zz{i}^{-1}\), \(\Mt^{-1}\Hi{i}\),
\((\Mq\Mt)^{-1}(1-\Mt)\,\dminus\,\zz{1}\) and \(-\Mt^{-k}\zz{k+1}^{-1}\dplus\) on \(\Vk{k}\).
\end{remark}

\begin{proof}[Proof of Theorem~\ref{thm:geomR} and Theorem~\ref{thm:RLL}(ii)]
On \(\Vk{1}\) we have \(\zz{1}=\Laxt{m}\), so the first equation in Theorem~\ref{thm:geomR}(i) is a case of
\eqref{eq:isos}. By Proposition~\ref{prop:hecke}(ii), \(\RR\Flip=\Hop-\Mt+1\). Hence
\(\Omk{2}\,\RR\Flip=\Mt\,(\pi^*\pi_*-1)\,\Omk{2}\), which is Theorem~\ref{thm:geomR}(ii).
Theorem~\ref{thm:geomR}(iii) follows from \eqref{eq:zztwo}.

Put \(\Giso:=\Omk{1}^{-1}\,\Omap\). By \eqref{eq:Omega}, \(\Giso\,\Lax{m}=\Laxt{m}\,\Giso\). To prove
\(\Giso\,z^{-1}=x\,\Giso\) we compute \(\Omk{1}\,x\,\Omk{1}^{-1}\). On \(\Vk{1}\),
\(x=(\Mq\Mt)^{-1}\zz{1}^{-1}\,\Comm\,\zz{1}\) by Proposition~\ref{prop:dyck}(iv). For the maps
\(p^\pm\colon\Pk{2}\to\Pk{1}\) the line bundle \(\taut_1\) has the pull-backs \((p^+)^*\taut_1=\taut_2\) and
\((p^-)^*\taut_1=\taut_1\). Hence \eqref{eq:isos} and the projection formula give
\[
 \Omk{1}\,\Comm\,\Omk{1}^{-1}=\Mq\,\taut_1^\vee\,(\pushp\pulm-\pulm\pushp)\,\taut_1,\qquad
 \Omk{1}\,x\,\Omk{1}^{-1}=\Mt^{-1}\,(\pushp\pulm-\pulm\pushp).
\]
By Lemma~\ref{lem:fixed}(ii), (iii), for \(\bnu:=\bmu+b_1\),
\begin{equation}\label{eq:shiftcoeff}
 \Omk{1}\,x\,\Omk{1}^{-1}\,\fpt{\bmu}{b_1}
 =\sum_{b\in\Add{\bnu}}\res{\bnu}{b}\,\frac{\ceig{b}}{\ceig{b}-q_3\ceig{b_1}}\,\fpt{\bnu}{b}.
\end{equation}
By \cite[Lemma~2.4]{HL} this is the shift operator \(\Shift\) of \cite[(2)]{HL} on \(\Wsp{m}\cong\Kth{\Pk{1}}\). It is a multiple of the composition of
a pull-back, the tensor product with a line bundle and a push-forward for the space of the flags \(F\supset F'\supset F''\) in which both
quotients are the skyscraper sheaf at the origin. Moreover
\(\Omap\,z^{-1}=\Shift\,\Omap\) by \cite[Theorem~1.6]{HL}. Hence \(\Giso\,z^{-1}=x\,\Giso\).

It remains to prove the uniqueness. Let \(B\) be an automorphism of the graded vector space \(\Kth{\Pk{1}}\) that commutes
with \(\taut_1^\vee\) and \(\Shift\). It is enough to show that \(B\) is a scalar. In degree \(0\) the eigenvalues
\(\ww{1},\dots,\ww{m}\) of \(\taut_1^\vee\) are different, so
\(B\,\fpt{\varnothing}{\bx{0}{0}{\alpha}}=\xi_\alpha\,\fpt{\varnothing}{\bx{0}{0}{\alpha}}\) with \(\xi_\alpha\in\K\). Suppose
that \(B\,\fpt{\bmu}{b_1}=\xi\,\fpt{\bmu}{b_1}\), and put \(\bnu:=\bmu+b_1\). The coefficients in \eqref{eq:shiftcoeff} are
not zero, and the contents of the addable corners of \(\bnu\) are different. Hence all \(\fpt{\bnu}{b}\) are in
\(\K[\taut_1^\vee]\,\Shift\,\fpt{\bmu}{b_1}\), and \(B\,\fpt{\bnu}{b}=\xi\,\fpt{\bnu}{b}\). By induction every class
\(\fpt{\bnu}{b}\) with \(\bnu\neq\varnothing\) is an eigenvector of \(B\). Its eigenvalue is \(\xi_\alpha\) for every color
\(\alpha\) that occurs in \(\bnu\), because the boxes of \(\bnu\) can be added in an order that begins with
\(\bx{0}{0}{\alpha}\). If \(\bnu\) consists of the boxes \(\bx{0}{0}{\alpha}\) and \(\bx{0}{0}{\beta}\), this gives
\(\xi_\alpha=\xi_\beta\). So \(B\) is a scalar.
\end{proof}

The operators \(\taut_1^\vee\) and \(\Shift\) on \(\Wsp{m}\) are symmetric in the two coordinates of \(\mathbb C^2\). The spaces
\(\Pk{k}\) with \(k\geq1\) are not, because the condition \(\cy\,F_0\subset F_k\) in \eqref{eq:flags} distinguishes the coordinate
\(\cy\). The condition
\(\cx\,F_0\subset F_k\) gives a second exchange relation for \(\Lax{m}\).

\begin{corollary}\label{cor:second}
Let \(\Laxt{m}'\) be the operator \(\Laxt{m}\) with \((\Mq^{-1},\Mt^{-1})\) in place of \((\Mt,\Mq)\). There is an
isomorphism \(\Giso'\colon\Hsp{m}\to\Vk{1}\) of graded vector spaces with \(\Giso'\,z^{-1}=x\,\Giso'\) and
\(\Giso'\,\Lax{m}=\Laxt{m}'\,\Giso'\). The operator \(\Laxt{m}'\) satisfies the exchange relation \eqref{eq:RLL} with
\(\Mq^{-1}\) in place of \(\Mt\) in \(\RR\) and in \(\Kf{ij}\).
\end{corollary}

\begin{proof}
Let \(\iota\) be the automorphism of \(\K\) that exchanges \(\Mt^{-1}\) and \(\Mq\) and fixes \(v_1,\dots,v_m\) and
\((\Mt/\Mq)^{1/4}\). The exchange of the coordinates \(\cx\) and \(\cy\) induces an \(\iota\)-semilinear bijection of
\(\Wsp{m}\). It commutes with \(\taut_1^\vee\) and with \(\Shift\), because \cite[(2)]{HL} is symmetric in the weights of
the two coordinates. We compose it with \(\Omk{1}\) and with the action
of \(\iota^{-1}\) on the coefficients of the elements of \(\Vk{1}\). This gives a linear isomorphism
\(\Omk{1}'\colon\Vk{1}\to\Wsp{m}\) with \(\Omk{1}'\,\Laxt{m}'=\taut_1^\vee\,\Omk{1}'\) and
\(\Omk{1}'\,x=\Shift\,\Omk{1}'\). Put \(\Giso':=(\Omk{1}')^{-1}\,\Omap\). The last statement is Theorem~\ref{thm:RLL}(i) for
the other values of the parameters.
\end{proof}

\subsection{The kernel of the \texorpdfstring{\(R\)}{R}-matrix}\label{sec:kernel}

We use the notation of Theorem~\ref{thm:kernel}. Let \(E=F_0/F_2\) be the tautological bundle of rank two on \(\Qtwo\), and
let \(\mathcal Y:=\Pk{2}\times_{\Qtwo}\mathbb P(E)\). A point of \(\mathcal Y\) is a flag in \(\Pk{2}\) together with a line
\(L'\subset E\). On \(\Pk{2}\) let \(L:=F_1/F_2=\taut_2\), so that \(E/L=\taut_1\).

\begin{proof}[Proof of Theorem~\ref{thm:kernel}]
\emph{Step 1.} The subspace \(\Pk{2}\times_{\Qtwo}\Pk{2}\subset\mathcal Y\) is the zero scheme of the section
\(\cx\colon L'\to\Mt\,E/L'\). On \(\Pk{2}\) the endomorphism \(\cx-a_2\) of \(E\) is zero on \(L\). Hence this section is the
composition
\begin{equation}\label{eq:twosections}
 L'\longrightarrow E/L\xrightarrow{\ \cx-a_2\ }\Mt\,E/L'.
\end{equation}
The zero scheme of the first map is the diagonal \(\Delta\). The zero scheme \(\mathcal Z'\) of the second map is given by
the condition \((\cx-a_2)E\subset L'\). By Lemma~\ref{lem:flags} it is the pull-back, along a smooth map, of the quotient
by \(GL_2\) of the space
\[
 \{(X,L,L')\mid XL\subset L,\ (X-a_2)\,\mathbb C^2\subset L'\}\subset\gl_2\times\mathbb P^1\times\mathbb P^1,
\]
where \(a_2\) is the eigenvalue of \(X\) on \(L\). The point \((X,L,L')\) is given by \(L\), \(L'\), the number \(a_2\) and the
element \(X-a_2\) of \(\operatorname{Hom}(\mathbb C^2/L,L')\). So this space is a vector bundle of rank two over
\(\mathbb P^1\times\mathbb P^1\), and it is smooth and irreducible. For \(a_1\neq a_2\) the line \(L'\) is the image of
\(X-a_2\), and this is the eigenline of \(X\) for \(a_1\). So the space is the closure of its open subset \(a_1\neq a_2\).
Closures are compatible with smooth pull-backs. Hence \(\mathcal Z'\) is smooth and equal to \(\Zex\). Since \(\Delta\) and
\(\Zex\) have codimension one in the smooth space \(\mathcal Y\), \eqref{eq:twosections} gives
\begin{equation}\label{eq:divisors}
 \Pk{2}\times_{\Qtwo}\Pk{2}=\Zex+\Delta
\end{equation}
as divisors in \(\mathcal Y\).

\emph{Step 2.} By \eqref{eq:twosections} the ideal sheaves of \(\Delta\) and \(\Zex\) in \(\mathcal Y\) are
\(L'\otimes(E/L)^{-1}\) and \(\Mt^{-1}(E/L)\otimes(E/L')^{-1}\). The restriction of the second one to \(\Delta\), where
\(L'=L\), is \(\Mt^{-1}\). On \(\Pk{2}\times_{\Qtwo}\Pk{2}\) we have \(E/L=\pr{1}^*\taut_1\) and \(L'=\pr{2}^*\taut_2\). Let
\(\mathcal I_\Delta\) and \(\mathcal I_{\Zex}\) be the two ideal sheaves. By \eqref{eq:divisors} there are the exact sequences
\[
 0\to\mathcal I_{\Zex}|_\Delta\to\Ox{\Zex+\Delta}\to\Ox{\Zex}\to0,\qquad
 0\to\mathcal I_\Delta|_{\Zex}\to\Ox{\Zex+\Delta}\to\Ox{\Delta}\to0.
\]
Hence in the \(K\)-theory of \(\Pk{2}\times_{\Qtwo}\Pk{2}\)
\begin{equation}\label{eq:twosequences}
 [\Ox{\Pk{2}\times_{\Qtwo}\Pk{2}}]=[\Ox{\Zex}]+\Mt^{-1}[\Ox{\Delta}]
 =[\Ox{\Delta}]+\bigl[\pr{2}^*\taut_2\otimes\pr{1}^*\taut_1^{-1}\otimes\Ox{\Zex}\bigr].
\end{equation}

\emph{Step 3.} The operator with the kernel \(\Ox{\Delta}\) is \(1\). The operator with the kernel
\(\Ox{\Pk{2}\times_{\Qtwo}\Pk{2}}\) is \(\pi^*\pi_*\) by base change. Indeed \(\mathbb P(E)\) is flat over \(\Qtwo\),
\(\Pk{2}\) is a divisor in \(\mathbb P(E)\), and its pull-back to \(\mathcal Y\) is the divisor \eqref{eq:divisors}, so the
derived fiber product is equal to \(\Pk{2}\times_{\Qtwo}\Pk{2}\). By \eqref{eq:twosequences} the operator with the kernel
\(\Ox{\Zex}\) is
\(\pi^*\pi_*-\Mt^{-1}\), and the operator with the kernel \(\pr{2}^*\taut_2\otimes\pr{1}^*\taut_1^{-1}\otimes\Ox{\Zex}\) is
\(\pi^*\pi_*-1=\Mt^{-1}\GR\). Since \(\pi_*\pi^*=1+\Mt^{-1}\),
\[
 \Mt\,(\pi^*\pi_*-1)(\pi^*\pi_*-\Mt^{-1})=1,
\]
so \(\pi^*\pi_*-\Mt^{-1}\) is \(\GR^{-1}\).
\end{proof}

For the Grothendieck--Springer resolution the two equations in \eqref{eq:twosequences} are those of the exact sequences
\cite[(1.10.1), (1.10.2)]{BR}. On the open subset \(a_1\neq a_2\) the line bundle in Theorem~\ref{thm:kernel} is trivial, because the projection
\(F_1'/F_2\to F_0/F_1\) is an isomorphism there. Hence the kernels of \(\Mt^{-1}\GR\) and \(\GR^{-1}\) are two
extensions of the structure sheaf of the graph to its closure \(\Zex\).

\begin{example}\label{ex:geomR}
We continue Example~\ref{ex:joint}. In degree \(0\) the sheaf \(F_0\) is \(\mathcal O^2\), and \(\Qtwo\) is the space of the
quotients of length two of the module \(\mathbb C[\cx]^2\) over \(\mathbb C[\cx]\). Write
\[
 [1,2]:=\fpt{\varnothing}{\bx{0}{0}{1},\bx{0}{0}{2}},\qquad[2,1]:=\fpt{\varnothing}{\bx{0}{0}{2},\bx{0}{0}{1}}.
\]
At these two fixed points \(F_0/F_2=\mathbb C^2\) and \(\cx=0\). So they are in the same fiber of \(\pi\), and this fiber is
the projective line of all lines in \(\mathbb C^2\). By Lemma~\ref{lem:fixed}(i)
\[
 \begin{aligned}
 \GR\,[1,2]&=\frac{(1-\Mt)\,\ww{1}}{\ww{1}-\ww{2}}\,[1,2]+\frac{\Mt\ww{1}-\ww{2}}{\ww{1}-\ww{2}}\,[2,1],\\
 \GR\,[2,1]&=\frac{(1-\Mt)\,\ww{2}}{\ww{2}-\ww{1}}\,[2,1]+\frac{\Mt\ww{2}-\ww{1}}{\ww{2}-\ww{1}}\,[1,2].
 \end{aligned}
\]
At the other two fixed points \(\fpt{\varnothing}{\bx{0}{0}{\alpha},\bx{1}{0}{\alpha}}\) the endomorphism \(\cx\) of
\(F_0/F_2\) is nilpotent and not zero, the fiber of \(\pi\) is one point with multiplicity two, and \(\GR\) is \(1\). On the
other side
\[
 \RR\Flip(\ub{1}\otimes\ub{2})=\ub{2}\otimes\ub{1}+(1-\Mt)\,\ub{1}\otimes\ub{2},\qquad
 \RR\Flip(\ub{2}\otimes\ub{1})=\Mt\,\ub{1}\otimes\ub{2},
\]
and \(\RR\Flip\) is the identity on \(\ub{1}\otimes\ub{1}\) and \(\ub{2}\otimes\ub{2}\). The isomorphism \(\Omk{2}\) maps the
second and the third vector of Example~\ref{ex:joint} to \([1,2]\) and \([2,1]\), multiplied by the same number, and in
this basis \(\RR\Flip\) has the coefficients of \(\GR\) above. They depend on \(\ww{1}\) and \(\ww{2}\) because the joint
eigenvectors do.
\end{example}

\subsection{The Yang--Baxter equation}\label{sec:YBE}

We extend the description of the kernels to \(\Vk{k}\) with \(k\geq2\) and to products of the operators \(\Hi{i}\).
For \(k=3\) this
gives the geometric form of the Yang--Baxter equation in Corollary~\ref{cor:YBE}. On
\(\Vk{2}\) the operator \(\GR^{-1}\) corresponds to \((\RR\Flip)^{-1}=\Mt^{-1}\Hop\). Operators with a kernel on
\(\Pk{k}\times\Pk{k}\) are defined as in Section~\ref{sec:mainresults}. Let
\(a_i\) be the function on \(\Pk{k}\) by which \(\cx\) acts on \(\taut_i\). By Lemma~\ref{lem:flags} the map
\((a_1,\dots,a_k)\colon\Pk{k}\to\mathbb C^k\) is smooth, so the open subset where \(a_1,\dots,a_k\) are pairwise different is
dense. On this subset \(F_0/F_k\) is the direct sum of the eigenlines of \(\cx\), and the flags with given \(F_0\) and \(F_k\)
correspond to the orderings of these lines. For a flag \(F\) in this subset and \(\tau\in\SG{k}\) let \(\tau F\) be the flag
with the same \(F_0\) and \(F_k\) and with \(a_i(\tau F)=a_{\tau^{-1}(i)}(F)\). This defines an action of the symmetric group
\(\SG{k}\) from the left, in which the transposition \((i,i+1)\) exchanges \(a_i\) and \(a_{i+1}\). Let
\(\Zex_\tau\subset\Pk{k}\times\Pk{k}\) be the closure of the graph of \(\tau\), which is the set of the pairs \((F,\tau F)\).

\begin{proposition}\label{prop:words}
Let \(\tau\in\SG{k}\), and let \(T_\tau=\Hi{i_1}\cdots\Hi{i_n}\) for a reduced expression of \(\tau\). The operator
\(\Omk{k}\,T_\tau\,\Omk{k}^{-1}\) has the kernel \(\Mt^n\,\Ox{\Zex_\tau}\).
\end{proposition}

\begin{proof}
For \(n=0\) the space \(\Zex_\tau\) is the diagonal, and its structure sheaf is the kernel of \(1\).
For \(n=1\) the proof of Theorem~\ref{thm:kernel} applies to the map \(\forg{i}\) in place of \(\pi\), because the subset where
all \(a_j\) are different is dense in the subset \(a_i\neq a_{i+1}\). It shows that
\(\pulf{i}\pushf{i}-\Mt^{-1}\) has the kernel \(\Ox{\Zex_\tau}\) with \(\tau=(i,i+1)\), and by \eqref{eq:isos} this operator is
\(\Mt^{-1}\Omk{k}\,\Hi{i}\,\Omk{k}^{-1}\).

For \(n\geq2\) we have to show that the convolution of the sheaves \(\Ox{\Zex_{(i_j,i_j+1)}}\), \(1\leq j\leq n\), is
\(\Ox{\Zex_\tau}\). We first consider the Grothendieck--Springer resolution \(\widetilde{\mathfrak g}\) of
\(\mathfrak g:=\mathfrak{sl}_k\), where \(\mathfrak g\) is identified with \(\mathfrak g^*\) by the trace form. By
\cite[Theorem~2.1.1 and Remark~2.2.2(2)]{BR} the convolution of the corresponding sheaves on
\(\widetilde{\mathfrak g}\times\widetilde{\mathfrak g}\) is the structure sheaf of the closure of the part of
\(\widetilde{\mathfrak g}\times_{\mathfrak g}\widetilde{\mathfrak g}\) over one orbit of \(SL_k\) on the pairs of flags. This
part is a vector bundle over the orbit, so it is irreducible. Over the regular semisimple elements of \(\mathfrak g\) the
convolution is that of graphs, so there this part is the graph of \(\tau\). Hence its closure is the closure of the graph.

The isomorphism in \cite{BR} is equivariant for \(SL_k\times\mathbb G_m\), where \(s\in\mathbb G_m\) acts on \(\mathfrak g^*\) by
\(s^2\). Both sheaves are equivariant for \(PGL_k\times\mathbb G_m\), where \(s\) acts on \(\mathfrak g^*\) by \(s\), and
\((h,s)\mapsto(h,s^2)\) is a surjective homomorphism from \(SL_k\times\mathbb G_m\) to this group. Hence the isomorphism is
equivariant for \(PGL_k\times\mathbb G_m\), and so for \(GL_k\) and for the torus. The algebra \(\gl_k\) is the sum of
\(\mathfrak{sl}_k\) and the scalar matrices, so the statement is also true for \(\gl_k\).

We also need the statement for the convolution on the derived fiber products over \(\gl_k\), because this convolution is compatible
with base change. The push-forward from a derived fiber product to the product is compatible with convolutions, so it maps this
convolution to the structure sheaf of the closure of the graph. The push-forward is also t-exact and conservative. Hence the
convolution on the derived fiber products is a coherent sheaf on the ordinary fiber product. On such sheaves the push-forward is the
push-forward along a closed immersion, which is fully faithful. So this convolution is also the structure sheaf of the closure of the
graph.

By Lemma~\ref{lem:flags} the space of the pairs \(F_0\supset F_k\) is smooth over
\([\gl_k/GL_k]\), and \(\Pk{k}\) is the pull-back of the resolution along this map. The convolution on derived fiber products
and the closures of the graphs are compatible with this base change.
\end{proof}

\begin{corollary}[The Yang--Baxter equation]\label{cor:YBE}
Let \(\Flip_{13}\) be the exchange of the first and the third factor of \(\Aux^{\otimes3}\), and let \(\tau\in\SG{3}\) be the
reversal of the order. Then
\[
 \Rij{12}\,\Rij{13}\,\Rij{23}\,\Flip_{13}=\Rij{23}\,\Rij{13}\,\Rij{12}\,\Flip_{13}=\Mt^3\,T_\tau^{-1}.
\]
If \(B\) is this operator, then \(\Omk{3}\,B^{-1}\,\Omk{3}^{-1}\) has the kernel \(\Ox{\Zex_\tau}\).
\end{corollary}

\begin{proof}
The equations are those in the proof of Proposition~\ref{prop:hecke}(ii), because
\(\Fi{2}\Fi{1}\Fi{2}=\Fi{1}\Fi{2}\Fi{1}=\Flip_{13}\). The last statement is Proposition~\ref{prop:words}.
\end{proof}

\section{The Hamiltonians as traces}\label{sec:traces}

We prove Theorem~\ref{thm:traces}.
By \eqref{eq:Ham} the operator \(\Ham{s_\mu}\) is the trace of \(\idem{\mu}\,\Lprod{k}\) over \(\Aux^{\otimes k}\). The construction
follows Isaev, Ogievetsky and Pyatov \cite{IOP}, and Remark~\ref{rem:qma} compares the exchange relation with the relations of their
quantum matrix algebras.
Part (i) follows from the exchange relation, which we write without diagonal factors in
Section~\ref{sec:products}. For the eigenvalues we compute the relations of the traces with the operators \(\dplus\) and \(\dminus\), and we use the
vectors of Proposition~\ref{prop:joint}. Section~\ref{sec:comparison} compares the traces with the transfer operator of
\cite{HL}, and Section~\ref{sec:inverse} computes the trace of the inverse operator.

\subsection{Products of Lax operators}\label{sec:products}

For the product of two traces we write the product of the Lax operators for \(k+l\) factors \(\Aux\) as an operator for the last
\(l\) factors times an operator for the first \(k\) factors. At level \(m\geq2\) this is not possible for the operators
\(\Laxh{i}\), because their diagonal factors depend on the colors of all \(k+l\) factors. We therefore replace the diagonal
factors by operators on an additional tensor factor \(\K[\mathbb Z^m]\).
Let \(\K[\mathbb Z^m]\) have the basis \(\ket{\nu}\), \(\nu\in\mathbb Z^m\), and let \(\unitw{1},\dots,\unitw{m}\) be the standard basis
of \(\mathbb Z^m\). For \(k\geq0\) put \(\VZ{k}:=\Vk{k}\otimes\K[\mathbb Z^m]\). On \(\VZ{1}\) define
\[
 \LaxZ{m}(f\,\ub{\beta}\otimes\ket{\nu}):=\Mt^{\nu_{\beta+1}+\dots+\nu_m}\sum_{\alpha=1}^m
 g_\alpha\,\ub{\alpha}\otimes\ket{\nu+\unitw{\beta}-\unitw{\alpha}},\qquad
 \sum_{\alpha=1}^mg_\alpha\,\ub{\alpha}:=\Laxt{m}(f\,\ub{\beta}).
\]
Let \(\LaxZ{m}^{(i)}\) be the operator on \(\VZ{k}\) that acts by \(\LaxZ{m}\) on the \(i\)-th factor \(\Aux\) and on
\(\La^{\otimes m}\otimes\K[\mathbb Z^m]\). It commutes with every operator that acts only on the other factors \(\Aux\).

The operators \(\LaxZ{m}^{(i)}\), \(\Hi{i}\), \(\Fi{i}\) and \(\Rij{ij}\) preserve
\(\kappa:=\nu+\unitw{\beta_1}+\dots+\unitw{\beta_k}\), where \(\beta_1,\dots,\beta_k\) are the colors of the factors
\(\Aux\). For a given \(\kappa\in\mathbb Z^m\) the colors determine \(\nu\), so the vectors with this \(\kappa\) form a copy
of \(\Vk{k}\). On this copy
\[
 \nu_{\beta+1}+\dots+\nu_m=\kappa_{\beta+1}+\dots+\kappa_m-\#\{j\,:\,\beta_j>\beta\},
\]
so \(\LaxZ{m}^{(i)}\) acts by the operator \(\Laxh{i}\) with
\(\ww{\beta}\Mt^{\kappa_{\beta+1}+\dots+\kappa_m}\) in place of \(\ww{\beta}\). The other operators act as on \(\Vk{k}\). By
\eqref{eq:RLL} for these values of the parameters, on \(\VZ{2}\) the exchange relation holds without diagonal factors,
\[
 \Rij{12}\,\LaxZ{m}^{(1)}\,\LaxZ{m}^{(2)}=\LaxZ{m}^{(2)}\,\LaxZ{m}^{(1)}\,\Rij{12}.
\]
We extend the operators \(\dplus\) and \(\dminus^{(k)}\) of Section~\ref{sec:dyckoperators} to these spaces. If the new factor
has the color \(\alpha\), then \(\dplus\) maps \(\ket{\nu}\) to \(\ket{\nu-\unitw{\alpha}}\). If the \(k\)-th factor has the
color \(\beta\), then \(\dminus^{(k)}\) maps \(\ket{\nu}\) to \(\ket{\nu+\unitw{\beta}}\). These operators also preserve \(\kappa\).

\begin{lemma}\label{lem:latticerel}
For \(1\leq i\leq k\),
\begin{equation}\label{eq:latticerel}
 \begin{aligned}
 \Rij{ij}\,\LaxZ{m}^{(i)}\,\LaxZ{m}^{(j)}&=\LaxZ{m}^{(j)}\,\LaxZ{m}^{(i)}\,\Rij{ij}
  &&\text{on }\VZ{k}\text{ for }1\leq j\leq k,\ j\neq i,\\
 \dplus\,\LaxZ{m}^{(i)}&=\Rij{i,k+1}\,\LaxZ{m}^{(i)}\,\dplus&&\text{on }\VZ{k},\\
 \LaxZ{m}^{(i)}\,\dminus^{(k+1)}&=\dminus^{(k+1)}\,(\Hop\Flip)_{i,k+1}\,\LaxZ{m}^{(i)}&&\text{on }\VZ{k+1},
 \end{aligned}
\end{equation}
where \((\Hop\Flip)_{i,k+1}\) acts by \(\Hop\Flip\) on the factors \(i\) and \(k+1\), in this order.
\end{lemma}

\begin{proof}
The other factors \(\Aux\) are not changed, so we can assume that \(k=2\) in the first relation and \(k=1\) in the other two.
The first relation is proved above for \(i<j\), and conjugation with the flip of the two factors gives the
relation for \(i>j\). For the other two relations we fix \(\kappa\). Then the operators are those on
\(\Vk{1}\) and \(\Vk{2}\), with other values of \(\ww{1},\dots,\ww{m}\). The relations of
Proposition~\ref{prop:dyck}(ii), (iii) that we use are linear in these parameters, so they hold for all values. By
\eqref{eq:zztwo} the second relation is \(\dplus\,\zz{1}=\zz{1}\,\dplus\) on \(\Vk{1}\). The relation
\(\zz{1}\,\dminus=\dminus\,\zz{2}\) on \(\Vk{2}\) says that
\(\Laxt{m}\,\dminus^{(2)}\,\Hop=\dminus^{(2)}\,\Hop\,\zz{2}\). Since \(\Hop\RR=\Mt\,\Flip\),
\[
 \Hop\,\zz{2}=\Mt^{-1}\,\Hop^2\,\RR\,\Laxh{1}\,\Hop=\Hop\Flip\,\Laxh{1}\,\Hop.
\]
The operator \(\Hop\) is invertible, and the third relation follows.
\end{proof}

Put
\begin{equation}\label{eq:LprodZ}
 \LprodZ{k}:=\LaxZ{m}^{(k)}\cdots\LaxZ{m}^{(2)}\,\LaxZ{m}^{(1)}\qquad\text{on }\VZ{k+l},\quad l\geq0.
\end{equation}
By Proposition~\ref{prop:hecke}(ii) the first relation in \eqref{eq:latticerel} for \(j=i+1\) says that \(\Hi{i}\) commutes
with \(\LaxZ{m}^{(i+1)}\,\LaxZ{m}^{(i)}\). Hence \(\LprodZ{k}\) commutes with \(\Heck{k}\).

This product and \(\Lprod{k}\) have the same coefficients. For \(f\in\K[x_1,\dots,x_k]\otimes\La^{\otimes m}\) let
\(g_{\alpha_1\cdots\alpha_k}\) be the coefficients of \(\Lprod{k}(f\,\ub{\beta_1}\otimes\cdots\otimes\ub{\beta_k})\). Then
\begin{equation}\label{eq:twoproducts}
 \LprodZ{k}\,(f\,\ub{\beta_1}\otimes\cdots\otimes\ub{\beta_k}\otimes\ket{0})
 =\sum_{\alpha_1,\dots,\alpha_k}g_{\alpha_1\cdots\alpha_k}\,\ub{\alpha_1}\otimes\cdots\otimes\ub{\alpha_k}\otimes
 \ket{\textstyle\sum_i(\unitw{\beta_i}-\unitw{\alpha_i})}.
\end{equation}
Indeed, when \(\LaxZ{m}^{(i)}\) is applied, the factors \(j<i\) have the new colors \(\alpha_j\), and
\(\nu=\sum_{j<i}(\unitw{\beta_j}-\unitw{\alpha_j})\). So \(\LaxZ{m}^{(i)}\) multiplies by \(\Mt\) to the power
\(\sum_{j<i}(\iv{\beta_j>\beta_i}-\iv{\alpha_j>\beta_i})\), and the diagonal factors in \(\Laxh{i}\) multiply by \(\Mt\) to
the power \(-\sum_{j<i}\iv{\alpha_j>\beta_i}-\sum_{j>i}\iv{\beta_j>\beta_i}\). The difference of the two exponents is the
number of the \(j\) with \(\beta_j>\beta_i\). The sum of these numbers over \(i\) is the number of the pairs \(i<j\) with
\(\beta_i\neq\beta_j\), as in \eqref{eq:Lprod}.

Let \(\Tr_k\) be the trace over the first \(k\) factors \(\Aux\). It maps operators on \(\VZ{k+l}\) to operators on
\(\VZ{l}\). In this section the scalars are extended to the field \(\mathbb Q(\Mt^{1/4},v_1,\dots,v_m)((\Mq^{-1/4}))\), which contains
\(\K\).

\begin{lemma}\label{lem:trace}
Let \(X\) and \(X'\) be operators of degree \(0\) on the factors \(\Aux\) of \(\VZ{k+l}\) that do not depend on \(\Mq\).
\begin{enumerate}
\item[(i)] If \(X\) or \(X'\) acts only on the first \(k\) factors, then \(\Tr_k(X\,\LprodZ{k}\,X')\) is a power series in \(\Mq^{-1}\).
On a vector that does not depend on \(\Mq\) every coefficient of this series is a finite sum.
\item[(ii)] \(\Tr_k(X\,\LprodZ{k})=\Tr_k(\LprodZ{k}\,X)\).
\item[(iii)] If \(Y\) is a linear combination of operators \(X\,\LprodZ{k}\,X'\) as in \textnormal{(i)}, then
\(\Tr_k(aY)=\Tr_k(Ya)\) for all \(a\in\Heck{k}\).
\end{enumerate}
\end{lemma}

\begin{proof}
(i) On the vectors of degree \(n\) in \(x_1,\dots,x_k\) the operator \(\LprodZ{k}\) is \(\Mq^{-n}\) times an operator that does not
depend on \(\Mq\), and it increases this degree at most by the degree in \(\La^{\otimes m}\). Let the trace act on a vector of
degree \(d\) that does not depend on \(\Mq\). If \(X'\) acts only on the first \(k\) factors, it preserves the degree in
\(x_1,\dots,x_k\), so only basis vectors of degree \(n\) contribute to the coefficient of \(\Mq^{-n}\). If \(X\) acts only on these
factors, the operator \(\LprodZ{k}\) is applied to vectors of degree \(n\) in \(x_1,\dots,x_k\), the result has degree at most
\(n+d\), and \(X\) preserves this degree. In both cases only basis vectors of the first \(k\)
factors of degree at most \(n+d\) occur in the coefficient of \(\Mq^{-n}\). Hence all sums are finite, and the trace is a power series in
\(\Mq^{-1}\).

(ii), (iii) The entries of an operator with respect to the basis of the first \(k\) factors are operators on \(\VZ{l}\). If the entries
of an operator \(X_1\) commute with the entries of an operator \(X_2\), and if for every vector that does not depend on \(\Mq\) only finitely
many pairs of entries contribute to each power of \(\Mq\), then, coefficient by coefficient,
\begin{equation}\label{eq:cyclic}
 \Tr_k(X_1X_2)=\Tr_k(X_2X_1).
\end{equation}
In (ii) the entries of \(X\) act on factors \(\Aux\), and those of \(\LprodZ{k}\) act on
\(\La^{\otimes m}\otimes\K[\mathbb Z^m]\). In (iii) we can assume that \(a\) is a product of operators \(\Hi{i}\) with \(i<k\). The entries
of \(a\) are numbers, and \(a\) preserves the degree in \(x_1,\dots,x_k\). In both cases the basis vectors of the first \(k\) factors that
contribute have degree at most \(n+d\), as in (i).
\end{proof}

An operator that does not act on the first \(k\) factors can be moved out of the trace. The trace
of an operator that preserves \(\kappa\) also preserves \(\kappa\), because only the entries that do not change the colors of
the first \(k\) factors contribute to it.

\begin{proof}[Proof of Theorem~\ref{thm:traces}(i)]
For \(a,b\in\Heck{k}\) we have \(\Tr_k(ab\,\LprodZ{k})=\Tr_k(b\,\LprodZ{k}\,a)=\Tr_k(ba\,\LprodZ{k})\) by Lemma~\ref{lem:trace}(iii). The algebra
\(\Heck{k}\) is a direct sum of matrix algebras over \(\K\), one for every partition \(\mu\) of \(k\). Let
\(\operatorname{ch}_\mu\) be the character of the representation for \(\mu\). A linear function on \(\Heck{k}\) that has the
same value at \(ab\) and at \(ba\) for all \(a,b\) is determined by its values at the \(\idem{\mu}\), and
\(\operatorname{ch}_\mu(\idem{\varrho})=\iv{\mu=\varrho}\). Hence
\begin{equation}\label{eq:traceform}
 \Tr_k(a\,\LprodZ{k})=\sum_\mu\operatorname{ch}_\mu(a)\,\Tr_k(\idem{\mu}\,\LprodZ{k}),\qquad a\in\Heck{k}.
\end{equation}

Let \(\mu\) and \(\varrho\) be partitions of \(k\) and \(l\), and let \(\idem{\varrho}'\in\Heck{k+l}\) be the idempotent
\(\idem{\varrho}\) in the last \(l\) factors of \(\Aux^{\otimes(k+l)}\). On \(\VZ{0}\)
\[
 \Tr_{k+l}(\idem{\mu}\,\idem{\varrho}'\,\LprodZ{k+l})
 =\Tr_{k+l}\bigl(\idem{\varrho}'\,\LaxZ{m}^{(k+l)}\cdots\LaxZ{m}^{(k+1)}\cdot\idem{\mu}\,\LprodZ{k}\bigr)
 =\Tr_l(\idem{\varrho}\,\LprodZ{l})\,\Tr_k(\idem{\mu}\,\LprodZ{k}).
\]
By \eqref{eq:traceform} the left side is the sum of
\(\operatorname{ch}_\lambda(\idem{\mu}\,\idem{\varrho}')\,\Tr_{k+l}(\idem{\lambda}\,\LprodZ{k+l})\) over the partitions
\(\lambda\) of \(k+l\). The number \(\operatorname{ch}_\lambda(\idem{\mu}\,\idem{\varrho}')\) is the multiplicity of the
representation for \((\mu,\varrho)\) in the restriction of the representation for \(\lambda\) to \(\Heck{k}\otimes\Heck{l}\).
As for the symmetric groups, this is the coefficient of \(s_\lambda\) in \(s_\mu\,s_\varrho\) \cite[Section~1.1]{Lec}.

On \(\VZ{0}\) we have \(\kappa=\nu\), so these operators preserve \(\La^{\otimes m}\otimes\ket{0}\). By
\eqref{eq:twoproducts} the restriction of \(\Tr_k(\idem{\mu}\,\LprodZ{k})\) to this space is \(\Ham{s_\mu}\), because an element
of \(\Heck{k}\) maps a vector with the colors \(\beta_1,\dots,\beta_k\) to vectors with permutations of these colors. Hence
\(\Ham{s_\varrho}\,\Ham{s_\mu}=\Ham{s_\mu s_\varrho}\).
\end{proof}

\begin{remark}\label{rem:qma}
The exchange relation \eqref{eq:RLL} has the form of the defining relation of the quantum matrix algebras of Isaev,
Ogievetsky and Pyatov \cite{IOP}. By Proposition~\ref{prop:hecke}(ii) it says that
\(\Hop\) commutes with \(\Laxh{2}\Laxh{1}\), and hence that \(\Flip\Hop\Flip\) commutes with
\(\Laxh{1}\Laxh{2}\). A quantum matrix algebra belongs to a
pair of operators \(\hat R,\hat F\) on the tensor square of a finite-dimensional vector space. Both satisfy
the braid relation, and they satisfy the two conditions \cite[(2)]{IOP}. If \(\hat F^2\) commutes with
\(\hat R\), the defining relation \cite[(14)]{IOP} for a matrix \(L\) is
\[
 \hat R\,L^{(1)}\,\hat F L^{(1)}\hat F^{-1}=L^{(1)}\,\hat F L^{(1)}\hat F^{-1}\,\hat R.
\]
Take \(\hat R:=\Mt^{-1/2}\,\Flip\Hop\Flip\) and \(\hat F:=\Kf{12}\Flip\) on \(\Aux\otimes\Aux\). The operator
\(\Hop\) preserves the unordered pair of colors, and \(\hat F\) exchanges two basis vectors and multiplies
them by a number that depends only on their colors. Hence the conditions hold, and
\(\hat F^2=\Kf{12}\Kf{21}\) commutes with \(\hat R\). For \(L=\Laxt{m}\)
\[
 L^{(1)}\,\hat F L^{(1)}\hat F^{-1}=\Laxt{m}^{(1)}\,\Kf{12}\,\Laxt{m}^{(2)}\,\Kf{12}^{-1}
 =\Laxh{1}\,\Laxh{2}\,(\Kf{12}\Kf{21})^{-1},
\]
so the defining relation is \eqref{eq:RLL}. The results of \cite{IOP} do not apply directly, because
\(\Aux\) is infinite-dimensional.
\end{remark}

\subsection{The eigenvalues}\label{sec:eigenvalues}

Let \(\eta\) be a formal variable, and put
\begin{equation}\label{eq:Dgen}
 \Dgen(\eta):=\sum_{k\geq0}(-\eta)^k\,\Ham{e_k}.
\end{equation}
Since \(e_k=s_{(1^k)}\), these are traces with the antisymmetrizers \(\asym{k}\in\Heck{k}\), for which
\(\Hi{i}\,\asym{k}=\asym{k}\,\Hi{i}=-\asym{k}\) for \(1\leq i<k\). The vectors \(I(\bl)\) are obtained from \(1\in\Vk{0}\) by the
operators \(\dplus\), \(\Laxt{m}\) and \(\dminus\). So the eigenvalues of \(\Dgen(\eta)\) follow from its value at \(1\) and from its
relations with \(\dplus\) and \(\dminus\). These relations contain an operator \(\Dgen_1(\eta)\) on \(\Vk{1}\). It is a similar sum, in which
the \(k\)-th trace also contains the \(R\)-matrices \(\Rij{i,k+1}\), \(1\leq i\leq k\), for one additional factor \(\Aux\).

\begin{lemma}\label{lem:Dgen}
There is a power series \(\Dgen_1(\eta)\) with operators on \(\Vk{1}\) as coefficients such that
\begin{equation}\label{eq:Drel}
 \Dgen_1(\eta)\,\dplus=\dplus\,\Dgen(\eta),\qquad
 \Dgen_1(\eta)\,\Laxt{m}=\Laxt{m}\,\Dgen_1(\eta),\qquad
 \Dgen(\eta)\,\dminus=\dminus\,\frac{1-\eta\Mt\,\Laxt{m}}{1-\eta\,\Laxt{m}}\;\Dgen_1(\eta).
\end{equation}
\end{lemma}

\begin{proof}
Put \(\Rij{[k]}:=\Rij{k,k+1}\cdots\Rij{2,k+1}\,\Rij{1,k+1}\) on \(\VZ{k+1}\), and for \(X\in\Heck{k+1}\) let
\[
 \Psi_k(X):=\Tr_k\bigl(X\,\Rij{[k]}\,\LprodZ{k}\bigr)\qquad\text{on }\VZ{1}.
\]
The factor \(\Aux\) of \(\VZ{1}\) is here the factor \(k+1\) of \(\VZ{k+1}\), and for \(k=0\) the empty products are \(1\).
Since \(\Rij{i,k+1}=\Fi{k}\,\Rij{ik}\,\Fi{k}\) for \(i<k\) and \(\Rij{k,k+1}=\Mt\,\Hinv{k}\,\Fi{k}\),
\begin{equation}\label{eq:Rprod}
 \Rij{[k]}=\Mt\,\Hinv{k}\,\Rij{[k-1]}\,\Fi{k}=\Mt^k\,\Hinv{k}\cdots\Hinv{1}\,\Fi{1}\cdots\Fi{k}\qquad(k\geq1).
\end{equation}

\emph{Step 1.} By the braid relations and \eqref{eq:Rprod}, \(\Rij{[k]}\) commutes with \(\Hi{i}\) for \(i<k\). So the
elements of \(\Heck{k}\) commute with \(\Rij{[k]}\,\LprodZ{k}\), and Lemma~\ref{lem:trace}(iii) gives
\begin{equation}\label{eq:Psicyclic}
 \Psi_k(bX)=\Psi_k(Xb),\qquad b\in\Heck{k},\quad X\in\Heck{k+1}.
\end{equation}

\emph{Step 2.} Put \(\mathsf J_k:=\Mt^{-k}\,\Hi{k}\cdots\Hi{1}\,\Hi{1}\cdots\Hi{k}\), a Jucys--Murphy element of \(\Heck{k+1}\). As in \eqref{eq:Rprod},
\[
 (\Hop\Flip)_{k,k+1}\cdots(\Hop\Flip)_{2,k+1}\,(\Hop\Flip)_{1,k+1}
 =\Hi{k}\cdots\Hi{1}\,\Fi{1}\cdots\Fi{k}=\mathsf J_k\,\Rij{[k]}.
\]
By \eqref{eq:latticerel}
\[
 \dplus\,\LprodZ{k}=\Rij{[k]}\,\LprodZ{k}\,\dplus,\qquad
 \LprodZ{k}\,\dminus^{(k+1)}=\dminus^{(k+1)}\,\mathsf J_k\,\Rij{[k]}\,\LprodZ{k},\qquad
 \Rij{[k]}\,\LprodZ{k}\,\LaxZ{m}^{(k+1)}=\LaxZ{m}^{(k+1)}\,\LprodZ{k}\,\Rij{[k]}.
\]
The operators \(\dplus\), \(\dminus^{(k+1)}\) and \(\LaxZ{m}^{(k+1)}\) do not act on the first \(k\) factors. We multiply the three equations by
\(a\in\Heck{k}\) and compute the traces. By Lemma~\ref{lem:trace}(ii),
\(\Tr_k(a\,\LprodZ{k}\,\Rij{[k]})=\Tr_k(\LprodZ{k}\,a\,\Rij{[k]})=\Psi_k(a)\). Hence
\begin{equation}\label{eq:Psidpm}
 \dplus\,\Tr_k(a\,\LprodZ{k})=\Psi_k(a)\,\dplus,\qquad
 \Tr_k(a\,\LprodZ{k})\,\dminus=\dminus\,\Psi_k(a\,\mathsf J_k),\qquad
 \Psi_k(a)\,\LaxZ{m}=\LaxZ{m}\,\Psi_k(a).
\end{equation}

\emph{Step 3.} Let \(k\geq1\) and \(X\in\Heck{k}\). By \eqref{eq:Rprod}, \(\Hi{k}\,\Rij{[k]}=\Mt\,\Rij{[k-1]}\,\Fi{k}\), and
\(\Fi{k}\,\LaxZ{m}^{(k)}=\LaxZ{m}^{(k+1)}\,\Fi{k}\). Hence
\[
 X\,\Hi{k}\,\Rij{[k]}\,\LprodZ{k}
 =\Mt\,\LaxZ{m}^{(k+1)}\,\bigl(X\,\Rij{[k-1]}\,\LprodZ{k-1}\bigr)\,\Fi{k}.
\]
The operator in brackets acts on the first \(k\) factors and on \(\La^{\otimes m}\otimes\K[\mathbb Z^m]\). The trace of its
product with \(\Fi{k}\) over the \(k\)-th factor is the same operator with the factor \(k+1\) in place of the factor \(k\). So
\begin{equation}\label{eq:Psirec}
 \Psi_k(X\,\Hi{k})=\Mt\,\LaxZ{m}\,\Psi_{k-1}(X),\qquad X\in\Heck{k}.
\end{equation}

\emph{Step 4.} Put \(\Psi_k^+:=\Psi_k(\asym{k})\) and \(\Psi_k^-:=\Psi_k(\asym{k}\,\mathsf J_k)\). The quadratic relation, the
braid relations and induction on \(k\) give
\[
 \mathsf J_k=1+(\Mt-1)\sum_{i=1}^k\Mt^{i-1-k}\,\Hi{i}\cdots\Hi{k-1}\,\Hi{k}\,\Hi{k-1}\cdots\Hi{i}.
\]
By \eqref{eq:Psicyclic} the operators \(\Hi{i},\dots,\Hi{k-1}\) on the two sides of \(\Hi{k}\) can be replaced by \(-1\) in
\(\Psi_k(\asym{k}\,\mathsf J_k)\). With \eqref{eq:Psirec},
\begin{equation}\label{eq:Psidiff}
 \Psi_k^--\Psi_k^+=(1-\Mt^{-k})\,\Psi_k(\asym{k}\,\Hi{k})=\Mt\,(1-\Mt^{-k})\,\LaxZ{m}\,\Psi_{k-1}(\asym{k}).
\end{equation}
The antisymmetrizers satisfy the recursion \cite[(4)]{IOP}
\[
 (\Mt^k-1)\,\asym{k}=(\Mt-1)\,\Mt^{k-1}\,\asym{k-1}-(\Mt^{k-1}-1)\,\asym{k-1}\,\Hi{k-1}\,\asym{k-1}\qquad(k\geq2).
\]
We apply \(\Mt^{1-k}\,\Psi_{k-1}\) to this equation and use \eqref{eq:Psicyclic} and the first equation in
\eqref{eq:Psidiff} for \(k-1\). This gives
\[
 \Mt\,(1-\Mt^{-k})\,\Psi_{k-1}(\asym{k})
 =(\Mt-1)\,\Psi_{k-1}^+-(\Psi_{k-1}^--\Psi_{k-1}^+)=\Mt\,\Psi_{k-1}^+-\Psi_{k-1}^-,
\]
which also holds for \(k=1\), where \(\Psi_0^\pm=1\). With \eqref{eq:Psidiff} we obtain
\begin{equation}\label{eq:Psipm}
 \Psi_k^-+\LaxZ{m}\,\Psi_{k-1}^-=\Psi_k^++\Mt\,\LaxZ{m}\,\Psi_{k-1}^+\qquad(k\geq1).
\end{equation}

\emph{Step 5.} The vectors with \(\kappa=0\) in \(\VZ{0}\) and in \(\VZ{1}\) form copies of \(\Vk{0}\) and \(\Vk{1}\), and we
restrict the equations to them. There \(\LaxZ{m}\) is \(\Laxt{m}\), and \(\Tr_k(\asym{k}\,\LprodZ{k})\) is \(\Ham{e_k}\). Put
\(\Dgen_1(\eta):=\sum_{k\geq0}(-\eta)^k\,\Psi_k^+\). By \eqref{eq:Psidpm} the first two relations in \eqref{eq:Drel} hold, and
\(\Dgen(\eta)\,\dminus=\dminus\,\sum_{k\geq0}(-\eta)^k\,\Psi_k^-\). We multiply \eqref{eq:Psipm} by \((-\eta)^k\) and add these
equations for \(k\geq1\) and the equation \(\Psi_0^-=\Psi_0^+\). The result is
\((1-\eta\,\Laxt{m})\sum_{k\geq0}(-\eta)^k\,\Psi_k^-=(1-\eta\Mt\,\Laxt{m})\,\Dgen_1(\eta)\).
\end{proof}

\begin{proof}[Proof of Theorem~\ref{thm:traces}(ii), (iii)]
\emph{Step 1.} We compute \(\Dgen(\eta)\,1\). Let \(f:=x_1^{n_1}\cdots x_k^{n_k}\), and let \(\mathsf b\) be the basis vector
\(f\,\ub{\beta_1}\otimes\cdots\otimes\ub{\beta_k}\) of
\(\Aux^{\otimes k}\). In \eqref{eq:twoproducts} the summand with \(\alpha_i=\beta_i\) for all \(i\) contains no power of
\(\Mt\) from the operators \(\LaxZ{m}^{(i)}\). Hence, by \eqref{eq:Azero}, the value of \(\Lprod{k}\,\mathsf b\) at
\(\pX{n}{\alpha}=0\) is \(\Dil^{(1)}\cdots\Dil^{(k)}\,\mathsf b\) plus a combination of basis vectors with a smaller sum of
the colors. The elements of \(\Heck{k}\) preserve this sum, and \(\Ham{e_k}\,1\) is a number because \(\Ham{e_k}\) has degree
\(0\). So \(\Ham{e_k}\,1\) is the trace of \(\asym{k}\,\Dil^{(1)}\cdots\Dil^{(k)}\) on \(\Aux^{\otimes k}\).

By Proposition~\ref{prop:hecke}(ii), (iv), \(\asym{k}\) commutes with \(\Dil^{(1)}\cdots\Dil^{(k)}\), and the eigenspaces of
this product are finite-dimensional and do not depend on \(\Mt\). The trace of the idempotent \(\asym{k}\) on such an
eigenspace is its rank, so it does not depend on \(\Mt\). By the recursion in the proof of Lemma~\ref{lem:Dgen}, \(\asym{k}\)
has no pole at \(\Mt=1\). There \(\Hi{i}=\Fi{i}\), the recursion is that of the antisymmetrizers of the symmetric groups, and
\(\asym{k}\) is the projection to the antisymmetric tensors. Hence
\(\Ham{e_k}\,1\) is the elementary symmetric function \(e_k\) of the eigenvalues \(\ww{\alpha}\Mq^{-j}\) of \(\Dil\), which are
the contents of the boxes in \(\Bx{\varnothing}\).

\emph{Step 2.} Suppose that \(I(\bl)\) is an eigenvector of \(\Dgen(\eta)\) with the eigenvalue \(\vartheta\). By the first two
relations in \eqref{eq:Drel}, \(\Dgen_1(\eta)\) is \(\vartheta\) on \(\K[\Laxt{m}]\,\dplus\,I(\bl)\). This space contains all
vectors \(\Ie{\bl}{b}\) with \(b\in\Add{\bl}\) by Proposition~\ref{prop:joint}(i), (iv), because the contents of the addable
corners are different and the numbers \(\cadd{\bl}{b}\) are not zero. Since \(I(\bl+b)=\dminus\,\Ie{\bl}{b}\), the third relation
in \eqref{eq:Drel} gives
\[
 \Dgen(\eta)\,I(\bl+b)=\frac{1-\eta\Mt\,\ceig{b}}{1-\eta\,\ceig{b}}\;\vartheta\,I(\bl+b).
\]
The box \(b\) is in \(\Bx{\bl}\), and the set \(\Bx{\bl+b}\) is obtained from \(\Bx{\bl}\) if \(b\) is replaced by the box below
it, whose content is \(\Mt\ceig{b}\). By Step 1 and induction on \(|\bl|\), for all \(\bl\),
\begin{equation}\label{eq:Deigen}
 \Dgen(\eta)\,I(\bl)=\prod_{b\in\Bx{\bl}}(1-\eta\,\ceig{b})\;I(\bl).
\end{equation}
The \(e_k\) generate the ring \(\La\). So by (i), \(\Ham{F}\,I(\bl)=F(\ceig{b}\mid b\in\Bx{\bl})\,I(\bl)\) for all \(F\in\La\).

\emph{Step 3.} Let \([\bl]\in\Kth{\Pk{0}}\) be the class of the fixed point \(\bl\). The vectors \(\kket{\bl}\) are a basis of
\(\La^{\otimes m}\), and the degree of \(\kket{\bl}\) is \(|\bl|\). So there is an automorphism \(\Gzero\) of the graded vector
space \(\La^{\otimes m}\) with
\begin{equation}\label{eq:Gzero}
 \Omk{0}\,\Gzero\,\kket{\bl}=[\bl]\qquad\text{for all }\bl.
\end{equation}
By the definition of \(\Omk{0}\) in the proof of Theorem~\ref{thm:dyck}(ii), \(\Gzero\,\kket{\bl}\) is a non-zero multiple of
\(I(\bl)\). This proves (ii). For (iii) let \(b=\bx{i}{j}{\alpha}\) be a box in \(\Bx{\bl}\). The boxes of \(\bl\) in its
column have the contents \(\ww{\alpha}\Mt^l\Mq^{-j}\) with \(0\leq l<i\), and
\[
 (1-\Mt^k)\sum_{l=0}^{i-1}(\ww{\alpha}\Mt^l\Mq^{-j})^k=(\ww{\alpha}\Mq^{-j})^k-\ceig{b}^k.
\]
The sum over all columns, multiplied by \(1-\Mq^{-k}\), is
\begin{equation}\label{eq:columnsum}
 (1-\Mt^k)(1-\Mq^{-k})\sum_{b\in\bl}\ceig{b}^k=\sum_{\alpha=1}^m\ww{\alpha}^k-(1-\Mq^{-k})\sum_{b\in\Bx{\bl}}\ceig{b}^k.
\end{equation}
So by \eqref{eq:Hcar} and (ii) the two sides of (iii) have the same eigenvalue on \(\Gzero\,\kket{\bl}\) for every \(\bl\).
\end{proof}

We show that at level one Theorem~\ref{thm:traces}(ii) and (iii) hold with \(\Gzero=1\).
The automorphism \(\Gzero\) is determined by the isomorphism \(\Giso=\Omk{1}^{-1}\,\Omap\). Let \(\auxe{0}\) be the
first basis vector of \(\K^m\subset\Hsp{m}\) in \cite{HL}. By \cite[Theorem~1.6 and (16)]{HL} and Lemma~\ref{lem:fixed}(iii),
\(\Omap(\kket{\bl}\otimes\auxe{0})=(1-\Mt^{-1})\,\pulm\,[\bl]\). Hence, by \eqref{eq:Omega}, \eqref{eq:isos} and
\(\Omap=\Omk{1}\,\Giso\),
\begin{equation}\label{eq:GzeroG}
 \Giso\,\Lax{m}\,(\zeta\otimes\auxe{0})=\dplus\,\Gzero\,\zeta,\qquad
 \Gzero\,\zeta=\Orig\,\Giso\,\Lax{m}\,(\zeta\otimes\auxe{0}),\qquad\zeta\in\La^{\otimes m},
\end{equation}
where the second equation follows from the first because \(\Orig\,\dplus=1\) on \(\Vk{0}\). At level one \(\Laxt{1}\) is the operator
\eqref{eq:levelone} by Theorem~\ref{thm:entries}(i). So \(\Giso\) is a multiple of the isomorphism of Theorem~\ref{thm:levelone}(i) by
Theorem~\ref{thm:RLL}(ii). If \(\zeta\in\La\) has degree \(n\), then \(\Laxt{1}\,\Giso\,\zeta\) is a multiple of
\(\zeta(\Mq^{-1}(X+x))\) by \eqref{eq:levelone}, because \(\xi\) cancels in the argument of \(\zeta\). So \(\Gzero\,\zeta\) is \(\zeta\)
multiplied by a number that depends only on \(n\). Hence at level one conjugation by \(\Gzero\) does not change the operators of degree
\(0\), and Theorem~\ref{thm:traces}(ii), (iii) holds with \(\Gzero=1\).

The operators \(\Ham{p_k}\) are also related to the operators \(\Delta_{p_k}\) by which Gonz\'alez, Gorsky and Simental
\cite[Definition~2.5]{GoGS} extend the double Dyck path algebra. In the calibrated module of Section~\ref{sec:joint}, with the
contents of the boxes as weights and with \(p_k(\bl):=\sum_{b\in\bl}\ceig{b}^k\) in the notation of \cite{GoGS}, the operator
\(\Delta_{p_k}\) multiplies \(I(\bl)\) by \(p_k(\bl)\) \cite[(3.9)]{GoGS}. Hence, by \eqref{eq:columnsum}, on \(\Vk{0}\)
\[
 \Ham{p_k}=\frac1{1-\Mq^{-k}}\sum_{\alpha=1}^m\ww{\alpha}^k-(1-\Mt^k)\,\Delta_{p_k}.
\]

\subsection{Comparison with the transfer operator}\label{sec:comparison}

The transfer operator \(\Transfer{u}\) of \cite[Theorem~1.10]{HL} is a power series in \(u^{-1}\) with operators on
\(\La^{\otimes m}\otimes\K^m\) as coefficients. The coefficient of \(u^{-n}\) is the constant term in \(z^{-1}\) of
\(\Lax{m}^n\). For \(1\leq n<m\) its trace over \(\K^m\) is \(\Hcar{n}\) by \cite[(13)]{HL}, so it corresponds to
\((1-\Mq^{-n})\,\Ham{p_n}\) by Theorem~\ref{thm:traces}(iii). The transfer operator preserves the spaces \(\kket{\bl}\otimes\K^m\), so the determinant of
\(1-\Transfer{u}\) over \(\K^m\) is an operator on \(\La^{\otimes m}\) with the eigenvectors \(\kket{\bl}\). The next corollary
expresses it by the operators \(\Ham{e_k}\).

\begin{corollary}\label{cor:transfer}
\begin{enumerate}
\item[(i)] The operator \(\Cartan{0}\) of \eqref{eq:cartan} is \(\Dgen(\Mq^{-1}\eta)\,\Dgen(\eta)^{-1}\). In particular
\((1-\Mq^{-1})\,\Ham{p_1}=\Orig\,\Laxt{m}\,\dplus\).
\item[(ii)] The determinant of \(1-\Transfer{u}\) is given by
\[
 \Gzero\,{\det}_{\K^m}\bigl(1-\Transfer{u}\bigr)\,\Gzero^{-1}
 =(-u)^{-m}\,\ww{1}\cdots\ww{m}\;\Dgen\Bigl(\frac1{\Mq u}\Bigr)\,\Dgen\Bigl(\frac1u\Bigr)^{-1}.
\]
\end{enumerate}
\end{corollary}

\begin{proof}
(i) By \eqref{eq:Deigen} the eigenvalue of \(\Dgen(\Mq^{-1}\eta)\,\Dgen(\eta)^{-1}\) on \(I(\bl)\) is the product of
\((1-\Mq^{-1}\eta\,\ceig{b})/(1-\eta\,\ceig{b})\) over \(b\in\Bx{\bl}\). For \(\bl=\varnothing\) this is
\(\prod_\alpha(1-\eta\ww{\alpha})^{-1}\). If a box \(b\) is added to \(\bl\), then \(b\) is replaced by the box below it in
\(\Bx{\bl}\), and the product is multiplied by \(\hfun(\eta\,\ceig{b})\). So the eigenvalue is \(\chif{\bl}\) by
\eqref{eq:chif}, which is the eigenvalue of \(\Cartan{0}\) by Proposition~\ref{prop:joint}(i). The second statement is the
comparison of the coefficients of \(\eta\).

(ii) By \cite[Theorem~1.10(iii)]{HL} the determinant multiplies \(\kket{\bl}\) by \(\Yfn{\bl}(1/u)^{-1}\). By the definition
\cite[(4)]{HL} of \(\Yfn{\bl}\) and by \cite[(18)]{HL},
\[
 \Yfn{\bl}(1/u)^{-1}=\frac{\prod_{r\in\Remp{\bl}}(1-u/\ceig{r})}{\prod_{a\in\Add{\bl}}(1-u/\ceig{a})}
 =(-u)^{-m}\,\ww{1}\cdots\ww{m}\,\chi_\bl(1/u).
\]
So (ii) follows from (i).
\end{proof}

By (i) the infinite trace \(\Ham{p_1}=\Tr_\Aux\,\Laxt{m}\) is a finite expression in \(\Orig\), \(\Laxt{m}\) and \(\dplus\).
At level one \(\Gzero\) can be replaced by \(1\) (Section~\ref{sec:eigenvalues}), so (i) and (ii) for \(\eta=u^{-1}\) give
\(\mathbb T_1(u)=1+\ww{1}u^{-1}\,\mathbf Z_0(u^{-1})\).

\begin{remark}\label{rem:restrictions}
The eigenvalues of \(\Ham{e_k}\) and of \(\Hcar{k}\) come from two restrictions of the sheaf \(F_0\) in \eqref{eq:flags}, to the line
\(\cx=0\) and to the origin.
At the fixed point \(\bl\) the
sections of \(F_0/\cx F_0\) over \(\mathbb C^2\) have a basis indexed by \(\Bx{\bl}\), with the characters
\(\ceig{b}^{-1}\). So the eigenvalue of \(\Ham{e_k}\) is the character of the \(k\)-th exterior power of the graded dual space.
The derived restriction of \(F_0\) to the origin has the class \((1-\Mq)[F_0/\cx F_0]\), because \(\cy\) has the weight
\(\Mq\), and the eigenvalue of \(\Hcar{k}\) is the power sum \(p_k\) of the dual character. This is the factor
\(1-\Mq^{-k}\) in Theorem~\ref{thm:traces}(iii).
\end{remark}

\begin{example}\label{ex:traces}
We continue Examples~\ref{ex:RLL} and~\ref{ex:entries} at level two. On the elements of degree \(0\) in \(\Vk{2}\), in the
basis \(\ub{1}\otimes\ub{1}\), \(\ub{1}\otimes\ub{2}\), \(\ub{2}\otimes\ub{1}\), \(\ub{2}\otimes\ub{2}\),
\[
 \Lprod{2}=\begin{pmatrix}\ww{1}^2&\ww{1}\ww{2}&\Mt\ww{1}\ww{2}&\ww{2}^2\\0&\ww{1}\ww{2}&0&\ww{2}^2\\
 0&0&\ww{1}\ww{2}&\ww{2}^2\\0&0&0&\ww{2}^2\end{pmatrix},\qquad
 \Hi{1}=\begin{pmatrix}\Mt&0&0&0\\0&0&\Mt&0\\0&1&\Mt-1&0\\0&0&0&\Mt\end{pmatrix}.
\]
These matrices commute. The traces of \(\idem{(2)}\,\Lprod{2}\) and \(\idem{(1,1)}\,\Lprod{2}\) on this space are
\(\ww{1}^2+\ww{1}\ww{2}+\ww{2}^2\) and \(\ww{1}\ww{2}\), the Schur functions \(s_{(2)}\) and \(s_{(1,1)}\) of \(\ww{1}\) and
\(\ww{2}\). They are the terms without \(\Mq^{-1}\) in the values of \(\Ham{s_{(2)}}\) and \(\Ham{s_{(1,1)}}\) at \(1\), which are
the same Schur functions of the contents \(\ww{\alpha}\Mq^{-j}\) with \(\alpha\in\{1,2\}\) and \(j\geq0\).

In degree \(1\) let \(a=\pX{1}{1}\) and \(b=\pX{1}{2}\). By Corollary~\ref{cor:transfer}(i) and the formulas of
Example~\ref{ex:entries}, in the basis \(a,b\),
\[
 (1-\Mq^{-1})\,\Ham{p_1}=\Orig\,\Laxt{2}\,\dplus
 =\ww{1}+\ww{2}-(1-\Mt)(1-\Mq^{-1})\begin{pmatrix}\ww{1}&\ww{2}\\0&\ww{2}\end{pmatrix}.
\]
The eigenvectors of the matrix on the right are
\[
 a\qquad\text{and}\qquad b-\frac{\ww{2}}{\ww{1}-\ww{2}}\,a
\]
with the eigenvalues \(\ww{1}\) and \(\ww{2}\), the contents of the boxes in the pairs \(((1),\varnothing)\) and
\((\varnothing,(1))\). They are multiples of \(\Gzero\,\kket{((1),\varnothing)}\) and
\(\Gzero\,\kket{(\varnothing,(1))}\), and the eigenvalues of \((1-\Mq^{-1})\,\Ham{p_1}\) are those of \(\Hcar{1}\) in
\eqref{eq:Hcar}. For the pair \(((1),\varnothing)\) the contents of the boxes in \(\Bx{((1),\varnothing)}\) are
\(\Mt\ww{1},\Mq^{-1}\ww{1},\Mq^{-2}\ww{1},\dots\) and \(\ww{2},\Mq^{-1}\ww{2},\Mq^{-2}\ww{2},\dots\), and their sum is
the eigenvalue of \(\Ham{p_1}\).
\end{example}

\subsection{The trace of the inverse operator}\label{sec:inverse}

By \cite[Proposition~5.7]{HL} the first Hamiltonian \cite[(3.4)]{KS} of Koroteev and Sciarappa, for the value \(0\) of their
elliptic parameter, is the Cartan operator \(\Hcar{-1}\) of \cite[(12)]{HL}. It multiplies \(\kket{\bl}\) by
\begin{equation}\label{eq:Hminus}
 \sum_{\alpha=1}^m\ww{\alpha}^{-1}-(1-\Mt^{-1})(1-\Mq)\sum_{b\in\bl}\ceig{b}^{-1}.
\end{equation}

The operator \(\Laxt{m}=\Alim\,\Dil\) is invertible by Corollary~\ref{cor:Azero}(i). The operator \(\Alim^{-1}\) does not
depend on \(\Mq\), and \(\Dil^{-1}\) multiplies \(x^n\,\ub{\beta}\) by \(\ww{\beta}^{-1}\Mq^n\). So the basis vector
\(x^n\,\ub{\beta}\) of \(\Aux\) contributes \(\Mq^n\) times an operator that does not depend on \(\Mq\) to the trace of
\(\Laxt{m}^{-1}=\Dil^{-1}\,\Alim^{-1}\). Hence this trace is a power series in \(\Mq\), and every coefficient is a finite sum. In
this subsection the elements of \(\K\) are expanded in powers of \(\Mq^{1/4}\).

\begin{proposition}\label{prop:inverse}
On \(\La^{\otimes m}\), \((1-\Mq)\,\Tr_\Aux\,\Laxt{m}^{-1}=\Gzero\,\Hcar{-1}\,\Gzero^{-1}\).
\end{proposition}

\begin{proof}
\emph{Step 1.} Let \(\Theta\) be the trace of \((\LaxZ{m}^{(1)})^{-1}\) over the first factor \(\Aux\), as an operator on
\(\VZ{0}\). For \(\Laxt{m}^{-1}(f\,\ub{\beta})=\sum_\alpha h_\alpha\,\ub{\alpha}\) the definition in
Section~\ref{sec:products} gives
\[
 \LaxZ{m}^{-1}(f\,\ub{\beta}\otimes\ket{\nu})=\sum_{\alpha=1}^m\Mt^{-(\nu'_{\alpha+1}+\dots+\nu'_m)}\,h_\alpha\,\ub{\alpha}
 \otimes\ket{\nu'},\qquad\nu'=\nu+\unitw{\beta}-\unitw{\alpha}.
\]
Only the terms with \(\alpha=\beta\) contribute to \(\Theta\), and for these terms \(\nu'=\nu\). So \(\Theta\) is
\(\Tr_\Aux\,\Laxt{m}^{-1}\) on \(\La^{\otimes m}\otimes\ket{0}\).

\emph{Step 2.} The equations \eqref{eq:latticerel} for \(i=1\) are equivalent to
\[
 \begin{aligned}
 (\LaxZ{m}^{(1)})^{-1}\,\Rij{12}^{-1}\,\LaxZ{m}^{(2)}&=\LaxZ{m}^{(2)}\,\Rij{12}^{-1}\,(\LaxZ{m}^{(1)})^{-1}
  &&\text{on }\VZ{2},\\
 \dplus\,(\LaxZ{m}^{(1)})^{-1}&=(\LaxZ{m}^{(1)})^{-1}\,\Rij{12}^{-1}\,\dplus&&\text{on }\VZ{1},\\
 (\LaxZ{m}^{(1)})^{-1}\,\dminus^{(2)}&=\dminus^{(2)}\,(\LaxZ{m}^{(1)})^{-1}\,(\Hop\Flip)_{12}^{-1}&&\text{on }\VZ{2}.
 \end{aligned}
\]
Let \(\Theta_1\) be the trace of \((\LaxZ{m}^{(1)})^{-1}\,\Rij{12}^{-1}\) over the first factor, as an operator on
\(\VZ{1}\). The operator \((\LaxZ{m}^{(1)})^{-1}\) gives the power \(\Mq^n\) if the result has the degree \(n\) in \(x_1\), and
\(\Rij{12}^{-1}\) preserves the degree in \(x_1,x_2\). So only finitely many basis vectors of the first factor contribute to
each power of \(\Mq\), and \eqref{eq:cyclic} holds for \(X_1=\Rij{12}^{-1}\) and \(X_2=(\LaxZ{m}^{(1)})^{-1}\). By
Proposition~\ref{prop:hecke}(i), (ii), \((\Hop\Flip)^{-1}=\RR^{-1}-(1-\Mt^{-1})\,\Flip\), and the trace of
\((\LaxZ{m}^{(1)})^{-1}\,\Fi{1}\) over the first factor is \(\LaxZ{m}^{-1}\). The operators \(\LaxZ{m}^{(2)}\), \(\dplus\) and
\(\dminus^{(2)}\) do not act on the first factor. Hence the traces of the three equations are
\begin{equation}\label{eq:Thetarel}
 \Theta_1\,\LaxZ{m}=\LaxZ{m}\,\Theta_1,\qquad\dplus\,\Theta=\Theta_1\,\dplus,\qquad
 \Theta\,\dminus=\dminus\,\bigl(\Theta_1-(1-\Mt^{-1})\,\LaxZ{m}^{-1}\bigr).
\end{equation}

\emph{Step 3.} We restrict \eqref{eq:Thetarel} to the vectors with \(\kappa=0\). There \(\LaxZ{m}\) is \(\Laxt{m}\), and
\(\Theta\) is \(\Tr_\Aux\,\Laxt{m}^{-1}\) by Step 1. Suppose that \(I(\bl)\) is an eigenvector of \(\Theta\) with the
eigenvalue \(\vartheta\). As in Step 2 of the proof of Theorem~\ref{thm:traces}(ii), the first two equations show that
\(\Theta_1\) is \(\vartheta\) on the vectors \(\Ie{\bl}{b}\) with \(b\in\Add{\bl}\), and the third equation gives
\[
 \Theta\,I(\bl+b)=\Theta\,\dminus\,\Ie{\bl}{b}=\bigl(\vartheta-(1-\Mt^{-1})\,\ceig{b}^{-1}\bigr)\,I(\bl+b).
\]

\emph{Step 4.} We compute \(\Theta\,1\), which is a number because it has the degree \(0\). By \eqref{eq:Azero},
\[
 \bigl(\Alim^{-1}(x^n\,\ub{\beta})\bigr)(x;0)=x^n\,(\ub{\beta}-\ub{\beta-1}),\qquad\ub{0}:=0.
\]
So the basis vector \(x^n\,\ub{\beta}\) contributes \(\ww{\beta}^{-1}\Mq^n\) to \(\Theta\,1\), and
\((1-\Mq)\,\Theta\,1=\sum_\beta\ww{\beta}^{-1}\). By Step 3 and induction on \(|\bl|\) the eigenvalue of \((1-\Mq)\,\Theta\) on
\(I(\bl)\) is \eqref{eq:Hminus}. This proves the proposition, because \(\Gzero\,\kket{\bl}\) is a multiple of \(I(\bl)\).
\end{proof}

\appendix
\section{Conventions}\label{sec:conventions}

The parameters and the generators of the cited papers are different from ours. Table~\ref{tab:conventions} gives the
translations that we use. The left side of each equation is in the notation of the source, and the right side is in the
notation of the sections where we use the source.

The comparison with \cite{GoGS} in \cite[Section~6.2]{HL} uses \((q,t,a_\alpha)=(\Mq,\Mt^{-1},v_\alpha)\), where the two
coordinates of the plane are exchanged.
\begin{table}[ht]
\centering
\renewcommand{\arraystretch}{1.15}
\setlength{\tabcolsep}{4.4pt}
\begin{tabular}{lll}
\hline
Source & Used in & Translation\\
\hline
\cite{Sch} & Section~\ref{sec:hecke} & \(e^{-2\hbar}=\Mt\), basis of \(\Auxn{n}\) in the opposite order\\
\cite{EH} & Section~\ref{sec:mainresults} & \(q^2=\Mt^{-1}\), \(p=1\)\\
\cite{TU} & Sections~\ref{sec:hecke}--\ref{sec:dyck} & \(q^2=\Mt\), \(p=\Mq^{-1}\)\\
\cite{NS19} & Sections~\ref{sec:mainresults}, \ref{sec:levelone}, \ref{sec:limit} and~\ref{sec:entries} & \(q\) and \(t\) as here, \(R_{ij}=\Rij{ij}\) at level one\\
\cite{AHZ} & Appendix~\ref{sec:ahz} &\(e^{-4\pi\sqrt{-1}\,\eta}=\Mt\), \(e^{2\pi\sqrt{-1}\,c/n}=\Mq\)\\
\cite{Vas} & Section~\ref{sec:entries} & \(q^2=\Mt\)\\
\cite{CGM,GoGS}, algebra & Sections~\ref{sec:dyck} and~\ref{sec:traces} & \((q,t)=(\Mt,\Mq^{-1})\), \(T_i=\Mt\,\Hinv{k-i}\) and \(z_i=\zz{k+1-i}\) on
\(\Vk{k}\)\\
\cite{BW} & Section~\ref{sec:dyck} & \((q,t)=(\Mt,\Mq^{-1})\), \(T_i=\Mt\,\Hinv{N-i}\), \(X_i=x_{N+1-i}\) and \(\pi=\cyc\)\\
\cite{GoGS}, \(K\)-theory & Section~\ref{sec:geometry} & \((q,t,a_\alpha)=(\Mt^{-1},\Mq,v_\alpha)\)\\
\cite{IOP} & Section~\ref{sec:traces} & \(q=\Mt^{1/2}\)\\
\hline
\end{tabular}

\vspace{\abovecaptionskip}
\caption{Conventions of the cited papers}
\label{tab:conventions}
\end{table}

\section{The relation of Antonov, Hasegawa and Zabrodin}\label{sec:ahz}

We deduce Theorem~\ref{thm:levelone}(ii) from the relation \cite[(5.8)]{AHZ}.
Let \(n\geq3\), let \(\eta,c\) be the parameters and \(\lambda_1,\dots,\lambda_n\) the variables of
\cite[Section~5]{AHZ}, and put
\[
 y_k:=e^{-2\pi\sqrt{-1}\,\lambda_k},\qquad\varsigma:=e^{4\pi\sqrt{-1}\,\eta/n},\qquad
 \Mt=\varsigma^{-n},\qquad\Mq=e^{2\pi\sqrt{-1}\,c/n}.
\]
Let \(X=\{y_1,\dots,y_n\}\), and let \(\mathsf D\) be the substitution \(p_r[X]\mapsto\varsigma^r\,p_r[X]\) for all
\(r\geq1\). The shift operators of \cite{AHZ} are \(f\mapsto(\mathsf Df)(X+(\Mt-1)y_k)\), \(1\leq k\leq n\), on symmetric
polynomials \(f\). The L-operator \cite[(5.7)]{AHZ} is the product of the matrix \((\Mq^{-i-1}y_k^{-i-1})_{i,k}\), the diagonal
matrix of the shift operators, and the inverse of the matrix \((y_k^{-j-1})_{j,k}\), where \(0\leq i,j<n\). The shift operators do
not act on the entries of the inverse matrix. Let \([u^j]\) denote the coefficient of \(u^j\). By Lagrange interpolation the
inverse matrix has the entries
\(y_k^n\,\prod_{h\neq k}(y_k-y_h)^{-1}\,[u^j]\prod_{h\neq k}(1-uy_h)\). So the entries of the L-operator are
\[
 \begin{aligned}
 L_{ij}f&=\Mq^{-i-1}\sum_{k=1}^n\frac{y_k^{n-1-i}}{\prod_{h\neq k}(y_k-y_h)}\,
  \Bigl([u^j]\prod_{h\neq k}(1-uy_h)\Bigr)\,(\mathsf Df)\bigl(X+(\Mt-1)y_k\bigr)\\
 &=\Mq^{-i-1}\,[\xi^0]\,\xi^{-i}\,\Exp[X/\xi]\,\Bigl([u^j]\frac{\Exp[-uX]}{1-u\xi}\Bigr)\,
  (\mathsf Df)\bigl(X+(\Mt-1)\xi\bigr).
 \end{aligned}
\]
The second equation is the residue theorem for the expression after \([\xi^0]\), multiplied by \(d\xi/\xi\), which has no pole
at \(\xi=0\) because \(i<n\). Put \(L(x^jf):=\sum_ix^iL_{ij}f\). This operator preserves the total degree. In the degrees less
than \(n\) the symmetric polynomials in \(y_1,\dots,y_n\) are the symmetric functions, so there \(L\) acts on polynomials in
\(x\) with coefficients in \(\La\).

We take the adjoint operators for the bilinear form with \(\langle1,1\rangle=1\) for which the powers of \(x\) are orthogonal
and have the norm \(1\), and the multiplication by \(p_r[X]\) has the adjoint \(-r\,\partial/\partial p_r[X]\). The adjoint of
the substitution \(X\mapsto X+(\Mt-1)\xi\) is the multiplication by \(\Exp[(1-\Mt)X\xi]\), and the adjoints of the
multiplications by \(\Exp[X/\xi]\) and \(\Exp[-uX]\) are the substitutions \(X\mapsto X-\xi^{-1}\) and \(X\mapsto X+u\). Hence,
for \(g\in\La\), the adjoint of \(L\) is given by
\[
 L^*(x^ig)=\Mq^{-i-1}\,\mathsf D\,[\xi^0]\,\xi^{-i}\,\frac{\Exp[(1-\Mt)X\xi]}{1-x\xi}\,g(X+x-\xi^{-1})
 =(\Mq\ww{1})^{-1}\,\mathsf D\,\Laxt{1}(x^ig),
\]
where the second equation is \eqref{eq:levelone} with \(\xi^{-1}\) in place of \(\xi\).

Let \(C\) be the constant \(R\)-matrix \cite[(5.9)]{AHZ} multiplied by \(\sin(2\pi\eta)\,e^{-2\pi\sqrt{-1}\,\eta}\). It is the limit
of multiples of the \(R\)-matrix in \cite[(5.8)]{AHZ} for \(u-v\to-\sqrt{-1}\,\infty\), so
\(C\,L^{(1)}L^{(2)}=L^{(2)}L^{(1)}\,C\). Let \(\mathsf D_i\) be the substitution \(x_i\mapsto\varsigma x_i\). By
the expansion of \eqref{eq:Rone} in monomials, which is \eqref{eq:Rbasis} for \(m=1\), the transpose of \(C\) is \(\mathsf D_2\,\RR\,\mathsf D_1^{-1}\), the operator that multiplies the
coefficient of \(x_1^kx_2^l\) in \(\RR(x_1^ix_2^j)\) by \(\varsigma^{l-i}\). So the adjoint of the relation for \(C\) is
\[
 \mathsf D_2\,\RR\,\mathsf D_1^{-1}\,\mathsf D\,\Laxt{1}^{(1)}\,\mathsf D\,\Laxt{1}^{(2)}
 =\mathsf D\,\Laxt{1}^{(2)}\,\mathsf D\,\Laxt{1}^{(1)}\,\mathsf D_2\,\RR\,\mathsf D_1^{-1}.
\]
The operator \(\RR\) commutes with \(\mathsf D\), and \(\Laxt{1}^{(i)}\) commutes with \(\mathsf D\mathsf D_i\) and with
\(\mathsf D_j\) for \(j\neq i\). Hence the two sides are
\(\mathsf D^2\mathsf D_2\,\RR\,\Laxt{1}^{(1)}\Laxt{1}^{(2)}\,\mathsf D_1^{-1}\) and
\(\mathsf D^2\mathsf D_2\,\Laxt{1}^{(2)}\Laxt{1}^{(1)}\,\RR\,\mathsf D_1^{-1}\). This is \eqref{eq:RLLone} in the
total degrees less than \(n\), and \(n\) is arbitrary.


\end{document}